\documentclass[12pt]{amsart}
\usepackage[T1]{fontenc} %For accents.
\usepackage{amscd} %commutative diagrams
\usepackage{amssymb} %Additional mathematical symbols
\usepackage{enumerate} %Customized enumeration
\usepackage{hyperref}
\usepackage{caption}
\usepackage{subcaption}
\usepackage{graphicx}
\usepackage{xcolor}
\usepackage{mathdots} %for dots
\usepackage{esint} %For integrals
\usepackage{braket} %for \bra and \ket

\usepackage{geometry}
\newtheorem{theorem}{Theorem}[section]
\newtheorem{proposition}[theorem]{Proposition}
\newtheorem{corollary}[theorem]{Corollary}
\newtheorem{definition}[theorem]{Definition}
\newtheorem{example}[theorem]{Example}
\newtheorem{lemma}[theorem]{Lemma}
\newtheorem{remark}[theorem]{Remark}

\newtheorem*{theorem*}{Theorem} %Theorem without number
\newtheorem*{claim*}{Claim} %Claim without number

\usepackage{tikz}
\usepackage{tikz-cd} %commutative diagrams
\usetikzlibrary{arrows,matrix,positioning}

\numberwithin{equation}{section}

\newcommand{\R}{\mathbb{R}} %Real
\newcommand{\C}{\mathbb{C}} %Complex
\newcommand{\N}{\mathbb{N}} %Integer
\newcommand{\Prob}{\mathbb{P}} %Probability
\newcommand{\E}{\mathbb{E}} %Expectation 
\newcommand{\subsectionnotoc}[1]{\begingroup\renewcommand{\addcontentsline}[3]{}\subsection*{#1}\leavevmode\endgroup} %subsection not in contents

\allowdisplaybreaks

\title{A Gaussian Hierarchy of Lie Bracket Fluctuations}
\author{Gabriel Raposo}
\address{Department of Mathematics, University of Toronto, \newline 40 St. George Street, Toronto, ON M5S2E4, Canada}
\email{gabo.raposo@utoronto.ca}

\begin{document}

\begin{abstract}
We construct a hierarchy of Gaussian fields that extends the Gaussian free field and captures higher-order non-commutative corrections. We consider two settings: Wigner random matrices and Plancherel random partitions. In both settings, we first establish the joint convergence of the associated height functions to a coupling of Gaussian free fields. At higher levels, we prove that the rescaled iterated Lie brackets of the height functions jointly converge to the same Gaussian hierarchy. We present an explicit combinatorial formula for its covariance kernel. Additionally, we identify the optimal regularity exponents and determine the microscopic limit of the hierarchy. Finally, we realize the Gaussian hierarchy as a scaling limit of non-commuting quantum observables.
\end{abstract}

\maketitle

\tableofcontents

\section{Introduction}

\subsection{Overview}

In several probabilistic and statistical mechanics models, the underlying algebraic structure naturally induces a family of correlated height functions. The goal of this paper is to construct a universal limiting object that captures the higher-order fluctuations arising from the interactions between these height functions. 

More precisely, we consider two classical probabilistic models, Wigner random matrices and Plancherel random partitions. Each setting has a natural notion of height function and hence a discrete random surface. It is known that the fluctuations of these discrete random surfaces converge to the Gaussian free field \cite{Bo,BoG,Ra}. Indeed, the asymptotic behavior of these probabilistic models has been extensively studied by means of their nested subsystems. In the random matrix setting, this corresponds to nested submatrices of a larger ambient random Hermitian matrix, and in the random partition setting, to nested symmetric subgroups of a larger ambient symmetric group.

Here we are interested in the asymptotic behavior arising from the interactions between the height functions of several overlapping subsystems. This allows us to capture infinitesimal non-commutative corrections induced by the underlying algebraic structure. To describe these corrections, we introduce a Lie bracket on the algebra of observables of each setting. Crucially, this bracket vanishes for observables associated with nested subsystems. In the random matrix setting we equip the algebra of complex valued polynomial functions on Hermitian matrices with the Lie--Poisson bracket. In the random partition setting, the symmetric group algebra is non-commutative and hence induces a non-commutative coupling of height functions, we equip it with the commutator. 

We can then study the limiting behavior of suitably rescaled Lie brackets of height function observables. In this paper we show that the asymptotic fluctuations of these observables give rise to a hierarchy of generalized Gaussian fields. The first level corresponds to the joint fluctuations of several height functions and induces a coupling of Gaussian free fields, see Theorem \ref{TheoremFirstLevel}. Notably, the non-commutativity of the partition setting disappears in the limit. This behavior had already been studied in the random matrix setting and for the representation theory of the unitary group \cite{Bo,BB14}. 

The second level of the Gaussian hierarchy describes the infinitesimal correction induced by the interaction of overlapping subsystems in each setting, see Theorem \ref{MainTheorem2}. Remarkably, it is independent of the first level, and in contrast with the Gaussian free field of the random matrix setting \cite{Ra26}, its covariance kernel is independent of the variance $a$ of the diagonal entries, and the fourth moment $b$ of the off-diagonal entries. In addition, the covariance kernel of the second level satisfies several algebraic symmetries.

The higher levels of the hierarchy correspond to higher-order infinitesimal corrections for random matrices and random partitions, both settings give rise to the same limiting Gaussian structure, see Theorem \ref{MainTheorem3}. We present an explicit combinatorial formula for its covariance kernel in terms of planar maps that encode simultaneous interactions between several overlapping submatrices or subgroups. Interestingly, the even and odd levels of the hierarchy are independent. Furthermore, in the random matrix setting the resulting even levels are independent of the pair $(a,b)$, and besides the first level, all odd levels are independent of $a$ and have lower Fourier modes perturbed by $b$.

The random fields at level $\ell$ of the Gaussian hierarchy are random distributions on the product of $\ell$ upper half-planes with critical Hölder and Sobolev regularity exponent $1-\ell$ on non-degenerate regions, see Theorem \ref{MainTheorem4}. Notably, this coincides exactly with the critical regularity exponent of the $2\ell$-dimensional Gaussian free field. We further determine the microscopic limits of the Gaussian hierarchy around a fixed point, obtaining stationary scale invariant Gaussian fields, see Theorem \ref{MainTheorem5}. We relate the covariance structure of these fields to fractional derivatives of the Gaussian free field. Interestingly, in the microscopic limit, the covariance kernels depend only on the pairwise overlaps of submatrices or subgroups, and the limiting fields are independent around different points.

In the random partition setting, the higher levels of the hierarchy correspond to non-commutative corrections of height function observables. In Section \ref{SectionQuantum} we motivate this non-commutative coupling by giving a realization, by means of Schur--Weyl duality, in terms of non-commuting observables of overlapping subsystems of an ambient maximally mixed quantum system. The Gaussian hierarchy is then obtained as a scaling limit of their iterated commutators. Indeed, the use of random partitions in quantum spectrum estimation has been extensively studied, see \cite{MdW16,OW21,OW23}.

The rest of the paper is organized as follows. We first present the limiting fluctuations of height functions and then study the fluctuations of Lie brackets. In Section \ref{SectionHigherOrderCorrections} we introduce the Gaussian hierarchy, state the regularity and microscopic limit results, and explain its quantum mechanical realization. Finally, Section \ref{sectionRandomPartitionSetting} contains proofs for the random partition setting, Section \ref{sectionRandomMatrixSetting} contains proofs for the random matrix setting, and Section \ref{SectionRegularity} contains proofs for the regularity and microscopic setting.

\subsection{Preliminaries}\label{SectionIntroPreliminaries}

We start by introducing a common framework that works in the random matrix setting and the random partition setting.

\begin{definition}\label{DefinitionAlgebraOfObservables}
We define an \textbf{algebra of observables} $\mathcal{A}$ to be an associative algebra over $\C$ with unit $1_\mathcal{A}$, equipped with a conjugate-linear involution $\mathcal{A}\to \mathcal{A}$ satisfying $(ab)^*=b^*a^*$ and $(a^*)^*=a$ for $a,b\in\mathcal{A}$, and a linear functional $\tau:\mathcal{A}\to \C$ satisfying $\tau(1_\mathcal{A})=1$, $\tau(a^\ast)=\overline{\tau(a)}$, $\tau(aa^*)\geq 0$, and $\tau(ab)=\tau(ba)$ for $a,b\in \mathcal{A}$. 
\end{definition}

We call the elements of $\mathcal{A}$ \textbf{observables} and say that an observable $a$ is \textbf{self-adjoint} if $a^*=a$. Given observables $a$ and $b$, we call $\tau(a)$ the expectation of $a$ and $\tau(ab)-\tau(a)\tau(b)$ the covariance of $a,b$, note that if $a$ and $b$ are self-adjoint they have real valued expectation and covariance. More generally, for any $r\geq 1$ we call $\tau(a_1a_2\cdots a_r)$ the joint moment of $a_1,a_2,\dots,a_r$.

In the random matrix setting we are interested in $\textup{Pol}(\mathcal{H}_N,\C)$ the algebra of polynomial complex-valued functions on Hermitian matrices. For any $N\times N$ Hermitian random matrix $M$ and each $F\in \textup{Pol}(\mathcal{H}_N,\C)$ define $\tau(F)=\E[F(M)]$, this algebra equipped with the complex conjugation naturally defines an algebra of observables. We will restrict ourselves to $(a,b)$-Wigner random matrices. 

\begin{definition}\label{DefinitionModel}
Let $N\in\N$, $a\geq 0$ and $b\geq 1$. An $(a,b)$-Wigner random matrix is an $N\times N$ complex Hermitian random matrix $M=\big(X_{i,j}\big)_{1\leq i,j\leq N}$ whose upper triangular entries are independent, centered, and have finite moments of all orders, such that
\begin{enumerate}
\item $\big(X_{i,i}\big)_{1\leq i\leq N}$ are i.i.d. with $\E\big[X_{1,1}^2\big]=a$.
\item $\big(X_{i,j}\big)_{1\leq i<j\leq N}$ are i.i.d. with $\E\big[X_{1,2}^2\big]=0$, $\E\big[|X_{1,2}|^2\big]=1$, and $\E\big[|X_{1,2}|^4\big]=b$.
\end{enumerate}
\end{definition}

We are interested in the asymptotic behaviors of some specific observables that extract the random moments of eigenvalues of submatrices of $M$. We consider a nested sequence of sets $\big\{A[n]\big\}_{n\in\N}$ of integers and denote by $M_{A[n]}$ the submatrix of $M$ corresponding to the entries indexed by $A[n]$. We are interested in the joint behavior of such observables when $n\leq N$ and $N,n\to \infty$.

\begin{figure}[h!]
\centering
\begin{minipage}[c]{0.48\textwidth}
\centering
\begin{tikzpicture}
        \matrix [matrix of math nodes] (m)
        {
        X_{1,1} & \phantom{X_{2,2}} &\phantom{X_{2,2}} & X_{1,N}  \\
        \phantom{X_{2,2}} & \phantom{X_{2,2}}   & \phantom{X_{2,2}}& \phantom{X_{2,2}} \\
        \phantom{X_{2,2}} & \phantom{X_{2,2}} & \phantom{X_{2,2}}  & \phantom{X_{2,2}}  \\
        X_{N,1} &\phantom{X_{2,2}} &\phantom{X_{2,2}} &  X_{N,N}  \\
        };
    \begin{scope}
        \fill[red!15, opacity=0.25] (m-1-1.north west) rectangle (m-3-3.south east);
        \fill[blue!25, opacity=0.25] (m-2-2.north west) rectangle (m-4-4.south east);
    \end{scope}
        \draw[color=red] (m-1-1.north west) rectangle (m-3-3.south east);
        \draw[color=blue] (m-2-2.north west) rectangle (m-4-4.south east);
        \node[black, above] at (m-4-1.north) {$\vdots$};
        \node[black, above] at (m-4-4.north) {$\vdots$};
        \node[black, above] at (m-3-4.north) {$\vdots$};
        \node[black, above] at (m-3-1.north) {$\vdots$};
        \node[black, right] at (m-1-1.east) {$\cdots$};
        \node[black, right] at (m-1-2.east) {$\cdots$};
        \node[black, right] at (m-4-1.east) {$\cdots$};
        \node[black, right] at (m-4-2.east) {$\cdots$};
        \node[blue, right] at (m-3-4.east) {$B[n]$};
        \node[red, left] at (m-2-1.west) {$A[n]$};
        \node[text=violet!80!black,font=\small] (1) at (0,0) {$A[n]\cap B[n]$};
\end{tikzpicture}
\end{minipage}
\hfill
\begin{minipage}[c]{0.48\textwidth}
\centering
\hspace{-0mm}\begin{tikzpicture}
\node (3) at (2.4,1.2) {$\color{blue}\textup{Sym}\big({\color{blue}{B[n]}}\big)$};
\node[text=violet!80!black] (1) at (0,0) {$\textup{Sym}\big(A[n]\cap B[n]\big)$};
\node (4) at (0,2.4) {$\textup{Sym}\big(\color{black}{\{1,\dots,N\}}\big)$};
\node (2) at (-2.4,1.2) {$\color{red}\textup{Sym}\big({\color{red}{A[n]}}\big)$};
\draw[black, thick] (1)--(2);
\draw[black, thick] (1)--(3);
\draw[black, thick] (2)--(4);
\draw[black, thick] (3)--(4);
\end{tikzpicture}
\end{minipage}
\caption{Illustration of overlapping sets $A[n]$ and $B[n]$
in the random matrix setting (left) and the random partition setting (right).}
\label{OverlappingSets}
\end{figure}
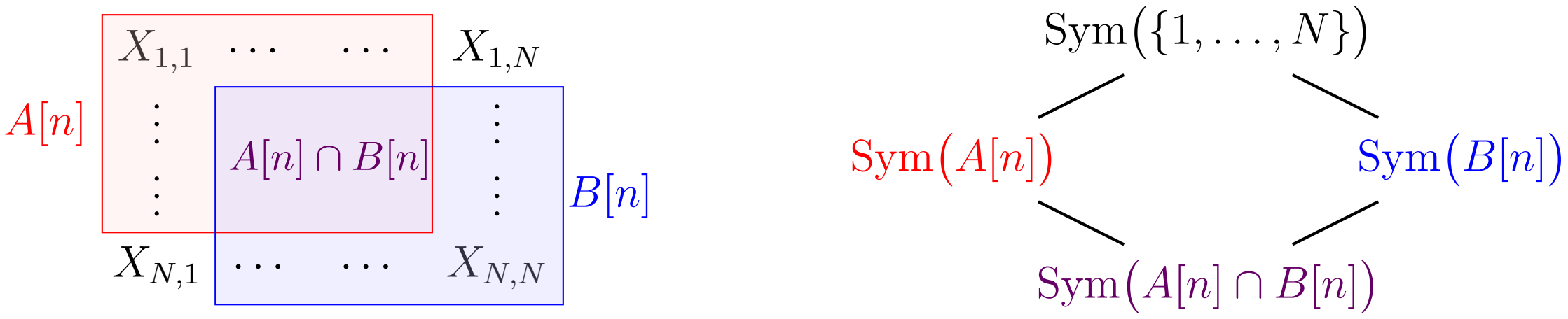

In the random partition setting we are interested in $\C[S_N]$ the group algebra of the symmetric group $S_N$. We fix $\delta_e$, the normalized regular character of the symmetric group $S_N$, defined by $\delta_e(\sigma)=1$ if $\sigma=e$, and $0$ in any other case, and extend it linearly to $\C[S_N]$. For each $x\in \C[S_N]$ define $\tau(x)=\delta_e(x)$, this algebra equipped with the conjugate-linear extension of the inverse defines an algebra of observables. While $\C[S_N]$ cannot be realized as a classical probability space, it contains commuting observables that can be related to classical distributions over integer partitions. 

The Plancherel distribution on integer partitions $\lambda$ of $n$ is defined to be $\Prob(\lambda)=\dim(\lambda)^2/n!$ where $\dim(\lambda)$ is the number of standard Young tableaux of shape $\lambda$. For each integer $n$ this distribution is naturally associated to the regular character of the symmetric group on $n$ elements $\delta_e$, see \cite{Ke03,HoO,Me}. More precisely, the action of the center of the algebra of the symmetric group $Z\big(\C[S_n]\big)$ on $S_n$ allows us to extract probabilistic observables of a random partition under the Plancherel distribution. 

Given a nested sequence of sets $\big\{A[n]\big\}_{n\in\N}$ of integers, one can construct a chain of symmetric groups as
\begin{equation*}
S_{A[1]}\subseteq S_{A[2]}\subseteq S_{A[3]}\subseteq \cdots \subseteq S_{A[n]},
\end{equation*}
and the branching rule induces a coupling by means of transition probabilities between random partitions of different sizes. This coupling is the Plancherel growth process, a Markov process on the set of integer partitions defined with initial state the empty partition and with transition probabilities given by 
\begin{equation*}
    p(\mu,\lambda):=\begin{cases}
        \frac{\dim(\lambda)}{(|\mu|+1)\dim(\mu)} & \textup{ if } \mu \nearrow \lambda,\\
        0 &\, \textup{otherwise,}
    \end{cases}
\end{equation*}
where $|\mu|$ is the size of the partition $\mu$, and we denote $\mu \nearrow \lambda$ when a partition $\lambda$ is constructed from a partition $\mu$ by adding a single square on a corner of $\mu$. Notably, the induced probability measure at time $n$ is precisely the Plancherel measure. In this setting, the action of a maximal commutative subalgebra of $\C[S_n]$, called the Gelfand--Tsetlin algebra, allows us to extract probabilistic observables of a random partition under the Plancherel distribution, see Lemma \ref{LemmaMomentsTransition} for further details. See \cite{OV,CST} for an introduction to the Gelfand--Tsetlin algebra. 

We are interested in observables of height functions associated with Wigner random matrices and with Plancherel random partitions. Fix $A=\big\{A[n]\big\}_{n\in \N}$ a nested sequence of sets of integers and denote by $M_{A[n]}$ the submatrix of $M$ formed by the intersections of rows and columns of $M$ indexed by $A[n]$. The height function $\textup{H}_A$ associated with a sequence $A$ is defined by 
\begin{equation}\label{eqHeightForMatrices}
    \textup{H}_A(x,t):=\#\{\textup{Eigenvalues of }M_{A[\lfloor t \rfloor]} \textup{ that are less than or equal to } x\}.
\end{equation}
Similarly, in the random partition setting, each finite subset $A[n]$ induces a random Plancherel partition $\Lambda_A\big(n\big)$ associated to the symmetric group $S_{A[n]}$. The height function $\textup{H}_A$ associated with a sequence $A$ is defined by
\begin{equation}\label{eqHeightForPartitions}
    \textup{H}_A(x,t):=\#\{\textup{Boxes in the }x\textup{th  diagonal of } \Lambda_A\big({\lfloor t \rfloor}\big)\}.
\end{equation}

Here $\textup{H}_A(x,t)$ is naturally extended to $x\in\R$ by linear interpolation between consecutive integers. We will be interested in observables of the form
\begin{equation*}
    \int_\R x^k\, \big(\textup{H}_A(x,t)-\E \textup{H}_A(x,t)\big)\,dx, \hspace{2mm}\,\textup{ for each triplet }\, (A,t,k).
\end{equation*}

Here the expectation is taken with respect to the marginal distribution over each sequence $A$. In the random partition setting, observables associated with overlapping, non-nested subsets do not necessarily commute. That is, the random partition setting corresponds to a non-commutative coupling. In particular, their joint moments may depend on the ordering of the observables, which immediately gives the following proposition.

\begin{proposition}[Nonexistence of a classical realization]\label{PropositionNonfeasibilityOfPlancherel}
In the random partition setting above, height function observables associated with intersecting, non-nested subsets have no classical probability space realization that preserves all their joint moments.
\end{proposition}

We want to describe the interactions between different height functions induced by the random matrix and random partition settings. For this reason we introduce a Lie bracket on the algebra of observables that allows us to describe the non-commutative corrections.

\begin{definition}\label{DefOfObservableBracket}
Given $\mathcal{A}$ an algebra of observables, we define a \textbf{Lie bracket} to be a bilinear map $[\cdot,\cdot]:\mathcal{A}\times\mathcal{A}\to \mathcal{A}$, such that for any observables $a,b,c \in \mathcal{A}$ we have
\begin{itemize}
    \item (Antisymmetry) $[a,b]=-[b,a]$.
    \item (Jacobi identity) $\big[a,[b,c]\big]+\big[b,[c,a]\big]+\big[c,[a,b]\big]=0$. 
    \item (Leibniz identity) $[a,bc]=[a,b]c+b[a,c]$.
    \item (Involution compatibility) $[a,b]^*=[a^*,b^*]$.
\end{itemize}
\end{definition}

In the symmetric group algebra a natural Lie bracket is the commutator,
\begin{equation*}
[x,y]=i(xy-yx)\,\hspace{2mm} \textup{ for }\hspace{2mm}x,y\in\C[S_N].
\end{equation*}
In the algebra of polynomial complex-valued functions on Hermitian matrices a natural Lie bracket is the Lie--Poisson bracket, see \cite[Section 1.3]{MR99} for an introduction.
\begin{equation*}
[F,G](M)=i\textup{tr}\big(\nabla F(M)\nabla G(M)M-\nabla G(M)\nabla F(M)M\big)\,\hspace{2mm} \textup{ for }\hspace{2mm}F,G\in\textup{Pol}(\mathcal{H}_N,\C).
\end{equation*}

Importantly, in both settings, the Lie bracket of height function observables associated with nested subsets, or with disjoint subsets, vanishes. For example the Lie bracket of observables of the same height function vanishes. This will be explained in more detail in the preliminaries of Section \ref{sectionRandomPartitionSetting} and Section \ref{sectionRandomMatrixSetting}.

\subsection{Main result I: Coupling of Gaussian free fields}\label{SectionMainResult1}

We now describe the first level of the Gaussian hierarchy induced by the fluctuations of the height functions in each setting. Indeed, for a fixed sequence $A$, the fluctuations are given by a variant of the Gaussian free field. We refer the reader to \cite{Sh07,PW} for a detailed introduction to the Gaussian free field. The fluctuations of (\ref{eqHeightForMatrices}) for $(a,b)=(0,2)$ and of (\ref{eqHeightForPartitions}) are given by a generalized Gaussian field on the upper half-plane $\mathbb{H}:=\{z\in \C:\Im(z)>0\}$ with covariance kernel
\begin{equation}\label{EquationCovarianceCGFF}
\frac{-1}{2\pi}\ln\Biggr| \frac{z-w}{z-\bar{w}}\Biggr|
-\frac{\min\big(|z|^2,|w|^2\big)}{\pi}\Im\Big(\frac{1}{z}\Big)\Im\Big(\frac{1}{w}\Big).
\end{equation}
This covariance kernel corresponds to a conditioned Gaussian free field.

\begin{proposition}\textup{(}\cite[Theorem 1.6]{Ra26}\textup{)}\textup{\textbf{.}}
The generalized Gaussian field with covariance kernel given by equation (\ref{EquationCovarianceCGFF}) can be identified as a Gaussian free field $\mathfrak{G}$ conditioned to have first Fourier mode zero, that is,
\begin{equation*}
    \int_0^\pi \mathfrak{G}(\sqrt{t}e^{i\theta}) \sin(\theta)\,d\theta=0,\hspace{2mm} \textit{ for all } t>0.
\end{equation*}
\end{proposition}

We are interested in the joint fluctuations of these height functions for several sequences of sets. To describe the joint fluctuations we need to control their asymptotic overlap. More precisely, we define a family of overlapping sets as follows. 

\begin{definition}\label{DefGoodFamily}
Let $\{A_j\}_{j\in I}$ be a collection of sequences of nested sets $A_j[n]\subseteq A_j[n+1]\subseteq \N$ with $\#A_j[n]=n$. We say that it is a \textbf{good family at level} ${2}$ if for any $j_1,\,j_2\in I$ and $t_1,t_2>0$ there exists a limit
\begin{equation*}
\alpha(j_1,t_1;j_2,t_2):=\lim_{n\to\infty} \frac{\#A_{j_1}\big[\lfloor t_1n\rfloor\big]\cap A_{j_2}\big[\lfloor t_2 n\rfloor\big]}{n}.
\end{equation*}
\end{definition}

\begin{example}\label{FirstExample}
For $I=\{1,2,3,4\}$, a good family at level 2 can be obtained by letting $A_j[n]$ be the first $n$ elements of the sequences
\begin{equation*}
    A_1=\{1,2,3,\dots\},\quad A_{2}=\{2,4,6,\dots\},\quad A_{3}=\{1,3,5,\dots\}\quad A_{4}=\{1,2,5,6,9,10,\dots\}.
\end{equation*}
Here $A_1$ consists of all positive integers, $A_2$ of even integers, $A_3$ of odd integers, and $A_4$ of integers equal to $1$ or $2$ modulo $4$. In particular we have that for any $t_1,t_2>0$, $\alpha(1,t_1;3,t_2)=\min(t_1/2,t_2)$, $\alpha(2,t_1;3,t_2)=0$, and $\alpha(2,t_1;4,t_2)=\tfrac{1}{2}\min(t_1,t_2)$.
\end{example}

Note that in Definition \ref{DefGoodFamily} the set $I$ can be infinite. Each good family of sequences $\{A_j\}_{j\in I}$ induces a collection of correlated Gaussian fields.  That is, consider a disjoint union of upper half-planes $\mathbb{H}(I):=\bigsqcup_{j\in I} \mathbb{H}_j$, in the rest of the paper whenever we consider $z_1,\dots,z_m\in \mathbb{H}(I)$ we denote by $j_r$ the index such that $z_r\in \mathbb{H}_{j_r}$ for each $1\leq r \leq m$. Denote $\alpha_{12}=\alpha(j_1,|z_1|^2;j_2,|z_2|^2)$, we introduce a covariance kernel $K$ on $\mathbb{H}(I)\times \mathbb{H}(I)$ defined by
\begin{equation*}
    K(z_1,z_2)=\frac{1}{2\pi}\ln\Bigg|\frac{\alpha_{12}-z_1z_2}{\alpha_{12}-z_1\overline{z}_2}\Bigg|-(1-a)\frac{\alpha_{12}}{\pi}\Im\Big(\frac{1}{z_1}\Big)\Im\Big(\frac{1}{z_2}\Big)-(2-b)\frac{\alpha_{12}^2}{2\pi}\Im\Big(\frac{1}{z_1^2}\Big)\Im\Big(\frac{1}{z_2^2}\Big).
\end{equation*}
Note that when $j_1=j_2$ and $(a,b)=(1,2)$, the kernel $K$ is the kernel of a Gaussian free field. When $j_1=j_2$ and $(a,b)=(0,2)$, the kernel $K$ is the kernel of the conditioned Gaussian free field of equation (\ref{EquationCovarianceCGFF}). More generally, for $j_1=j_2$ and arbitrary $(a,b)$ the resulting kernel corresponds to a Gaussian free field with the first two Fourier modes perturbed, see \cite[Theorem 1.6]{Ra26} for a precise statement. 

This allows us to construct a collection of correlated Gaussian fields $\mathfrak{H}_1$ with covariance kernel $K$ as above, whose existence is ensured by Proposition \ref{PropKernelIsWellDefined}. While $\mathfrak{H}_1$ is $(a,b)$-dependent, when taking the limit of random partitions we always obtain the $(0,2)$-variant of $\mathfrak{H}_1$. To describe the first level fluctuations, we need to identify the upper half-plane with the interior of a parabola.
\begin{equation*}
\Omega:\mathbb{H}\to \{(x,y): y> x^2/4\},\,\hspace{3mm}\Omega(z)=\big(x(z),y(z)\big)=(2\text{Re}(z),|z|^2).
\end{equation*} 

This map allows us to define each Gaussian field inside the parabola, and hence to state our main results. Denote by $\mathfrak{H}_{1}^\Omega$ the pullback of $\mathfrak{H}_1$ on $\mathbb{H}(I)$ induced by the map $\Omega^{-1}$ on each upper half-plane $\mathbb{H}_j$.

\begin{theorem}\label{TheoremFirstLevel}
Let $\{A_j\}_{j\in  I}$ be a good family at level 2, and $\textup{H}$ be either the height function associated to  $(a,b)$-Wigner random matrices in (\ref{eqHeightForMatrices}), or to Plancherel random partitions in (\ref{eqHeightForPartitions}) with $(a,b)=(0,2)$, then
\begin{equation*}
    \sqrt{\pi}\Big[\textup{H}_{A_{j_1}}(\sqrt{n}x,nt)-\E\textup{H}_{A_{j_1}}(\sqrt{n}x,nt)\Big]\to \mathfrak{H}_1^\Omega(x,t), \hspace{1mm} \text{ as }  \hspace{1mm} n\to \infty.
    \end{equation*}
That is, as $n \to \infty$, the collection of observables
\begin{equation*}
\sqrt{\pi}\int_\R x^k \Big[\textup{H}_{A_{j_1}}(\sqrt{n}x,nt)-\E\textup{H}_{A_{j_1}}(\sqrt{n}x,nt)\Big]\,dx
\end{equation*}
jointly converges, in the sense of moments, to 
\begin{equation*}
\int\limits_{\substack{z_1\in \mathbb{H}_{j_1},\, |z_1|^2=t}} x(z_1)^k \mathfrak{H}_1(z_1)\frac{dx(z_1)}{dz_1}\,dz_1, \hspace{5mm}\textup{where }\hspace{1mm} x(z)=2\Re(z).
\end{equation*}
\end{theorem}

One of the interesting aspects of this result is that while  for distinct values $j_1,j_2\in I$ the height functions $\textup{H}_{A_{j_1}}$ and $\textup{H}_{A_{j_2}}$ do not necessarily commute in the random partition setting, in the limit $n\to \infty$ we do recover a commutative object. The phenomenon described in Theorem \ref{TheoremFirstLevel} can be interpreted as a symmetric group analogue of what Borodin and Bufetov obtained for the unitary group in \cite{Bo,BB14}. In their setting the resulting Gaussian field $\mathfrak{H}_1$ corresponds to the case $(a,b)=(1,2)$. Here we go beyond the fluctuation of the height function and analyze the non-commutative corrections.  

Note that Definition \ref{DefGoodFamily} is a simplified version of the one introduced by Borodin in \cite[Page 3]{Bo}, there the sequences $A_j$ can depend on the scaling parameter $n$. For simplicity, we work fixed sequences, but we expect the main results of this paper to remain valid in the general setting. We illustrate this behavior with the following example.

\begin{example}\label{ExampleOverlappingGFFs}
We now explain how the overlapping structure of the good families of sets can change the resulting correlated Gaussian fields. Fix $r\geq 1$ and let
\begin{equation*}
A_1[n]=\{1,2,\dots,n\}\, \textit{ and }\, A_2[n]=\begin{cases}
\{r+1-n,\dots,r\}, & n\leq r,\\
\{1,2,\dots,n\}, & r<n.
\end{cases}    
\end{equation*}
When choosing the parameter $r$ to depend on $n$ by means of some parameter $p>0$, so that $r=\lfloor p  n\rfloor$, then we obtain that
\begin{equation*}
    \alpha_{1,2}(t_1,t_2)=\begin{cases}
        \max(0,t_1+t_2-p), & t_1,t_2\leq p,\\
        \min(t_1,t_2), & p\leq \max(t_1,t_2).
    \end{cases}
\end{equation*}

In the random matrix setting with $(a,b)=(1,2)$ this will induce two correlated Gaussian free fields that are completely independent in the region $|z|^2\leq p/2$, identical on the region $|z|^2>p$ and become increasingly correlated as $|z|$ increases in the region $p/2<|z|^2<p$. In Figure \ref{FigureOverlappingGFFs} we show a sample of these two correlated Gaussian free fields for $\sqrt{p}=0.65$ on the unit square $|\Re(z)|<0.5$ and $\Im(z)<1$.

\begin{figure}[h!]
    \centering
    \includegraphics[width=0.44\textwidth]{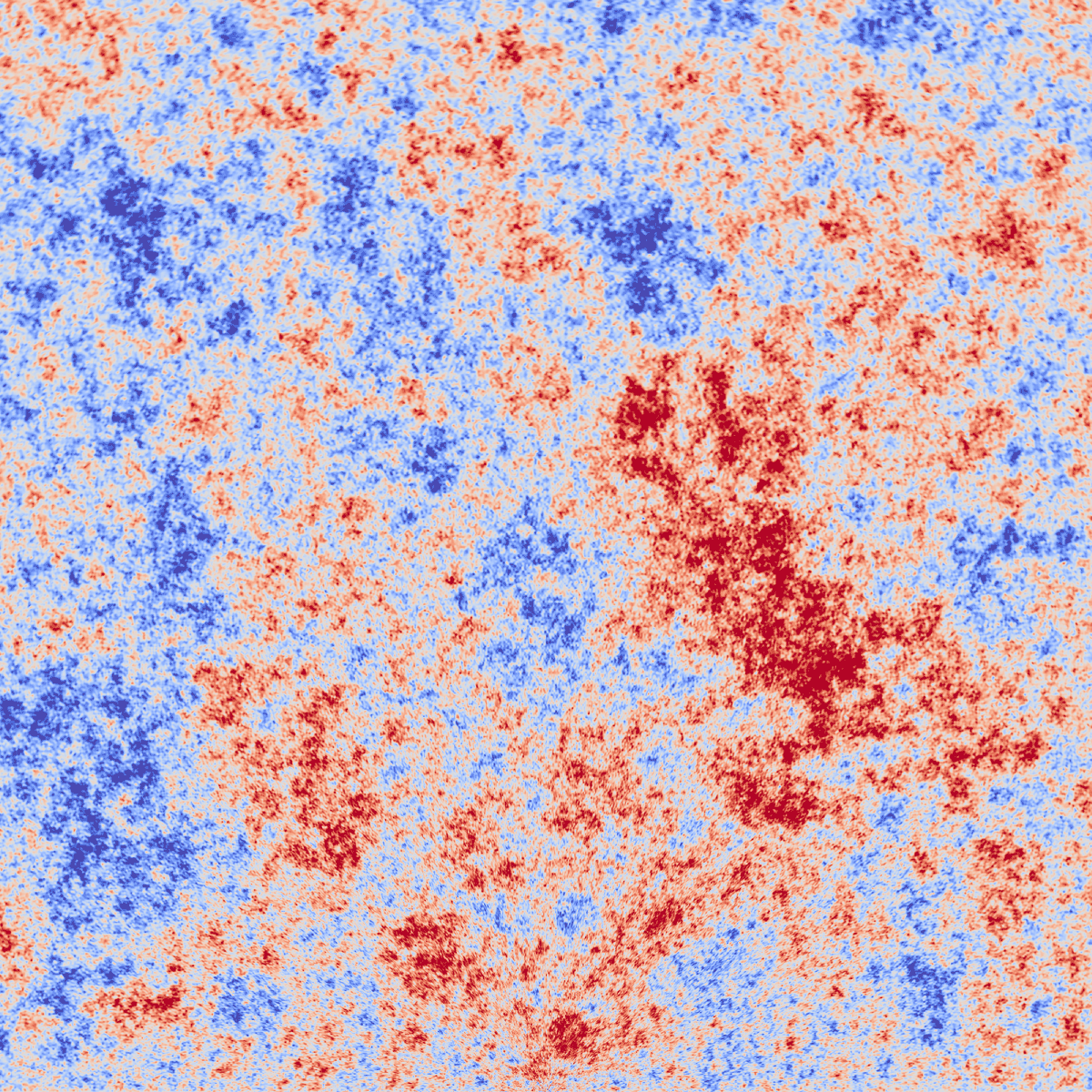}
    \hfill
    \includegraphics[width=0.44\textwidth]{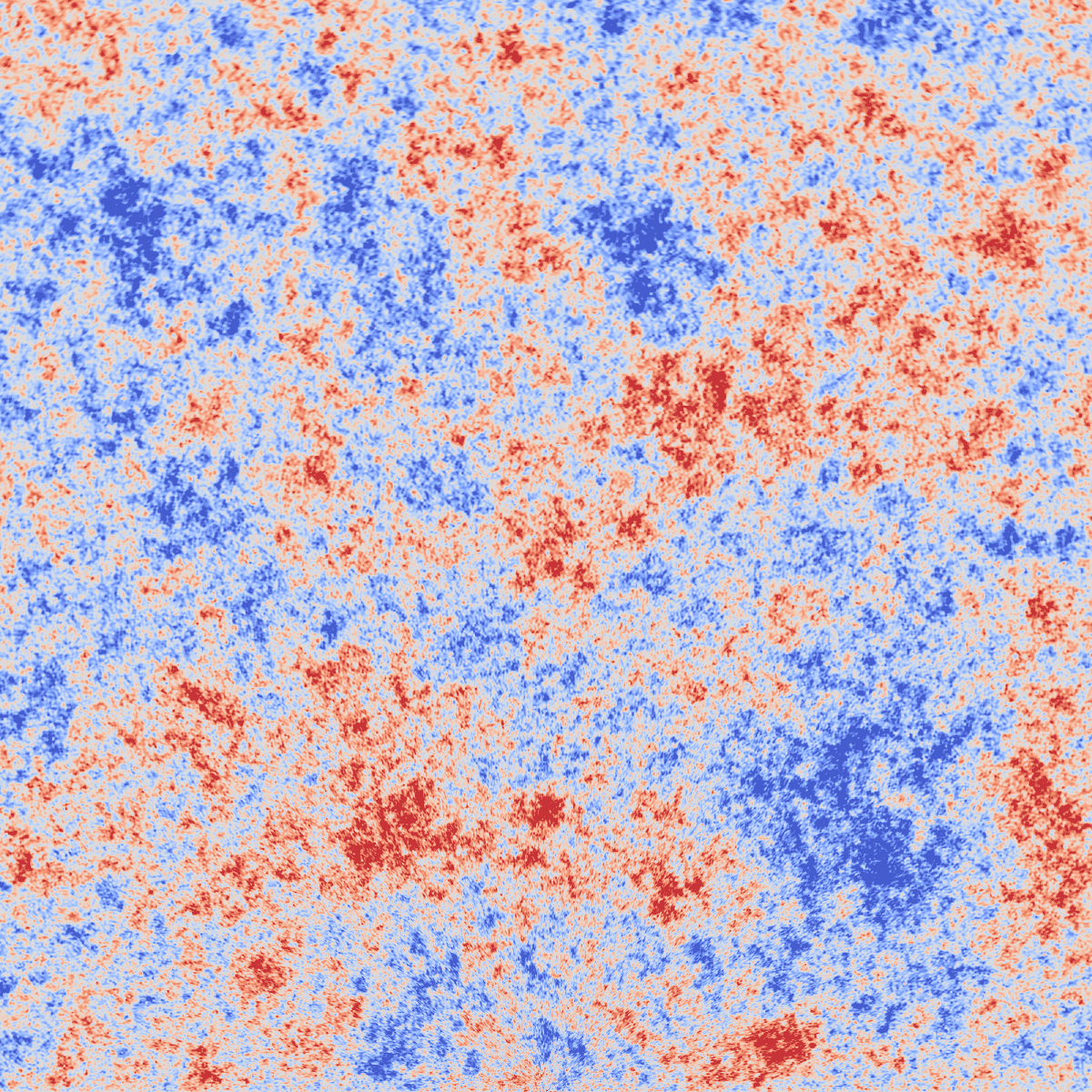}
    \caption{Correlated Gaussian free fields arising from Example \ref{ExampleOverlappingGFFs} with $A_1$ (left) and $A_2$ (right) on the unit square at the origin.}
    \label{FigureOverlappingGFFs}
\end{figure}
\end{example}

\subsection{Main result II: Fluctuations of Lie brackets}\label{SectionMainResult2} 
We are now interested in describing the fluctuations induced by the overlapping interaction obtained from two height functions. We will postpone a full description of the Gaussian hierarchy to Section \ref{SectionHigherOrderCorrections} and here we describe the second level of the hierarchy, corresponding to the fluctuations of $\big[\textup{H}_{A_{1}}(x_1,t_1),\textup{H}_{A_{2}}(x_2,t_2)\big]$. We start by generalizing Definition \ref{DefGoodFamily}.

\begin{definition}\label{DefGoodFamilyForGeneralk}
Let $m\geq 1$ be an integer and $\{A_j\}_{j\in I}$ be a collection of sequences of nested sets $A_j[n]\subseteq A_j[n+1]\subseteq \N$ with $\#A_j[n]=n$. We say that it is a \textbf{good family at level} $\textcolor{black}{m}$ if for any $j_1,\dots,j_m\in I$ and $t_1,\dots,t_m>0$ there exists a limit
\begin{equation*}
\alpha(j_1,t_1;j_2,t_2;\dots;j_m,t_m):=\lim_{n\to\infty} \frac{\# \bigcap_{r=1}^m A_{j_r}\big[\lfloor t_r n\rfloor\big]}{n}.
\end{equation*}
We say that it is a \textbf{good family at level} $\textcolor{black}{\infty}$ if it is good at level $m$ for any $m\geq 1$. 
\end{definition}

Note that a good family at level $m$ is also a good family at every level $1\leq r\leq m$. The definition above can be naturally related to the level in the Gaussian hierarchy, this will be described in detail in Section \ref{SectionHigherOrderCorrections}. We now describe the covariance structure of the second level correction field. First, for any multivariate complex function $f$ introduce the conjugate difference operator $\Delta$ given by
\begin{equation*}
\Delta_j f(z_1,\dots,z_m)=f(z_1,\dots,z_j,\dots,z_m)-f(z_1,\dots,\overline{z_j},\dots,z_m).
\end{equation*}
Furthermore, we simplify the notation by denoting for each finite set $F$ of integers $\alpha_F=\alpha \big( (j_s,|z_s|^2)_{s\in F} \big)$. Now consider the product of two disjoint unions of upper half-planes $\mathbb{H}^2(I):=\mathbb{H}(I)\times\mathbb{H}(I)$, we introduce a covariance kernel on $\mathbb{H}^2(I)\times \mathbb{H}^2(I)$, defined by
\begin{equation}\label{EquationCovarianceKernel2ndLevelCorrectionField}
 K(z_1,z_2,z_3,z_4)=\frac{1}{8\pi^2}\textup{Det}\begin{bmatrix}
\alpha_{13}&\alpha_{14} &\alpha_{134} \\
\alpha_{23} & \alpha_{24} & \alpha_{234} \\
\alpha_{123}&\alpha_{124} &\alpha_{1234}
\end{bmatrix}\Delta_1\Delta_2\Delta_3\Delta_4 \frac{z_1z_2z_3z_4}{\prod\limits_{1\leq r< s\leq 4} (z_rz_s-\alpha_{rs})}. 
\end{equation}
Note that if either $j_1=j_2$ or $j_3=j_4$, the kernel $K$ vanishes. This is expected, as the Lie bracket of observables associated with the same sequence vanishes. We use the function $K$ of equation (\ref{EquationCovarianceKernel2ndLevelCorrectionField}) to define the second level of the Gaussian hierarchy. The existence of a Gaussian field $\mathfrak{H}_2$ with covariance kernel $K$ is ensured by Proposition \ref{PropKernelIsWellDefined}. As before, we need to consider the pullback of $\mathfrak{H}_2$ under $\Omega^{-1}$ that we denote  $\mathfrak{H}_2^\Omega$ to state the result.

\begin{theorem}\label{MainTheorem2}
Let $\{A_j\}_{j\in  I}$ be a good family at level $4$, and $\textup{H}$ be either the centered height function associated to  $(a,b)$-Wigner random matrices in (\ref{eqHeightForMatrices}), or to Plancherel random partitions in (\ref{eqHeightForPartitions}) with $(a,b)=(0,2)$, then
\begin{equation*}
    \pi \sqrt{n} \Big[\textup{H}_{A_{j_1}}(\sqrt{n}x_1,nt_1),\textup{H}_{A_{j_2}}(\sqrt{n}x_2,nt_2)\Big]\to \mathfrak{H}_2^\Omega(x_1,t_1,x_2,t_2), \hspace{1mm} \text{ as }  \hspace{1mm} n\to \infty.
    \end{equation*}
That is, as $n \to \infty$, the collection of observables
\begin{equation*}
\pi \sqrt{n} \Bigg[\int_\R x_1^{k_1} \textup{H}_{A_{j_1}}(\sqrt{n}x_1,nt_1)\,dx_1,\int_\R x_2^{k_2}\textup{H}_{A_{j_2}}(\sqrt{n}x_2,nt_2)\,dx_2\Bigg]
\end{equation*}
jointly converges, in the sense of moments, to 
\begin{equation*}
\int\limits_{\substack{z_1\in \mathbb{H}_{j_1},\\ |z_1|^2=t_1}} \int\limits_{\substack{z_2\in \mathbb{H}_{j_2},\\ |z_2|^2=t_2}}  x(z_1)^{k_1} x(z_2)^{k_2} \mathfrak{H}_2(z_1,z_2)\frac{dx(z_1)dx(z_2)}{dz_1dz_2}\,dz_1dz_2, \hspace{5mm}\textup{where }\hspace{1mm} x(z)=2\Re(z).
\end{equation*}

Furthermore, the convergence holds jointly with the convergence of Theorem \ref{TheoremFirstLevel}, and the Gaussian fields $\mathfrak{H}_1$ and $\mathfrak{H}_2$ are independent.
\end{theorem}

Notably, unlike the first level of the Gaussian hierarchy, the second-level field $\mathfrak{H}_2$ does not depend on the Wigner parameters $(a,b)$. Additionally, the covariance kernel of the second level of the hierarchy has the algebraic symmetries of a Riemann curvature tensor, see \cite[Proposition 7.12]{Lee18}. These identities follow directly from (\ref{EquationCovarianceKernel2ndLevelCorrectionField}) or from symmetries of the covariance of two bracket observables.

\begin{proposition}
The kernel $K$ given by equation (\ref{EquationCovarianceKernel2ndLevelCorrectionField}) satisfies the following identities,
\begin{enumerate}
    \item (Skew symmetry) 
    \begin{equation*}
        K(z_1,z_2,z_3,z_4)=-K(z_2,z_1,z_3,z_4)=-K(z_1,z_2,z_4,z_3).
    \end{equation*}
    \item (Interchange symmetry)
    \begin{equation*}
        K(z_1,z_2,z_3,z_4)=K(z_3,z_4,z_1,z_2).
    \end{equation*}
    \item (First Bianchi identity) 
    \begin{equation*}
        K(z_1,z_2,z_3,z_4)+K(z_1,z_3,z_4,z_2)+K(z_1,z_4,z_2,z_3)=0.
    \end{equation*}
\end{enumerate}
\end{proposition}

\begin{remark}
Note that the presence of the conjugate difference operator is natural here. Indeed, one can write down the first level $\mathfrak{H}_1$ covariance kernel by these means
\begin{equation*}
K(z_1,z_2)=\frac{1}{4\pi} \Delta_1\Delta_2\Big(\ln\big(1-\frac{\alpha_{12}}{z_1z_2}\big)+(1-a)\frac{\alpha_{12}}{z_1z_2}+\frac{(2-b)}{2}\frac{\alpha_{12}^2}{z_1^2z_2^2}\Big).
\end{equation*}
\end{remark}

We end this section with a few examples to illustrate the kind of information that the fluctuations of Lie brackets of random matrix observables can detect, see Example \ref{ExampleMatrixAndTranspose}, and a simulation of a restriction of the second level of the Gaussian hierarchy to the upper half-plane, see Example \ref{ExampleTruncatedFourierExpansion2ndLevelField}. See also Section \ref{SectionRegularityofHierarchyTheorem} for a detailed description of its regularity, its microscopic behavior, and relation to the Gaussian free field. 

\begin{example}\label{ExampleMatrixAndTranspose}
A simple example of the kind of information that the second level field allows us to distinguish is the following. Consider a Hermitian random matrix $M$, the height functions associated to any overlapping family of nested submatrices of $M$ are identical to the height functions associated to $M^T$. That is, at the first level of the Gaussian hierarchy $M$ and $M^T$ are identical. However, at the second level of the hierarchy, it is a direct computation to verify that the Lie brackets of the height function observables have opposite signs, and hence it allows us to distinguish $M$ and $M^T$. 
\end{example}

\begin{figure}[h!]
    \centering
    \includegraphics[width=0.44\textwidth]{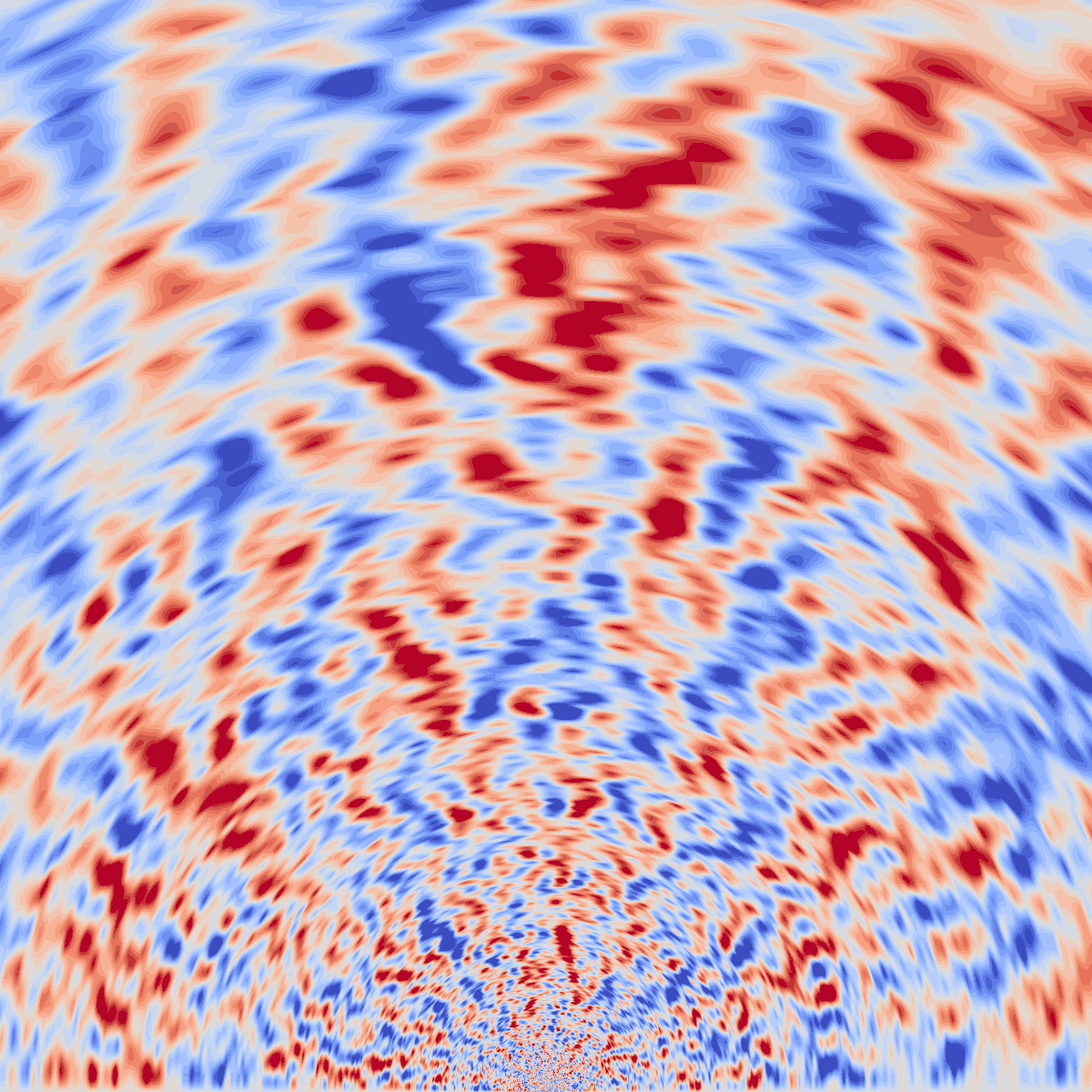}
    \hfill
    \includegraphics[width=0.44\textwidth]{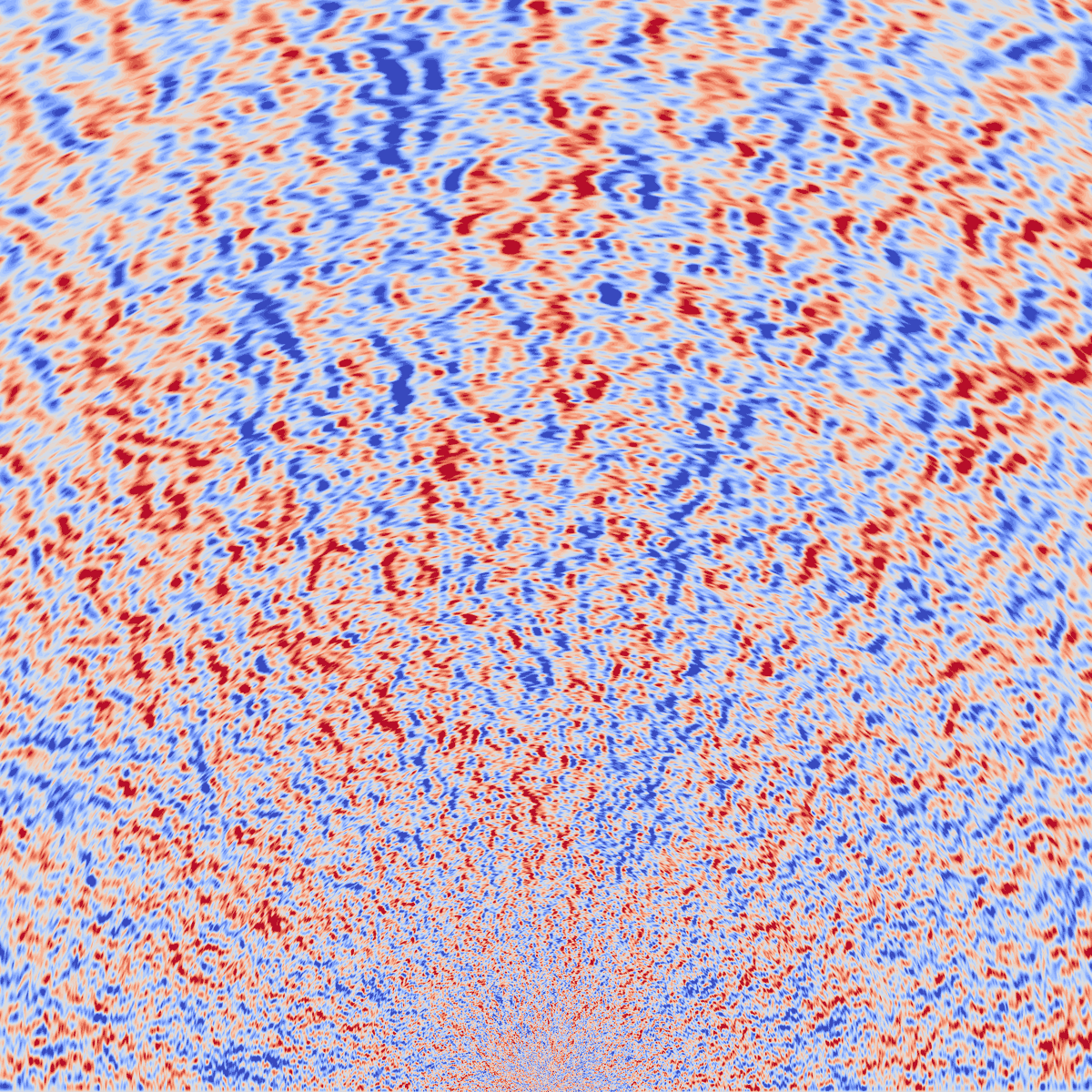}
    \caption{Truncated second level field from Example \ref{ExampleTruncatedFourierExpansion2ndLevelField} with $k_1,k_2\leq 50$ (left) and $k_1,k_2\leq 200$ (right) on the unit square $(-\tfrac{1}{2},\tfrac{1}{2})\times(0,1) \subset \mathbb{H}$.}
    \label{FigureTruncatedFourierExpansion2ndLevelField}
\end{figure}

\begin{example}\label{ExampleTruncatedFourierExpansion2ndLevelField}
Here we produce an approximation of the second level Gaussian field by truncating its Fourier expansion. Informally, one can write a formal Fourier expansion for the second level field. By denoting $z_j=\sqrt{t_j}e^{i \theta_j}$ for $j=1,2$ we have
\begin{equation*}
\mathfrak{H}_2(z_1,z_2)=\sum_{k_1,k_2=2}^\infty Y_{k_1,k_2}(t_1,t_2)\sin(k_1 \theta_1)\sin(k_2\theta_2). 
\end{equation*}
This expansion will be investigated in more detail and greater generality in Section \ref{SectionFourierEstimates}. By choosing $A_2$ and $A_4$ from Example \ref{FirstExample}, we have that $\alpha_1(t_1,t_2)=\alpha_2(t_1,t_2)=\min(t_1,t_2)$ with $\alpha_{12}(t_1,t_2)=\tfrac{1}{2}\min(t_1,t_2)$. We fix $z_1=i$ and we are interested in visualizing $z_2\to \mathfrak{H}_2(i,z_2)$ in the upper half-plane $\mathbb{H}$. We then truncate the Fourier series up to $k_1,k_2\leq 50$ and $k_1,k_2\leq 200$ and sample the resulting surface in the unit square $|\Re(z)|<0.5$ and $0<\Im(z)<1$, see Figure \ref{FigureTruncatedFourierExpansion2ndLevelField}. One may immediately notice the presence of cloudy cells in the figure stretching along logarithmic coordinates, indeed we can rigorously explain that behavior by means of Theorem \ref{MainTheorem5}, see also Example \ref{ExampleZoomingMicroscopicFields}. 
\end{example}

\subsection{Proof strategy}\label{SectionProofStrategy}

We now explain the main ideas and tools used in the proofs. 

The proofs of joint convergence to the Gaussian hierarchy in the random partition and random matrix settings follow a common strategy based on the moment method. The crucial idea consists in introducing a class of \textbf{admissible observables} for each setting. We show that observables associated with the height functions are admissible. We then prove that admissible observables are asymptotically Gaussian, in the sense that they satisfy an asymptotic Wick expansion formula. Furthermore, we prove that the class of admissible observables is closed under rescaled Lie brackets. These statements immediately imply asymptotic joint Gaussianity at all levels of the hierarchy and reduce
the proof to the computation of the limiting covariances.

In the random partition setting, we work with observables associated with Kerov's transition measure for partitions \cite{Ke}. Starting from Biane's construction \cite{Bi,Bi2}, we introduce observables associated with overlapping sets and study their asymptotic behavior relying on ideas developed in \cite{Sni3,Sni,Ra}. The computation of the covariances of iterated brackets reduces to a combinatorial problem of counting tuples of cycles with labels in prescribed sets whose product is the identity. By encoding these tuples of cycles as planar maps, we obtain a class of \textbf{interaction maps} that describe the dependence of the covariance kernel of the Gaussian hierarchy on the underlying overlapping sets. We finally translate these results to height function observables by means of the Lagrange--Bürmann formula and a linearization of the Markov--Krein transform.

In the random matrix setting, we follow the moment method \cite{AGZ,Ra26} for studying fluctuations of overlapping submatrices \cite{Bo,Bo2,Ka15}. Related fluctuations have also been studied in the framework of second-order freeness \cite{MS06,MSS07}. By enumerating paths on complete graphs, we first obtain our results for GUE-like random matrices and show that the leading contribution comes from unicyclic graphs. This observation allows us to extend our results to general $(a,b)$-Wigner random matrices. The computation of the covariances is based on a combinatorial identity that relates Lie brackets of cyclic products of matrix entries to Lie brackets of permutation cycles in the random partition setting.  Note that the relation between the combinatorics of these models has been used before to study fluctuation \cite{O,So17}.

In the regularity and microscopic setting of the Gaussian hierarchy, we start by obtaining combinatorial estimates for the covariances of its Fourier modes. In both cases, we first study the truncated Fourier series and then apply a tightness criterion of Furlan--Mourrat \cite{FM17}. The upper regularity bound follows directly from this argument. The Gaussianity of the hierarchy reduces the identification of the microscopic limit to a computation of the limiting covariance. The crucial step is a combinatorial decomposition of the interaction maps contributing to the microscopic limit into interaction maps associated with the second level of the hierarchy. Finally, we use the properties of the limiting microscopic fields to establish the sharpness of the regularity exponents.

\subsectionnotoc{Acknowledgments} I am grateful to Vadim Gorin for the very valuable discussions and corrections during the last two years. I also thank Alexei Borodin and Bálint Virág for their encouragement, and Jeremy Quastel for helpful comments. This work was partially supported by NSF grant DMS-2246449 and by the Natural Sciences and Engineering Research Council of Canada (NSERC).

\section{The Gaussian hierarchy}\label{SectionHigherOrderCorrections}

\subsection{Preliminaries}

To construct the higher levels of the Gaussian hierarchy, we introduce some notation to define the iterated Lie brackets of observables. We will use rooted ordered binary trees, for which every internal node has exactly two children. Denote by $\mathcal{T}_\ell$ the set of binary trees with $\ell$ leaves and $T^o$ the internal vertices of a tree $T
$. 

\begin{definition}
Let $\ell\geq1$ be an integer and let $a_1,\dots,a_\ell$ be observables, for each binary tree $T\in \mathcal{T}_\ell$ define the \textbf{generalized bracket} $[a_1,\dots,a_\ell]_T$ recursively as follows. If $T\in\mathcal{T}_1$ we set $[a_1]_T=a_1$. If $T$ has at least 2 leaves, we denote $T_1\in \mathcal{T}_{\ell_1}$ and $T_2\in \mathcal{T}_{\ell_2}$ the left and right subtrees attached to the root of $T$, so that $\ell=\ell_1+\ell_2$. We then define
\begin{equation*}
[a_1,a_2,\dots,a_\ell]_T=\big[[a_1,a_2,\dots,a_{\ell_1}]_{T_1},[a_{\ell_1+1},a_{\ell_1+2},\dots,a_{\ell_1+\ell_2}]_{T_2}\big].    
\end{equation*}
\end{definition}

We are interested in describing the covariance structure of two generalized brackets with given trees $T_1$ and $T_2$. Fortunately the properties of brackets in an algebra of observables strongly simplify this. For $\ell\geq 1$, define the right-nested bracket
recursively by
\begin{equation*}
[a_1]_{R}:=a_1,\,\hspace{2mm}\textup{ and }\hspace{2mm}
[a_1,\dots,a_\ell]_{R}:
=\big[a_1,[a_2,\dots,a_\ell]_{R}\big].
\end{equation*}

\begin{proposition}\label{PropertySimplificationOfCovariance}
Let $\mathcal{A}$ be an algebra of observables equipped with a bracket so that $\tau\big([a_1,a_2]\big)=0$ for any $a_1,a_2\in\mathcal{A}$. Let $\ell_1,\ell_2\geq 1$ and $\ell=\ell_1+\ell_2$. Let $T_1\in \mathcal{T}_{\ell_1}$ and $T_2\in \mathcal{T}_{\ell_2}$ be binary trees and $a_1,\dots,a_{\ell} \in \mathcal{A}$. Then we have that
\begin{equation*}
\tau\big([a_1,\dots,a_{\ell_1}]_{T_1}[a_{\ell_1+1},\dots,a_{\ell_1+\ell_2}]_{T_2}\big)=\hspace{-2mm}\sum_{\sigma\in S_{\{2,3,\dots,\ell-1\}}} \hspace{-2mm} c_\sigma \tau\big(a_1[a_{\sigma(2)},a_{\sigma(3)},\dots,a_{\sigma(\ell-1)},a_\ell]_R\big),
\end{equation*}
where each coefficient $c_\sigma \in \{-1,0,1\}$ depends only on $T_1$ and $T_2$. 
\end{proposition}
\begin{proof}
A direct application of the Leibniz identity, antisymmetry
and the hypothesis gives
\begin{equation}\label{EquationIdentityDecomposition}
\tau\big([a_1,a_2]a_3\big)=\tau\big(a_1[a_2,a_3]\big).
\end{equation}
Additionally, the Jacobi identity jointly with antisymmetry implies
\begin{equation}\label{EquationJacobiRightNestedBracket}
\big[[a_1,a_2],a_3\big]=\big[a_1,[a_2,a_3]\big]-\big[a_2,[a_1,a_3]\big].
\end{equation}

Note that both identities allow us to move brackets from left to right. By recursively applying identities (\ref{EquationIdentityDecomposition}) and (\ref{EquationJacobiRightNestedBracket}) starting from the leftmost leaf of tree $T_1$ we obtain the required decomposition. Note that the repeated applications of these identities produce different permutations, this ensures that each ordering of the leaves appears at most once and hence $c_\sigma \in \{-1,0,1\}$.
\end{proof}

Note that the random partition setting automatically satisfies the identity $\tau\big([a_1,a_2]\big)=0$ of Proposition \ref{PropertySimplificationOfCovariance}, this is due to the fact that for any character of the symmetric group $\chi$ we have that $\chi(a_1a_2)=\chi(a_2a_1)$. Similarly, when $M$ is a GUE random matrix one can show that the hypothesis of Proposition \ref{PropertySimplificationOfCovariance} is also satisfied. This is no longer true for arbitrary $(a,b)$-Wigner random matrices, but we will show that $\tau\big([a_1,a_2]\big)=0$ still holds asymptotically for $(a,2)$-Wigner random matrices as $N\to \infty$. This allows us to simplify the computation of the covariance as it is enough to compute the covariance of a single height function observable against a right-nested bracket. 

\begin{example}\label{Examplecomputingcovariancesbetweentrees}
In the setting of Proposition \ref{PropertySimplificationOfCovariance} a direct application of identity (\ref{EquationIdentityDecomposition}) gives
\begin{equation*}
\tau\Big([a_1,a_2][a_3,a_4]\Big)=\tau\Big(a_1[a_2,[a_3,a_4]]\Big).
\end{equation*}
Similarly, a direct application of identities (\ref{EquationIdentityDecomposition}) and (\ref{EquationJacobiRightNestedBracket}) gives
\begin{equation*}
    \tau\Big(\big[a_1,[a_2,a_3]\big][a_4,a_5]\Big)=\tau\Big(a_1[a_2,[a_3,[a_4,a_5]]]\Big)-\tau\Big(a_1[a_3,[a_2,[a_4,a_5]]]\Big).
\end{equation*}
\end{example}

\begin{figure}[h!]
\centering
\vspace{-4mm}
\includegraphics[width=0.32\textwidth]{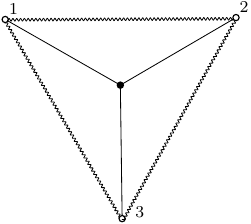}
\hspace{1cm}
\includegraphics[width=0.32\textwidth]{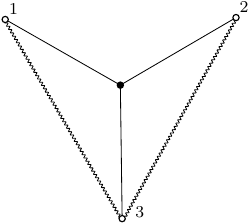}
\\
\centering
\includegraphics[width=0.32\textwidth]{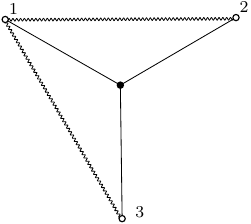}
\hspace{1cm}
\includegraphics[width=0.32\textwidth]{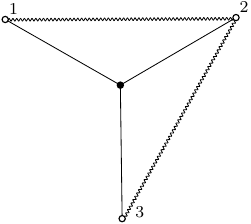}
\caption{All interaction maps for $m=3$ and $J=\emptyset$.}
\label{InteractionMaps3}
\end{figure}

\subsection{Main result III: Convergence to the Gaussian hierarchy} We are interested in the fluctuations of the generalized bracket of rescaled height functions of the form
\begin{equation*}
 \pi^{\frac{\ell}{2}}n^{\frac{\ell-1}{2}}\big[\textup{H}_{A_1}(\sqrt{n}x_1,nt_1),\textup{H}_{A_2}(\sqrt{n}x_2,nt_2),\cdots,\textup{H}_{A_\ell}(\sqrt{n}x_\ell,nt_\ell)\big]_T.
\end{equation*}

We start by describing the covariance structure of the Gaussian hierarchy and we then state the main result concerning the convergence to the Gaussian hierarchy. Note that the covariance formula for higher levels of the hierarchy requires a detailed description of the overlapping interaction between height functions. For this reason we introduce a combinatorial definition that describes possible choices for the overlapping structure. 

\begin{definition}\label{DefinitionInteractionMaps}
For each integer $m\geq 3$ and set $J\subseteq \{1,\dots,m\}$ we define $\mathcal{G}_m(J)$ the set of \textbf{interaction maps} to be the set of connected planar maps $G$ with $m$ white vertices labeled $1,\dots,m$ and a set $\mathcal{B}_G$ of unlabeled black vertices that satisfy the following conditions. 
\begin{enumerate}
    \item Each black vertex is connected to at least $3$ distinct white vertices by exactly one edge. The clockwise ordering of its neighbors agrees with the cyclic ordering obtained by listing the elements of $\{1,\dots,m\}\backslash J$ in increasing order followed by the elements of $J$ in decreasing order. The black vertices satisfy
    \begin{equation*}
        \sum_{v\in \mathcal{B}_G} \big(\deg(v)-2\big)=m-2.
    \end{equation*}
    \item Every remaining edge joins two distinct white vertices. Denote that set of edges as $\mathcal{E}_G$. Additionally, every white vertex has degree at least $2$ and we allow parallel edges between white vertices. No face has degree $2$. 
\end{enumerate}
For each black vertex $v\in \mathcal{B}_G$ denote $\mathcal{N}(v)$ the set of labels of the neighbors of $v$.
\end{definition}

The definition above encodes the different interactions of the height functions as follows. First, $J$ and the induced cyclic ordering encode a possible ordering of the height functions in the generalized bracket. Then each edge between white vertices encodes the overlapping interaction between two height functions, while black vertices encode the overlapping interactions between $3$ or more height functions. We now give several examples of interaction maps. 

\begin{figure}[h!]
    \centering
    \vspace{-2mm}
    \includegraphics[width=0.27\textwidth]{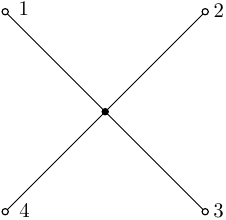}
    \hfill
    \includegraphics[width=0.27\textwidth]{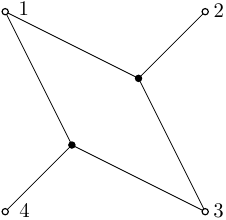}
    \hfill
    \includegraphics[width=0.27\textwidth]{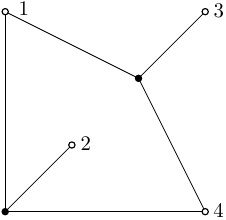}
    \caption{The three possible configurations of black vertices
    for $m=4$.}
    \label{InteractionMaps4}
\end{figure}

\begin{example}\label{ExampleInteractionMaps3m}
For $m=3$ there are only two possible cyclic orderings induced by $J$ and there is necessarily a single black vertex that connects all $3$ white vertices. Since each white vertex has degree at least $2$ we need to add additional edges, there are $4$ different ways to do that, see Figure \ref{InteractionMaps3}, and hence a total of $8$ interaction maps for all possible cyclic orderings of the labels of the white vertices. 
\end{example}

\begin{example}\label{ExampleInteractionMaps4m}
For $m=4$ there is either a single black vertex of degree $4$ or two black vertices of degree $3$, additionally there are two possible configurations in the second situation. Before adding the remaining edges between white vertices we obtain a total of three possible configurations for the black vertices, see Figure \ref{InteractionMaps4}. For a fixed cyclic ordering induced by $J$, for $m=4$, one can verify that there is a total of $25$ interaction maps with a single black vertex, $136$ interaction maps with two black vertices sharing opposite white vertices, and $144$ interaction maps with two black vertices sharing consecutive white vertices. 
\end{example}

Using Definition \ref{DefinitionInteractionMaps} we can now introduce the covariance kernel governing the Gaussian hierarchy. Fix a good family at level $m$, as before, for each finite set $F$ of integers we denote $\alpha_F=\alpha \big( (j_s,|z_s|^2)_{s\in F} \big)$. Additionally for any set $F$ we denote $z_F=\prod_{j\in F} z_j$. Now consider the product of $m$ disjoint unions of upper-half planes. That is $\mathbb{H}^m(I):=\prod_{r=1}^m\mathbb{H}(I)$, we introduce a covariance kernel defined by
\begin{equation}\label{MasterEquationCovarianceKernelHierarchy}
\begin{split}
K(z_1,\dots,z_m)=-\frac{\Delta_{1}\cdots \Delta_m }{2^{m}\pi^{m/2}}\hspace{-2mm}\sum_{J \subseteq \{2,\dots,m-1\}}\hspace{-2mm} (-1)^{|J|} \hspace{-1mm} \sum_{G \in \mathcal{G}_{m}(J)} \prod_{v \in \mathcal{B}_G} \frac{\alpha_{\mathcal{N}(v)}}{z_{\mathcal{N}(v)}} \prod_{e\in \mathcal{E}_G} \frac{\alpha_{e}}{z_{e}- \alpha_{e}}.
\end{split}
\end{equation}
The existence of a Gaussian hierarchy $\mathfrak{H}$ with covariance kernel induced by equation (\ref{MasterEquationCovarianceKernelHierarchy}) is ensured by Proposition \ref{PropKernelIsWellDefined}. We first extend the kernel to arbitrary binary trees $T\in \mathcal{T}_{\ell}$ by means of Proposition \ref{PropertySimplificationOfCovariance}, for $T_1\in \mathcal{T}_{\ell_1}$ and $T_2\in \mathcal{T}_{\ell_2}$ with $m=\ell_1+\ell_2$ we have
\begin{equation*}
K_{T_1,T_2}(z_1,\dots,z_m)=\hspace{-2mm}\sum_{\sigma\in S_{\{2,3,\dots,m-1\}}} \hspace{-2mm} c_\sigma K(z_1,z_{\sigma(2)},\dots,z_{\sigma(m-1)},z_m).
\end{equation*}
Here $K_{T_1,T_2}$ denotes a covariance kernel on $\mathbb{H}^{\ell_1}(I)\times \mathbb{H}^{\ell_2}(I)$.

\begin{example}\label{ExampleInteractionMaps6m}
We show two examples of interaction maps for $m=6$ in Figure \ref{InteractionMap6}. For $G_1$ we have a black vertex $v_1$ of degree $4$ with neighbors $\mathcal{N}(v_1)=\{3,4,5,6\}$ along with two black vertices $v_2$ and $v_3$ of degree $3$ with $\mathcal{N}(v_2)=\{1,3,6\}$ and $\mathcal{N}(v_3)=\{1,2,6\}$. Additionally, we have five edges between white vertices represented by fuzzy lines, corresponding to $\{1,3\}$, $\{2,6\}$, $\{3,4\}$, $\{3,6\}$ and $\{5,6\}$. We show in Example \ref{ExampleGraphAssociatedToCycleProduct} how this map arises naturally when computing the covariance kernel of the Gaussian hierarchy. Additionally, note that this interaction map induces a factor
\begin{equation*}
\frac{\alpha_{126}}{z_{126}}\frac{\alpha_{136}}{z_{136}}\frac{\alpha_{3456}}{z_{3456}}\frac{\alpha_{13}}{z_{13}-\alpha_{13}}\frac{\alpha_{26}}{z_{26}-\alpha_{26}}\frac{\alpha_{34}}{z_{34}-\alpha_{34}}\frac{\alpha_{36}}{z_{36}-\alpha_{36}}\frac{\alpha_{56}}{z_{56}-\alpha_{56}}
\end{equation*}
in the covariance kernel formula of equation (\ref{MasterEquationCovarianceKernelHierarchy}).

\begin{figure}[h!]
    \centering
    \vspace{-3mm}
    \includegraphics[width=0.4\linewidth]{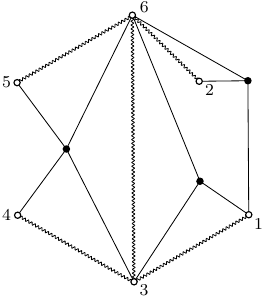}
    \hspace{15mm}
    \includegraphics[width=0.4\linewidth]{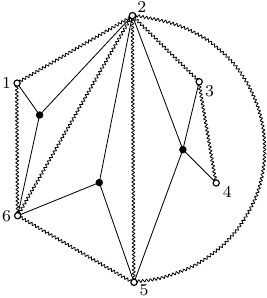}
    \caption{Interaction maps $G_1$ (left), and $G_2$ (right) from Example \ref{ExampleInteractionMaps6m}.}
    \label{InteractionMap6}
\end{figure}

We also consider an interaction map $G_2$ with one black vertex of degree $4$, two black vertices of degree $3$ and $8$ edges between white vertices. We will use this interaction map to show how the covariance kernel of the microscopic field is obtained in Example \ref{ExampleInteractionMapContributionDecomposition}.
\end{example}
\begin{proposition}\label{PropKernelIsWellDefined}
For any good family at level infinity, there exists a jointly centered Gaussian family of generalized fields over polynomial test functions
\begin{equation*}
    \mathfrak{H}:= \big\{\mathfrak{H}_T:T\in\mathcal{T}_\ell,\ \ell\geq1\big\},
\end{equation*}
where each $\mathfrak{H}_T$, for $T\in\mathcal{T}_\ell$, is defined on $\mathbb{H}^\ell(I)$, and whose joint covariance structure is given by the kernels $K_{T_1,T_2}$ above, with $b=2$ at the first level. We call $\mathfrak{H}$ the \textbf{Gaussian hierarchy}. We say that level $\ell$ of the hierarchy consists of all fields $\mathfrak{H}_T$ with $T\in \mathcal{T}_\ell$.
\end{proposition}

More generally, note that a good family at level $2m$ gives rise to the first $m$ levels of the Gaussian hierarchy. Furthermore, the realization of the Gaussian hierarchy as a family of random distributions is established in Section \ref{SectionRegularityofHierarchyTheorem}.

We simplify the notation by denoting $\mathfrak{H}_1$ and $\mathfrak{H}_2$ the first two levels of the hierarchy where $\mathcal{T}_\ell$ consists of a single element. Note that $K$ vanishes when $m$ is odd, and hence odd levels are independent of even levels. As before, we consider the pullback of $\mathfrak{H}_T$ under $\Omega^{-1}$ that we denote $\mathfrak{H}_T^\Omega$.

\begin{theorem}\label{MainTheorem3}

Let $\{A_j\}_{j\in  I}$ be a good family at level $2m$, and $\textup{H}$ be either the centered height function associated to $(a,2)$-Wigner random matrices in (\ref{eqHeightForMatrices}), or to Plancherel random partitions in (\ref{eqHeightForPartitions}) with $(a,b)=(0,2)$, then as $n\to \infty$
\begin{equation*}
     \pi^{\frac{\ell}{2}}n^{\frac{\ell-1}{2}}\big[\textup{H}_{A_{j_1}}(\sqrt{n}x_1,nt_1),\textup{H}_{A_{j_2}}(\sqrt{n}x_2,nt_2),\cdots,\textup{H}_{A_{j_\ell}}(\sqrt{n}x_\ell,nt_\ell)\big]_T\to \mathfrak{H}_T^\Omega\big(\,\vec{x},\vec{t}\,\,\big).
    \end{equation*}
Here the convergence holds jointly in $1\leq \ell \leq m$ for $\vec{x}=(x_1,\dots,x_\ell)$, $\vec{t}=(t_1,\dots,t_\ell)$, $T\in \mathcal{T}_\ell$ and $j_1,\dots,j_\ell\in I$. That is, as $n \to \infty$, the collection of observables
\begin{equation*}
     \pi^{\frac{\ell}{2}}n^{\frac{\ell-1}{2}}\Bigg[\int_\R x_1^{k_1} \textup{H}_{A_{j_1}}(\sqrt{n}x_1,nt_1)\,dx_1,\cdots,\int_\R x_\ell^{k_\ell} \textup{H}_{A_{j_\ell}}(\sqrt{n}x_\ell,nt_\ell)\,dx_\ell\Bigg]_T
\end{equation*}
jointly converges, in the sense of moments, to 
\begin{equation*}
\int\limits_{\substack{z_1\in \mathbb{H}_{j_1},\\ |z_1|^2=t_1}} \hspace{-2mm}\cdots\hspace{-2mm}\int\limits_{\substack{z_\ell\in \mathbb{H}_{j_\ell},\\ |z_\ell|^2=t_\ell}} \hspace{-2mm} x(z_1)^{k_1} x(z_2)^{k_2}\cdots x(z_\ell)^{k_\ell} \mathfrak{H}_T(z_1,z_2,\dots,z_\ell)\frac{dx(z_1)\cdots dx(z_\ell)}{dz_1\cdots dz_\ell}\,dz_1\cdots dz_\ell.
\end{equation*}
Furthermore, in the random matrix setting, the joint convergence
of all even levels holds for arbitrary $(a,b)$-Wigner random
matrices, with $a\geq 0$ and $b\geq 1$, with the same limiting
Gaussian fields.
\end{theorem}

In the case $b\neq 2$ the hypothesis that $\tau\big([a_1,a_2]\big)$ is asymptotically $0$ needed to apply Proposition \ref{PropertySimplificationOfCovariance} fails, however one can show that the statement of Theorem \ref{MainTheorem3} can be adapted to this setting. The main difference for odd levels is that one needs to center the generalized bracket of height function observables and that the resulting covariance kernel will be shifted by a $b$-dependent factor. See Remark \ref{RemarkAdaptingTheorem3ToGeneralab} for further details. 

\begin{remark}
An alternative realization of the Gaussian hierarchy in the random matrix setting is given by considering a Hermitian matrix with Brownian motion entries. In this setting, the role of overlapping submatrices is played by increments of the matrices over overlapping unions of time intervals and the role of $\alpha$ is given by the Lebesgue measure of the intersection of such sets. This is analogous to the stochastic evolution of the first level studied by Borodin in \cite{Bo2}.
\end{remark}

Additionally, note that it is enough to require a sequence of sets to be good at level $\ell$ to describe the variance of any binary tree with at most $\ell$ leaves. However, to describe the full covariance structure of trees with at most $\ell$ leaves we need for the sequence of sets to be good at level $2\ell$. We show an interesting example of the Gaussian hierarchy. 

\begin{example}\label{ExampleIndependentBernoulliSample}
Suppose that independently for each $j\in I$ we choose each integer with probability $0<p<1$. Then we can define $A_j[n]$ to denote the first $n$ sampled integers for the label $j$. It is immediate that almost surely the family of sets $A_j$ is good at level infinity. Additionally, if the labels $j_r$ for $r\in F$ are pairwise distinct, then $\alpha_F=p^{\#F-1}\min_{j\in F}\{|z_j|^2\}$. We note that in this setting, the coefficients of the monomials obtained from expanding the covariance kernel of equation (\ref{MasterEquationCovarianceKernelHierarchy}) coincide, up to a constant depending on $p$, with the coefficient obtained by a single sequence of sets $A_{j}$. 

However, for a single sequence of sets, the generalized
brackets of height functions vanish in both settings. Hence we have that $K(z_1,\dots,z_m)=0$ for $m\geq 3$ when the labels $\big(j_r\big)_{r=1}^m$ are distinct. In particular, any two levels of the Gaussian hierarchy $\mathfrak{H}$ are independent when their labels are pairwise distinct.
\end{example}

We finish this section by explaining how to simplify the covariance kernel of the Gaussian hierarchy. Here we derive the case $b=2$ of Theorem \ref{MainTheorem2} from Theorem \ref{MainTheorem3}. 

\begin{example}\label{ExampleComputingCovarianceKernelLevel2}
We know from example \ref{Examplecomputingcovariancesbetweentrees} that it is enough to compute $K(z_1,z_2,z_3,z_4)$. We also know from Example \ref{ExampleInteractionMaps4m} that there are 3 configurations for black vertices, see Figure \ref{InteractionMaps4}. First note that up to reflection there are two cyclic orderings that contribute to $K$, we either have $1234$ or $1243$. For this reason it is enough to keep track of how the result changes when permuting $3$ and $4$. Consider an interaction map with a single degree $4$ black vertex. Note that for the ordering $1234$ we cannot have both diagonal edges $\{1,3\}$ and $\{2,4\}$ simultaneously, while for the ordering $1243$ we cannot have the edges $\{1,4\}$ and $\{2,3\}$ simultaneously. Hence the contribution of these $25$ interaction maps is
\begin{equation*}
\begin{split}
\frac{\alpha_{1234}}{z_{1234}}\Bigg(\frac{\alpha_{14}\alpha_{23}}{(z_{14}-\alpha_{14})(z_{23}-\alpha_{23})} \prod_{e\neq 14,23}\Big(1+\frac{\alpha_e}{z_e-\alpha_e}\Big)-\frac{\alpha_{13}\alpha_{24}}{(z_{13}-\alpha_{13})(z_{24}-\alpha_{24})}\hspace{1cm} \\ \times \prod_{e\neq 13,24}\Big(1+\frac{\alpha_e}{z_e-\alpha_e}\Big)\Bigg)\\
=\big(\alpha_{1234}\alpha_{14}\alpha_{23}-\alpha_{1234}\alpha_{13}\alpha_{24}\big)\frac{z_{1}z_2z_3z_4}{\prod_{1\leq a < b\leq 4}(z_{ab}-\alpha_{ab})}.
\end{split}
\end{equation*}
By repeating the same analysis on each of the two configurations of interaction maps with $2$ black vertices we recover Theorem \ref{MainTheorem2}. 
\end{example}

\subsection{Main result IV: Regularity and microscopic limit}\label{SectionRegularityofHierarchyTheorem}

In this section we describe the regularity and microscopic limit of the Gaussian hierarchy of Proposition \ref{PropKernelIsWellDefined}. We start by showing that the Gaussian hierarchy is invariant under rescaling. 

\begin{proposition}
Let $\ell \geq 1$, $T \in \mathcal{T}_\ell$ and $\mathfrak{H}$ the Gaussian hierarchy, then for any $\lambda>0$ 
\begin{equation*}
    \mathfrak{H}_T(\lambda z_1,\lambda z_2,\dots,\lambda z_\ell) \overset{d}{=} \lambda^{1-\ell} \mathfrak{H}_T( z_1,z_2,\dots, z_\ell). 
\end{equation*}
\end{proposition}
\begin{proof}
Start from the covariance kernel of equation (\ref{MasterEquationCovarianceKernelHierarchy}). Note that the rescaling by $\lambda$ of any $\alpha_F$ for $F$ a finite set is $\lambda^2$. On the other hand the rescaling by $\lambda$ of $z_F$ is $\lambda^{\#F}$. Hence rescaling vanishes in the factors ${\alpha_e}/({z_e-\alpha_e})$. On the other hand the factors ${\alpha_{\mathcal{N}(v)}}/{z_{\mathcal{N}(v)}}$ will induce a factor $\lambda^{2-\deg(v)}$. However we know that $\sum_{v\in\mathcal{B}_G} \big(\deg(v)-2\big)=m-2$, hence $K(\lambda z_1, \dots, \lambda z_m)=\lambda^{2-m}K(z_1,\dots,z_m)$, from which the conclusion follows.
\end{proof}

This proposition already hints that the correct regularity exponent for the Gaussian hierarchy is $1-\ell$. We prove that this is the case, to this end we use a definition of local Hölder regularity for negative exponents, see for example \cite[Definition 3.7]{Hai14}. For each open set $U\subseteq\mathbb{H}^\ell$, denote by $\mathcal{D}'(U)$ the space of distributions on $U$, the continuous dual space of $C_c^\infty(U)$ the space of smooth compactly supported test functions on $U$.

\begin{definition}\label{DefHolderRegularity}
Let $U\subseteq\mathbb{H}^{\ell}$ be an open set and $\gamma<0$. For each smooth test function $\varphi$ supported in the unit ball of $\C^{\ell}$, denote
\begin{equation*}
    \varphi_z^\lambda(w) =\frac{1}{\lambda^{2\ell}} \varphi\Big(\frac{w-z}{\lambda}\Big).
\end{equation*}
We say that a distribution $f\in\mathcal{D}'(U)$ has \textbf{local $\gamma$-Hölder regularity} if for every compact subset $C\subset U$ and every test function $\varphi$ we have that
\begin{equation*}
\limsup_{\lambda \to 0} \sup_{z\in C} \lambda^{-\gamma} \big|f(\varphi_z^\lambda)\big| < \infty.
\end{equation*}
\end{definition}

We use the following definition of Sobolev regularity \cite[Definition 1.51]{BCD11}. 

\begin{definition}\label{DefSobolevRegularity}
Let $U\subseteq\mathbb{H}^{\ell}$ be an open set and $\gamma<0$. We say that $f \in\mathcal{D}'(U)$ has \textbf{local $\gamma$-Sobolev regularity} if for every smooth test function $\varphi$ with compact support in $U$ we have that
\begin{equation*}
\int_{\C^\ell}(1+|z|^2)^\gamma \big|\widehat{\varphi f}(z)\big|^2\,dz<\infty.
\end{equation*}
Here $\widehat{\varphi f}$ denotes the Fourier transform of the tempered distribution $\varphi f \in \mathcal{S}'(U)$.
\end{definition}

We denote the space corresponding to Hölder regularity by $\mathcal{C}_{\textup{loc}}^\gamma(U)$ and to Sobolev regularity by $H_{\textup{loc}}^\gamma(U)$. Notably, both notions of regularity fall in the general notion of Besov regularity. Note that for every $\varepsilon>0$ we have that $\mathcal{C}_{\textup{loc}}^\gamma(U) \subseteq H_{\textup{loc}}^{\gamma-\varepsilon}(U)$, see Section \ref{SectionPrelimsRegularity} for further details and preliminaries. 

Fix $\ell\geq 1$ and $T \in \mathcal{T}_\ell$, to describe the regularity of the Gaussian field, we restrict $\mathfrak{H}_T$ from $\mathbb{H}^\ell(I)$ to a specific component $\mathbb{H}^\ell$. More precisely let $j_1,\dots,j_\ell \in I$, we fix $z_r \in \mathbb{H}_{j_r}$ so that $\mathfrak{H}_T$ is a Gaussian field in $\prod_{r=1}^\ell \mathbb{H}_{j_r}$. We can now state the regularity theorem.

\begin{theorem}\label{MainTheorem4}
Let $\ell\geq 2$ and $T\in \mathcal{T}_\ell$. For each $\mathfrak{H}_T$ on a specific component of the Gaussian hierarchy, let $O$ be the open set defined by
\begin{equation*}
O:=\Big\{(z_1,\dots,z_\ell)\in  \mathbb{H}^\ell: 0<\alpha_{sr}\big(|z_s|^2,|z_r|^2\big)<\min\big(|z_s|^2,|z_r|^2\big),\, \textit{for } 1\leq s <r \leq \ell\Big\}.
\end{equation*}
If $O\neq \emptyset$, we then have that
\begin{enumerate}
    \item Almost surely, $\mathfrak{H}_T$ has local $(1-\ell-\varepsilon)$-Hölder regularity on $O$, for every $\varepsilon>0$.
    \item Almost surely, $\mathfrak{H}_T$ does not have local $(1-\ell)$-Hölder regularity on $O$.
    \item Almost surely, $\mathfrak{H}_T$ does not have local $(1-\ell)$-Sobolev regularity on $O$.
\end{enumerate}
\end{theorem}

Notably this coincides exactly with the regularity of the $2\ell$-dimensional Gaussian free field. Additionally, note that the restriction to the open set $O$ is natural. This is easy to see in the case $\ell=2$, if we either have $\alpha_{12}=0$ or $\alpha_{12}=\min(|z_1|^2,|z_2|^2)$ then almost surely $\mathfrak{H}_2=0$. In the prelimit this corresponds to the height functions of two asymptotically disjoint sets or two asymptotically nested subsets, in both cases the height functions asymptotically commute and their Lie bracket vanishes.

\begin{example}
Following Example \ref{FirstExample}, we have that $\alpha_{12}=\min(|z_1|^2/2,|z_2|^2)$, $\alpha_{23}=0$ and $\alpha_{24}=\tfrac{1}{2}\min(|z_2|^2,|z_4|^2)$. We have that $\mathfrak{H}_2(z_1,z_2)$ vanishes when $|z_1|^2\geq2|z_2|^2$, while we can apply Theorem \ref{MainTheorem4} when $|z_1|^2<2|z_2|^2$. Similarly $\mathfrak{H}_2(z_2,z_3)=0$ for all $(z_2,z_3)\in\mathbb{H}^2$ and Theorem \ref{MainTheorem4} applies to $\mathfrak{H}_2(z_2,z_4)$ for all $(z_2,z_4)\in\mathbb{H}^2$.
\end{example}

We are now interested in the microscopic behavior of the Gaussian hierarchy. Indeed, Figure \ref{FigureTruncatedFourierExpansion2ndLevelField} obtained in Example \ref{ExampleTruncatedFourierExpansion2ndLevelField} suggests an interesting behavior in logarithmic coordinates of the hierarchy. More precisely, consider the set $O$ from Theorem \ref{MainTheorem4} and fix  $\ell\geq 2$, $T\in\mathcal{T}_\ell$ and $(z_1,\dots,z_\ell)\in O$, we are interested in the fluctuations of
\begin{equation*}
h^{\ell-1}\mathfrak{H}_T
\big(z_1e^{hw_1},\dots,z_\ell e^{hw_\ell}\big),\,
\hspace{2mm}\textup{ for }\hspace{2mm}  w_1,\dots,w_\ell\in\mathbb{C},
\end{equation*}
as $h\to 0.$ We show that these fluctuations are described by stationary scale invariant Gaussian fields. Interestingly, while the covariance kernel of equation (\ref{MasterEquationCovarianceKernelHierarchy}) depends on the overlapping structure of many sets, the covariance kernel of the microscopic limit depends only on the pairwise overlaps. We now introduce the coefficients
\begin{equation*}
\beta_{sr}:=
\frac{\alpha_{sr}(|z_{s}|^2-\alpha_{sr})(|z_{r}|^2-\alpha_{sr})}
{|z_{s}z_{r}-\alpha_{sr}|^2|z_{s}\overline{z}_{r}-\alpha_{sr}|^2}.
\end{equation*}
These coefficients play an analogous role to the one that $\alpha_{sr}$ plays in equation (\ref{MasterEquationCovarianceKernelHierarchy}). Note that we have that $\beta_{sr}>0$ when $(z_1,\dots,z_\ell)\in O$. For each internal vertex $v\in T^o$ denote $L_v$ and $R_v$ the leaves of its left and right subtrees. Denote by $\mathcal{D}(T)$ the set of spanning trees $D$ on $\{1,\dots,\ell\}$ such that, for each $v\in T^o$, exactly one edge of $D$ joins $L_v$ to $R_v$. For two binary trees $T_1, T_2 \in \mathcal{T}_\ell$ with leaves $\{1,\dots,\ell\}$, we introduce the polynomial
\begin{equation*}
P_{T_1,T_2}(x_1,\dots,x_\ell):= \prod_{j=1}^\ell x_j^{-1} \hspace{-3mm}\sum_{D\in\mathcal{D}(T_1)\cap\mathcal{D}(T_2)} \hspace{-3mm}  \varepsilon_{T_1,T_2}(D) \prod_{(s,r)\in D}\beta_{sr}x_sx_r,
\end{equation*}
where $\varepsilon_{T_1,T_2}(D)=(-1)^k$, and $k$ is the number of edges of $D$ with different left endpoints in $T_1$ and $T_2$. In particular, if $T=T_1=T_2$ then $P_{T_1,T_2}$ is denoted $P_T$ and
\begin{equation*}
P_T(x_1,\dots,x_\ell )= \prod_{j=1}^\ell x_j^{-1} \prod_{v\in T^o} \Big(\sum_{\substack{s\in L_v\\ r\in R_v}} \beta_{sr}x_sx_r\Big).
\end{equation*}
Note that $P_{T_1,T_2}$ is a homogeneous polynomial of degree
$\ell-2$ and that $P_T$ has nonnegative coefficients. Using these polynomials, we introduce a stationary covariance kernel on $\mathbb{C}^\ell\times\mathbb{C}^\ell$, given by $C_{T_1,T_2}(\vec{w},\vec{w}')=C_{T_1,T_2}(\vec{w}-\vec{w}',\vec{0})$ and
\begin{equation*}
C_{T_1,T_2}(\vec{w},\vec{0}) := \frac{1}{2\pi^\ell} \int_{(0,\infty)^\ell}P_{T_1,T_2}(x_1,\dots,x_\ell) \prod_{r=1}^{\ell} \Big(e^{-|\Re(w_r)|x_r} \cos\big(\Im(w_r)x_r\big)\Big) \,dx_1\cdots dx_\ell.
\end{equation*}

If $T=T_1=T_2$ then $C_{T_1,T_2}$ is denoted $C_T$. In Example \ref{ExamplePolynomialsPTCovarianceKernel} we show some computations of the sets $\mathcal{D}(T)$, the polynomials $P_{T_1,T_2}$ and the covariance kernels $C_{T}$. We will say that two points $\vec{z},\vec{z}\,'\in\mathbb{H}^\ell(I)$ coincide up to permutation if, after permuting their coordinates, $z_r=z'_r$ and $\alpha_{j_r,j'_r}(|z_r|^2,|z'_r|^2)=|z_r|^2$ for every $r=1,\dots,\ell$. We can now state the microscopic limit theorem.

\begin{theorem}\label{MainTheorem5}
Let $\ell\geq 2$, $T\in\mathcal{T}_\ell$ and $(z_1,\dots,z_\ell)\in O$. Then as $h\to 0$,
\begin{equation*}
h^{\ell-1}\mathfrak{H}_T \big(z_1e^{hw_1},\dots,z_\ell e^{hw_\ell}\big) \to \textup{Z}_{T}(w_1,\dots,w_\ell),
\end{equation*}
where $\textup{Z}_T$ is a centered Gaussian field on $\mathbb{C}^\ell$ with covariance kernel given by $C_T$ and the convergence is in law in the Hölder space $\mathcal{C}_\textup{loc}^{1-\ell-\varepsilon}(\C^\ell)$ for any $\varepsilon>0$. The convergence holds jointly for any finite collection of points and the limiting fields are independent unless the points coincide up to permutation in which case the covariance is given by $C_{T_1,T_2}$.
\end{theorem}

The precise meaning of convergence in a Hölder space of negative exponent will be clarified in Section \ref{SectionPrelimsRegularity}. Note that the coefficients $\beta_{rs}$ are deeply tied to the covariance structure at level $\ell=2$ of the hierarchy and hence to interaction maps with $4$ white vertices, this will be explained in more detail in Section \ref{SectionMicroscopicLimit}. Additionally, taking the microscopic limit of the truncated Fourier series of $\mathfrak{H}_T$ yields a continuous approximation of the microscopic field $\textup{Z}_T$, see Lemma \ref{LemaTruncatedFourierExpansion}.

\begin{figure}[h!]
    \centering
    \includegraphics[width=0.45\textwidth]{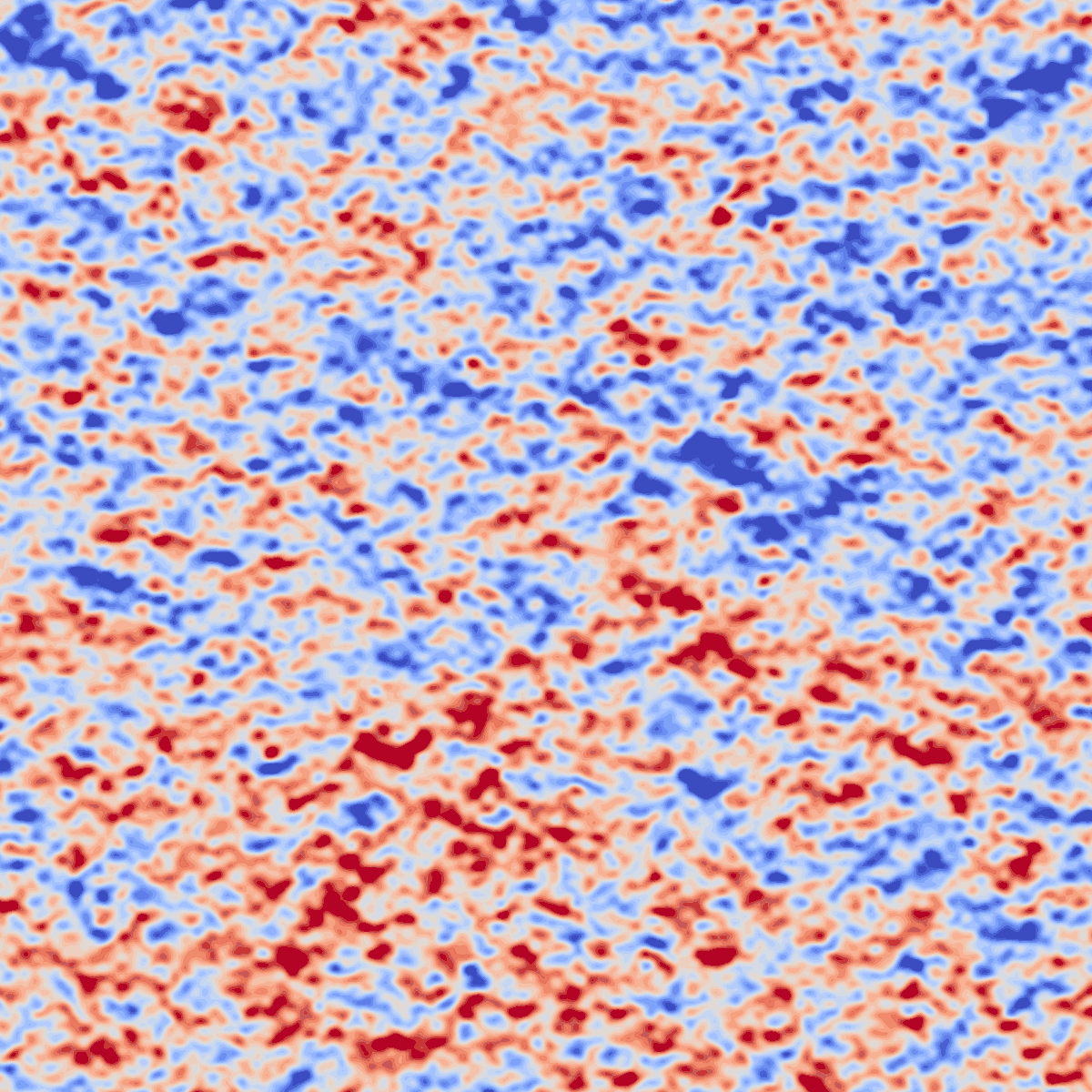}
    \hfill
    \includegraphics[width=0.45\textwidth]{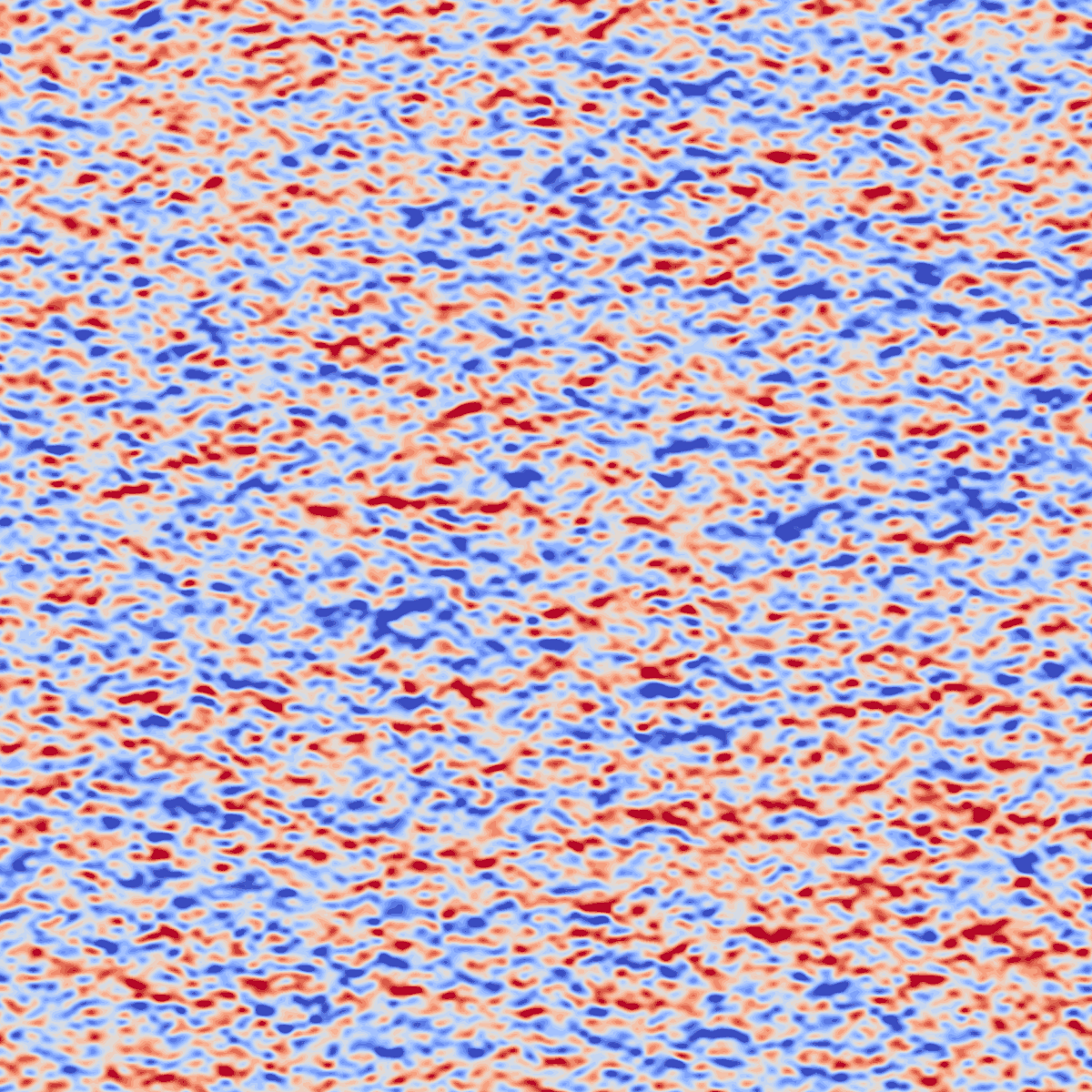}
    \caption{Microscopic field from Example \ref{ExampleZoomingMicroscopicFields} at level $2$ (left) and level $6$ (right) on the square $[-4,4]^2\subset \C$.}
    \label{FigureMicroscopicFieldLeel2and6}
\end{figure}

We now describe several properties of the limiting microscopic field of Theorem \ref{MainTheorem5}. 

\begin{proposition}\label{PropositionPropertiesMicroscopicField}
Let $\ell\geq 2$, $T\in\mathcal{T}_\ell$ and $(z_1,\dots,z_\ell)\in O$. The Gaussian field $\textup{Z}_T$ from Theorem \ref{MainTheorem5} satisfies the following properties.
\begin{enumerate}
\item (Stationarity) For every $\vec{v}\in\mathbb{C}^\ell$, $\textup{Z}_T(\vec{w}) \overset{d}{=} \textup{Z}_T(\vec{w}+\vec{v})$.
\item (Scale invariance) For every $\lambda>0$, $\textup{Z}_T(\lambda \vec{w}) \overset{d}{=} \lambda^{1-\ell}\textup{Z}_T(\vec{w})$.
\item (Regularity) Almost surely $\textup{Z}_T$ has local $(1-\ell-\varepsilon)$-Hölder regularity for every $\varepsilon>0$, but does not have local $(1-\ell)$-Hölder or local $(1-\ell)$-Sobolev regularity on $\mathbb{C}^\ell$.
\end{enumerate}
\end{proposition}

The covariance structure of the microscopic fields is closely related to that of a whole-plane Gaussian free field. This relation is more transparent in terms of their Fourier transforms. Indeed, note that we have
\begin{equation*}
\mathcal{F}\bigg[\int_0^\infty x^k e^{-x|\Re(w)|} \cos(x\Im(w))\,dx \bigg](\xi) = (2\pi)^k\frac{|\Im(\xi)|^{k+1}}{|\xi|^2}.
\end{equation*}
Hence, by expanding the polynomial $P_{T_1,T_2}$ we obtain that the Fourier transform $\widehat{C}_{T_1,T_2}$ of the covariance kernel $C_{T_1,T_2}$ is
\begin{equation}\label{EquationFourierTransformMicroscopicKernel}
\widehat{C}_{T_1,T_2}(\vec{\xi})=\frac{2^{\ell-3}P_{T_1,T_2}\big(|\Im(\xi_1)|,\dots,|\Im(\xi_\ell)|\big) \prod_{r=1}^\ell|\Im(\xi_r)|}{\pi^2\prod_{r=1}^\ell|\xi_r|^2}.
\end{equation}

On the other hand, the Gaussian free field on the plane $\mathfrak{G}$ has covariance kernel $-\tfrac{1}{2\pi}\ln|w|$ and its Fourier transform is given by
\begin{equation*}
\mathcal{F}\Big[-\frac{1}{2\pi}\ln|w|\Big](\xi) = \frac{1}{4\pi^2|\xi|^2}.
\end{equation*}

Note that the fractional directional derivative $(-\partial_\theta^2)^{(k+1)/4}$, where $\theta$ denotes the imaginary coordinate, has Fourier multiplier $(2\pi|\Im(\xi)|)^{(k+1)/2}$. For this reason, the Fourier transform of the covariance kernel of $(-\partial_\theta^2)^{(k+1)/4}\mathfrak{G}$ is $(2\pi)^{k-1}|\Im(\xi)|^{k+1}/|\xi|^2$. Hence, we obtain the following result.

\begin{proposition}
The covariance kernels $C_{T_1,T_2}$ of the microscopic
fields can be expressed as linear combinations of products
of covariance kernels of fractional directional derivatives
of the Gaussian free field. When $T_1=T_2$, the coefficients
of these linear combinations are nonnegative.
\end{proposition}

In particular, for $\ell=2$, the covariance kernel of $\textup{Z}_2$ is $2\beta_{12}$ times the product of two covariance kernels of $(-\partial_\theta^2)^{1/4}\mathfrak{G}$. Hence, by freezing one coordinate in an appropriate sense, the resulting normalized field $\textup{Z}_2^F$ coincides with a fractional directional derivative of the whole-plane Gaussian free field, that is
\begin{equation*}
   \textup{Z}_2^F \overset{d}{=} \sqrt{\beta_{12}} (-\partial_\theta^2)^{1/4}\mathfrak{G}.
\end{equation*}

\begin{example}\label{ExamplePolynomialsPTCovarianceKernel}
We now give some examples to show how to compute the polynomials $P_T$. First note that for $\ell=2$ we automatically have that $P_T(x_1,x_2)=\beta_{12}$. For $\ell=3$, consider the binary trees $T_1$ and $T_2$ corresponding to the generalized brackets $[a_1,[a_2,a_3]]$ and $[a_3,[a_1,a_2]]$, respectively. The spanning trees on $\{1,2,3\}$ are $D_1=\{(1,2),(1,3)\}$, $D_2=\{(2,1),(2,3)\}$ and $D_3=\{(3,1),(3,2)\}$ and we have that $\mathcal{D}(T_1)=\{D_2,D_3\}$ and $\mathcal{D}(T_2)=\{D_1,D_2\}$. We then have that
\begin{equation*}
P_{T_1}(x_1,x_2,x_3) = \beta_{23}\big(\beta_{12}x_2+\beta_{13}x_3\big).
\end{equation*}
Additionally, $\{D_2\}=\mathcal{D}(T_1)\cap \mathcal{D}(T_2)$. The edge $(1,2)$ has left endpoint $1$ in both trees, while $(2,3)$ has left endpoint $2$ in $T_1$ and $3$ in $T_2$. Hence $\varepsilon_{T_1,T_2}(D_2)=-1$ and
\begin{equation*}
P_{T_1,T_2}(x_1,x_2,x_3) = -\beta_{12}\beta_{23}x_2.
\end{equation*}
Finally, we can compute the integral defining the covariance kernel by means of the identity
\begin{equation*}
\int_0^\infty x^k e^{-x|u|}\cos(x\theta)\,dx = k!\Re\Big(\frac{1}{(|u|+i\theta)^{k+1}}\Big),
\end{equation*}
for $u\neq 0$. For example, at $\ell=2$ we obtain the covariance kernel
\begin{equation*}
C_T(\vec{w},\vec{0}) = \frac{\beta_{12}|\Re(w_1)\Re(w_2)|}{2\pi^2|w_1w_2|^2}.
\end{equation*}
\end{example}

\begin{example}\label{ExampleZoomingMicroscopicFields}
Here we illustrate the microscopic field. On one hand, following Example \ref{ExampleTruncatedFourierExpansion2ndLevelField} we fix $z_1=z_2=i$, in which case $\beta_{12}=2/9$ and $P_T=2/9$. On the other hand, following Example \ref{ExampleIndependentBernoulliSample} we choose $z_r=i$ for $r=1,\dots,6$ and with $p=1/2$ we have $\beta_{rs}=2/9$ for $1\leq r <s \leq 6$. Finally, with the right-nested bracket $[a_1,\dots,a_6]_R$, the resulting polynomial $P_T$ is 
\begin{equation*}
    P_{[a_1,\dots,a_6]_R}(\mathbf x)=\Big(\frac{2}{9}\Big)^5
\prod_{r=2}^{5}(x_r+\cdots+x_6).
\end{equation*}

In each case, we smooth the microscopic field by convolution
with a centered Gaussian density. We fix $w_1=\cdots=w_{\ell-1}=0$ and sample the resulting stationary Gaussian field on the square $[-4,4]^2\subset\C$ using Fourier series. We show a sample of the resulting microscopic fields in Figure \ref{FigureMicroscopicFieldLeel2and6}. Note that in the figure on the left, corresponding to $\ell=2$, we observe the presence of the cloudy cells from Example \ref{ExampleTruncatedFourierExpansion2ndLevelField}. 
\end{example}

\subsection{Quantum realization}\label{SectionQuantum}

In this section we explain the quantum realization of the non-commutative coupling of the random partition setting. 

The idea of using random partitions to describe a quantum state goes back to the Keyl--Werner algorithm, also known as the empirical Young diagram algorithm, originally introduced by Alicki, Rudnicki and Sadowski \cite{ARS88} and later rediscovered in \cite{KW01,HM02,CM06}. This procedure is based on Schur--Weyl duality, and its objective is to produce reliable estimates of the spectrum of a quantum state.

More precisely, given an orthonormal set of states $u_1,\dots, u_d \in \C^d$, and a probability distribution on the states given by $\Prob(u_i)=p_i$ for $i=1,\dots,d$, we are interested in the mixed state $\rho=\sum_{i=1}^d p_i u_i u_i^{*}\in \C^{d\times d}$. A goal of quantum state tomography is to produce a good estimate of $\rho$ according to some notion of distance. To this end, one considers $N$ independent copies of $\rho$ and then studies the joint mixed state $\rho^{\otimes N}$. 

The goal of quantum spectrum estimation is to produce good estimates of the spectrum $(p_1,\dots,p_d)$ of $\rho$, see \cite{OW21} for further details on quantum spectrum estimation. One underlying motivation is related to testing unitarily invariant properties of $\rho$, see \cite{MdW16} for a survey on quantum property testing. The state $\rho^{\otimes N}$ is invariant under permutations and hence we can apply Schur--Weyl duality \cite[Section 2.5]{Me}. 
\begin{equation}\label{EquationSchurWeylDuality}
    \bigotimes_{i=1}^N \C^d \cong \bigoplus_\lambda V_\lambda \otimes W_\lambda 
\end{equation}
where the sum goes over integer partitions $\lambda$ of $N$ with at most $d$ rows, $V_\lambda$ and $W_\lambda$ denote irreducible representations of the symmetric group $S_N$ and unitary group $U(d)$ respectively. Denoting by $P_\lambda$ the orthogonal projection on $V_\lambda \otimes W_\lambda $, the probability of observing the partition $\lambda$ is
\begin{equation*}
\Prob(\lambda)=\textup{tr}\big(P_\lambda \rho^{\otimes N}\big)=\dim(V_\lambda)s_\lambda(p_1,\dots,p_d),
\end{equation*}
where $s_\lambda$ is a Schur polynomial. The underlying motivation of the Keyl--Werner algorithm is that as $N\to \infty$ we have that $(\lambda_1/N,\dots,\lambda_d/N)\to (p_1,\dots,p_d)$ for $p_1\geq p_2\geq \dots \geq p_d$.

The shape of the partition $\lambda$ can be measured by means of the Schur sampling algorithm, which corresponds to measuring $\rho^{\otimes N}$ in the Schur basis of (\ref{EquationSchurWeylDuality}). One can refine this procedure using the Gelfand--Tsetlin basis \cite[Chapters 2 and 3]{CST}. More precisely, given a nested sequence of sets $A[1]\subseteq\cdots\subseteq A[n]\subseteq\{1,\dots,N\}$, with $\#A[r]=r$, the corresponding chain of symmetric groups induces a Gelfand--Tsetlin basis. A measurement in this basis produces a sequence of increasing partitions, or equivalently a standard Young tableau and hence the height function $\textup{H}_A$ associated with the sequence $A$.

A particular case of interest is when the quantum state $\rho$ is maximally mixed, that is, for $p_1=\dots=p_d=1/d$. In this case the resulting partition follows the Schur--Weyl distribution given by $\Prob(\lambda)$. It is well known that for $N/d\to 0$ the Plancherel distribution approximates the Schur-Weyl distribution in the total variation distance, see \cite{CHW07}. Here we are interested in approximating the character associated to the Schur--Weyl distribution, given by $\delta_{\textup{SW}}(\sigma)=\textup{tr}(\rho^{\otimes N}\pi_d(\sigma))=d^{-|\sigma|}$ where $\pi_d$ is the tensor permutation representation of $S_N$ and where $|\sigma|$ is the Cayley length of $\sigma$. 

\begin{proposition}\label{PropositionApproximatingSchurWeyl}
Following the notation above, for any $a\in \C[S_N]$ we have that
\begin{equation*}
    \big|\delta_e(a)-\delta_{\textup{SW}}(a)\big|\leq\delta_e(aa^*)^{1/2}\Big(e^{\big(\frac{N}{d}\big)^2}-1\Big)^{1/2}.
\end{equation*}
\end{proposition}
\begin{proof}
Let $a=\sum_{\sigma\in S_N}a(\sigma)\sigma$. The Cauchy--Schwarz inequality gives  
\begin{equation*}
\big|\delta_e(a)-\delta_{\textup{SW}}(a)\big|^2 = \Big|\sum_{\sigma\neq e} a(\sigma) d^{-|\sigma|}\Big|^2 \leq \delta_e(aa^*)\sum_{\sigma\neq e}d^{-2|\sigma|}.
\end{equation*}
The result then follows from
\begin{equation*}
\sum_{\sigma\in S_N}d^{-2|\sigma|} =\prod_{r=1}^{N-1}\Big(1+\frac{r}{d^2}\Big) \leq e^{\big(\frac{N}{d}\big)^2}. \qedhere
\end{equation*}
\end{proof}

The proposition above can be understood as an approximation of joint moments of observables in $\C[S_N]$. This allows us to approximate observables of the whole Gaussian hierarchy. Note that in more generality the character induced by a quantum state $\rho$ with spectrum $(p_1,\dots,p_d)$ corresponds to the restriction to $S_N$ of an extreme character of the infinite symmetric group \cite[Chapter 3]{BO17}. 

We want to describe the setting corresponding to several choices of sequences of sets $A_j[n]$ selecting different tensor factors of equation (\ref{EquationSchurWeylDuality}). When the resulting sets overlap, for example a measurement for $A_1[2]=\{1,2\}$ and $A_2[2]=\{2,3\}$, the induced observables do not necessarily commute. The moments of the height function for distinct sequences of sets correspond to non-commuting observables of overlapping subsets of $\rho^{\otimes N}$. 

\begin{corollary}[Quantum realization of the Gaussian hierarchy]
\label{CorollaryQuantumRealization}
Consider the random partition setting of Theorem \ref{MainTheorem3}. The Gaussian hierarchy $\mathfrak{H}$ is obtained as a scaling limit of the rescaled iterated brackets of height function observables associated with the maximally mixed quantum state $\rho^{\otimes N}$ as  $N,d\to \infty$ and $N/d\to 0$.
\end{corollary}
\begin{proof}
By Theorem \ref{MainTheorem3} we have that $\delta_e(aa^*)=O(1)$ for any finite product of rescaled generalized brackets of height function observables. Now Proposition \ref{PropositionApproximatingSchurWeyl} implies that the joint moments of these observables under $\delta_{\textup{SW}}$ converge to the same limit as those under $\delta_e$ when $N,d\to \infty$ and $N/d\to 0$.
\end{proof}

\section{Random partition setting} \label{sectionRandomPartitionSetting}

\subsection{Preliminaries}

As discussed in Section \ref{SectionProofStrategy}, we will start by describing the partitions in terms of observables of Kerov's transition measure. For a given partition $\lambda$, its transition measure is defined by 
\begin{equation*}
m_K[\lambda]=\sum_i \mu_i \delta_{x_i},\hspace{2mm}
    \text{ where } \displaystyle \mu_i=\frac{\prod_j (x_i-y_j)}{\prod_{i\neq j} (x_i-x_j)},
\end{equation*}
and $\{x_i\}_i$, $\{y_i\}_i$ denotes the collection of minima and, respectively, maxima of the Young diagram $\lambda$ in Russian notation. Note that $\mu_i=\frac{\dim(\Lambda)}{(n+1)\dim(\lambda)}$ where $\Lambda$ is the partition obtained from $\lambda$ when adding a square at the location of the minima $x_i$ \cite{Ke}. Just as in the random matrix case, we have that for a random Plancherel partition of size $n$, the rescaled transition measure $m_K[\lambda]$ weakly converges in probability to the semicircle distribution as $n\to \infty$. 

A moment method for random partitions was introduced by Biane \cite{Bi}, by means of the $(n+1)\times(n+1)$ matrix $\Gamma(n)$ with entries in the group algebra $\C[S_n]$ defined by
\begin{equation*}
\Gamma(n):=\begin{bmatrix}
    0 & 1 & 1 & 1 & \cdots & 1\\
    1 & 0 & (1 \,2) & (1 \,3) & \cdots & (1 \,n)\\
    1 & (2 \,1) & 0 & (2\, 3) & \cdots & (2\, n)\\
    1 & (3\, 1) & (3\, 2) & 0 & \cdots & (3\, n)\\
    \vdots & \vdots & \vdots & \vdots & \ddots & \\
    1 & (n\, 1) & (n\, 2) & (n\, 3) & \cdots & 0 
\end{bmatrix}.
\end{equation*}

By generalizing the definition above we can introduce family of observables associated with height functions indexed by sequences of sets

\begin{definition}\label{DefinitionObservableHeight}
For a given sequence of sets $A$ good at level $1$ and any integers $n,k\geq 1$ with $A[n]=\{a_1,a_2,\dots,a_n\}$ define the matrix

\begin{equation*}
\Gamma(A,n):=\begin{bmatrix}
    0 & 1 & 1 & 1 & \cdots & 1\\
    1 & 0 & (a_1 \,a_2) & (a_1 \,a_3) & \cdots & (a_1 \,a_n)\\
    1 & (a_2 \,a_1) & 0 & (a_2\, a_3) & \cdots & (a_2\, a_n)\\
    1 & (a_3\, a_1) & (a_3\, a_2) & 0 & \cdots & (a_3\, a_n)\\
    \vdots & \vdots & \vdots & \vdots & \ddots & \\
    1 & (a_n\, a_1) & (a_n\, a_2) & (a_n\, a_3) & \cdots & 0 
\end{bmatrix},
\end{equation*}
and the elements $D(A,n,k):=\frac{1}{n+1}\textup{tr}\big(\Gamma(A,n)^k\big)\in \C\big[S_{\{a_1,a_2,\dots,a_n\}}\big]$ in the group algebra of the symmetric group over the set of integers $\{a_1,a_2,\dots,a_n\}$.
\end{definition}
More explicitly, we have that

\begin{equation*}
D(A,n,k)=\frac{1}{n+1} \sum_{\substack{x_1\neq x_2\neq \dots \neq x_k\neq x_1\\ \in A[n]\cup \{0\}}} \big((x_1\, x_2)(x_2\, x_3)\dots (x_k\, x_1)\big),
\end{equation*}
where each transposition $(x\,x')=1$ when either $x$ or $x'$ are equal to $0$. The purpose of these elements is to describe the joint moments for the transition measures of the partitions $\Lambda_A\big(n\big)$ evaluated at polynomials. Denote by $\delta_e$ the function defined over permutations given by $\delta_e(\sigma)$ equal to $1$ if $\sigma$ is the identity permutation, and $0$ in any other case. 

As mentioned in the introduction, while the coupling we consider is non-commutative and has no realization in a classical probability space, when considering a fixed sequence $A_i$ we recover precisely the Plancherel growth process. 

\begin{lemma}[Corollary 4.6 in \cite{Ra}]\label{LemmaMomentsTransition}
Fix a sequence of sets $A$ good at level $1$, $r\geq 1$, $k_1,\dots,k_r$ and $n_1,\dots,n_r$ positive integers, then
\begin{equation*}
\E\bigg[\prod_{j=1}^r\int_\R x^{k_j} m_K\big[\Lambda_{A}(n_j)\big](dx)\bigg]=\delta_e\bigg(\prod_{j=1}^rD\big(A,n_j,k_j\big)\bigg).
\end{equation*}
\end{lemma}

Importantly, for each sequence of sets $A$ we have that all the observables $\{D(A,n,k)\}_{n,k}$ are elements of the group algebra generated by the centers of the groups $S_{A[n]}$. This algebra is the Gelfand--Tsetlin algebra and it is commutative. As a consequence the Lie bracket of these observables is always $0$. 

\begin{definition}
Fix a permutation $\sigma$ of a symmetric group. 
\begin{itemize}
    \item Denote $|\sigma|$ the minimal number of transpositions whose product equals $\sigma$. 
    \item Denote $\textup{supp}(\sigma)=\{x\in \N\,|\, \sigma(x)\neq x\}$ the set of non-fixed points of $\sigma$.
\end{itemize}
We call $|\sigma|$ the distance of $\sigma$ and $|\textup{supp}(\sigma)|$ the size of the support of $\sigma$.
\end{definition}

Note that the number of nontrivial cycles of $\sigma$ is equal to $|\textup{supp}(\sigma)|-|\sigma|$

\begin{example}
Let $\sigma=(4\,3\,8\,2)(6\,5)$, we have that $|\sigma|=4$ and that $|\textup{supp}(\sigma)|=6$. This coincides with the fact that the number of nontrivial cycles of $\sigma$ is $2=|\textup{supp}(\sigma)|-|\sigma|$.
\end{example}

%%%%

We start by presenting an asymptotic expansion for the observables $D(A,n,k)$ due to Hora \cite{Ho}, see also \cite{Bi,Ra}.

\begin{lemma}\label{LemmaHora}
Let $A$, $n$ and $k$ be as in Definition \ref{DefinitionObservableHeight}, we have that
\begin{equation*}
\begin{split}
D(A,n,k) = C_{k/2}n^{k/2}\big(1+O(n^{-1})\big) e+\hspace{-2mm}\sum_{\substack{2\leq p \leq k-1,\\k-p=1\,\textup{mod}\,2}} \hspace{-2mm}p\binom{k}{\frac{k-p-1}{2}}n^{(k-p-1)/2}\big(1+O(n^{-1})\big)\hspace{-2mm}\sum_{\substack{\sigma \in S_{A[n]},\\ \sigma \textup{ a } p\textup{-cycle}}} \hspace{-2mm}\sigma\\
+\sum_{\substack{\sigma \in S_{A[n]},\\ \sigma \textup{ not a cycle}}} O(n^{\frac{k+|\sigma|}{2}-|\textup{supp}(\sigma)|})\sigma.
\end{split}
\end{equation*}
Here $C_{k/2}=\frac{1}{k/2+1}\binom{k}{k/2}$ for even $k$
and $C_{k/2}=0$ for odd $k$. 
\end{lemma}

A direct consequence of Lemma \ref{LemmaMomentsTransition} jointly with Lemma \ref{LemmaHora} is that Kerov's transition measure of Plancherel random partitions will converge to the semicircle law. That is, that the random moments $n^{-k/2}\int_\R x^k m_K\big[\lambda\big](dx)$ converge to the Catalan numbers $C_{k/2}$ as $n\to \infty$, see \cite{Bi,HoO,Me}.

\subsection{Admissible observables}

We now introduce the notion of admissible observable in the random partition setting.

\begin{definition}\label{DefinitionAdmissibleObservable}
Let $A$ be a sequence of sets such that $\#A[n]=O(n)$ as $n\to \infty$. Let $x_n\in \C[S_{N}]$, we say that $\{x_n\}_{n\in \N}$ is an \textbf{admissible observable} if each $x_n$ is self-adjoint and for
\begin{equation*}
    x_n=\sum_{\substack{\sigma \in S_{A[n]}}} a_n(\sigma) \sigma,
\end{equation*}
we have that there is $C$ and $K$ positive real numbers such that $|a_n(\sigma)|\leq C n^{\frac{|\sigma|+1}{2}-|\textup{supp}(\sigma)|}$, and $a_n({\sigma})=0$ if $|\textup{supp}(\sigma)|>K$ or $|\textup{supp}(\sigma)|=0$.
\end{definition}

Note that linear combinations of admissible observables are admissible.

\begin{corollary}\label{CorollaryCNHeightisadmissible}
Let $A$, $n$ and $k$ be as in Definition \ref{DefinitionObservableHeight} and $t\geq 0$ be a real number, we have that
\begin{equation*}
\mathcal{D}(A,\lfloor tn \rfloor ,k)=n^{(1-k)/2} \bigg[D(A,\lfloor tn \rfloor,k)-\delta_e\Big(D(A,\lfloor tn \rfloor,k)\Big)\bigg]
\end{equation*}
is an admissible observable. 
\end{corollary}
\begin{proof}
It follows from Definition \ref{DefinitionObservableHeight} that $D(A,n,k)$ is self-adjoint and hence $\mathcal{D}(A,n,k)$ is self adjoint. Additionally, by writing the expansion
\begin{equation*}
\mathcal{D}(A,n,k)=\sum_{\sigma\in S_{A[n]}} a_n(\sigma)\sigma,
\end{equation*}
it is immediate that $\#A[n]=n$. It follows from the definition of $\mathcal{D}(A,n,k)$ that if $|\textup{supp}(\sigma)|=0$, hence $a_n(\sigma)=0$, and from Definition \ref{DefinitionObservableHeight} that if $|\textup{supp}(\sigma)|>k$, hence $a_n(\sigma)=0$. If $\sigma$ is a $p$-cycle, then $|\sigma|=p-1$ while $|\textup{supp}(\sigma)|=p$. Since $p < k$ we have that 
\begin{equation*}
(1-k)/2< -p/2=(|\sigma|+1)/2-|\textup{supp}(\sigma)|
\end{equation*}
which, jointly with Lemma \ref{LemmaHora} implies that $|a_n(\sigma)|=O\big(n^{(|\sigma|+1)/2-|\textup{supp}(\sigma)|}\big)$. Finally, for $\sigma$ any other permutation, we have that
\begin{equation*}
\frac{k+|\sigma|}{2}-|\textup{supp}(\sigma)|+\frac{1-k}{2}=(|\sigma|+1)/2-|\textup{supp}(\sigma)|,
\end{equation*}
from which we conclude $|a_n(\sigma)|=O\big(n^{(|\sigma|+1)/2-|\textup{supp}(\sigma)|}\big)$.
\end{proof}

Importantly, admissible observables satisfy a Wick expansion formula. 

\begin{lemma}\label{LemmaWick4AdmissibleObservables}
Let $\{x_{i,n}\}_{1\leq i \leq r}$ denote a finite family of admissible observables, we have that as $n\to \infty$,
\begin{equation*}
    \delta_e\big(\prod_{i=1}^r x_{i,n}\big)=\sum_{M\in \mathcal{P}_r} \prod_{(i,j)\in M} \delta_e\big(x_{i,n}x_{j,n}\big)+o(1).
\end{equation*}
Here $\mathcal{P}_r$ denotes the set of perfect matchings of the set $\{1,\dots,r\}$. Additionally,
\begin{equation*}
    \delta_e\big(x_{i,n}x_{j,n}\big) = \sum_{\sigma} a_{i,n}(\sigma)a_{j,n}(\sigma^{-1}) +o(1),
\end{equation*}
where the sum runs over cycles $\sigma$ in $x_{i,n}$, for each $1\leq i<j\leq r$.
\end{lemma}
\begin{proof}
Start by writing $x_{i,n}=\sum_{\sigma}a_{i,n}(\sigma)\sigma$ and note that $\delta_e\big(\prod_{i=1}^r x_{i,n}\big)$ denotes the number of possible products of permutations in each $x_{i,n}$ that equals the identity, that is
\begin{equation*}
    \delta_e(x_{1,n}\cdots x_{r,n})
    =
    \sum_{\sigma_1\cdots\sigma_r=e}
    \prod_{j=1}^r a_{j,n}(\sigma_j).
\end{equation*}

Because we require that $\sigma_1\sigma_2\cdots\sigma_r=e$ we necessarily have that for each $x\in \textup{supp}(\sigma_j)$ there must exist another $j'\neq j$ with $x\in \textup{supp}(\sigma_{j'})$. This implies the inequality 
\begin{equation*}
    |\bigcup_{i=1}^r \textup{supp}(\sigma_i)| \leq \frac{1}{2}\sum_{i=1}^r |\textup{supp}(\sigma_i)|.
\end{equation*}

We need to find the leading contribution in the number of possible ways the product of $r$ permutations equals the identity. Note that as $n\to \infty$, the contribution of the number of possible arrangements of permutations with product equal to the identity for fixed support size, distance and joint support $\bigcup_{i=1}^r \textup{supp}(\sigma_i)$ is $O\big(n^{|\bigcup_{i=1}^r \textup{supp}(\sigma_i)|}\big)$, by additionally considering the weights $a_{i,n}(\sigma_i)$ we obtain a total contribution of
\begin{equation*}
O\Big(n^{\big|\bigcup_{i=1}^r \textup{supp}(\sigma_i)\big|+\sum_{i=1}^r \big(\frac{|\sigma_i|+1}{2}-|\textup{supp}(\sigma_i)|\big)}\Big) \leq O\Big(n^{ \frac{1}{2}\sum_{i=1}^r \big(1+|\sigma_i|-|\textup{supp}(\sigma_i)|\big)}\Big)
\end{equation*}

Because $|\textup{supp}(\sigma_i)|-|\sigma_i|$ is the number of nontrivial cycles we necessarily have that if any $\sigma_i$ is not a cycle, the contribution is $O(n^{-1/2})$. This proves the second part of the lemma.

We can now restrict our attention to the case in which each $\sigma_i$ is a cycle. Note that the leading term is attained exactly when $|\bigcup_{i=1}^r \textup{supp}(\sigma_i)| = \frac{1}{2}\sum_{i=1}^r |\textup{supp}(\sigma_i)|$, hence we can assume that each element in the support of each cycle appears exactly twice. We claim that for each $j$ there is a unique $j'$ such that $\sigma_j\sigma_{j'}=e$, and that different pairs have disjoint supports. Consider the last cycle
\begin{equation*}
    \sigma_r=(z_1\,z_2\,\dots\,z_p).
\end{equation*}
For each $t=1,\dots,p$, let $j_t<r$ be the unique other index whose cycle contains $z_t$ and set $z_{p+1}=z_1$ and $j_{p+1}=j_1$. Note that because $\sigma_1\cdots\sigma_r(z_t)=z_t$ and $\sigma_r(z_t)=z_{t+1}$ we necessarily have that $j_t\leq j_{t+1}$. Thus we obtain the chain of inequalities
\begin{equation*}
j_1\leq j_2\leq \dots\leq j_{p}\leq j_1.
\end{equation*}

Hence all the indices are equal and there is a unique permutation $\sigma_{j_1}$ such that $\sigma_{j_1}\sigma_r=e$. By iterating this argument we obtain a sum over the possible pairings of cycles, which implies the conclusion of the lemma.  
\end{proof}

\begin{lemma}\label{LemmaBracketofAdmissibleIsAdmissible4Partitions}
Let $\{x_n\}_{n\in \N}$ and $\{y_n\}_{n\in \N}$ be admissible observables. Then the sequence of rescaled observable brackets
\begin{equation*}
    z_n=\sqrt{n}[x_n,y_n]
\end{equation*}
is also an admissible observable. 
\end{lemma}
\begin{proof}
It is immediate that $z_n$ is self-adjoint. Now denote 
\begin{equation*}
x_n=\sum_{\substack{\sigma \in S_{A[n]}}} a_n(\sigma) \sigma \hspace{0mm},\hspace{2mm} y_n=\sum_{\substack{\tau \in S_{B[n]}}} b_n(\tau)\tau \hspace{2mm} \textup{ and }\hspace{2mm} z_n=\sum_{\substack{\rho \in S_{C[n]}}} c_n(\rho) \rho,
\end{equation*}
then we have that $C[n]\subseteq A[n]\cup B[n]$, since $\#A[n]=O(n)$ and $\#B[n]=O(n)$ we automatically have that $\#C[n]=O(n)$. Additionally, let $K$ and $K'$ so that for each $\sigma$ in $x_n$ and $\tau$ in $y_n$ we have $|\textup{supp}(\sigma)|\leq K$ and $|\textup{supp}(\tau)|\leq K'$, then for each permutation $\rho$ in $z_n$ we have $|\textup{supp}(\rho)|\leq |\textup{supp}(\sigma)|+|\textup{supp}(\tau)|\leq K+K'$. Finally, we need to bound the size of the remaining coefficients $c_n(\rho)$ in $z_n$. We have that
\begin{equation*}
    z_n=\sum_{\sigma\in S_{A[n]},\,\tau\in S_{B[n]}} i\sqrt{n}a_n(\sigma)b_n(\tau)(\sigma\tau-\tau\sigma),
\end{equation*}
this implies that for each $\rho$ in $z_n$, the count of pairs $(\sigma,\tau)\in S_{A[n]}\times S_{B[n]}$ such that either $\rho=\sigma\tau$ or $\rho=\tau\sigma$ requires that the supports of $\tau$ and $\sigma$ intersects. First note that we can fix the support sizes and distances of $\sigma$ and $\tau$ as adding over the different possibilities does not changes the leading asymptotic term of $c_n(\rho)$. In this setting the number of possible ways to obtain $\rho$ from $\sigma$ and $\tau$ is $O(n^{|\textup{supp}(\sigma)\cup\textup{supp}(\tau)|-|\textup{supp}(\rho)|})$. By further considering the sizes of $a_n(\sigma)$, $b_n(\tau)$ and the rescaling term, we have that
\begin{equation}\label{EqOrderofcn}
|c_n(\rho)|=O\big(n^{|\textup{supp}(\sigma)\cup\textup{supp}(\tau)|-|\textup{supp}(\rho)|+\frac{|\sigma|+1}{2}-|\textup{supp}(\sigma)|+\frac{|\tau|+1}{2}-|\textup{supp}(\tau)|+\frac{1}{2}}\big).
\end{equation}
Finally, a direct application of \cite[Lemma 4.41]{Ra} for $\sigma$ and $\tau$ with non disjoint support, gives the inequality
\begin{equation}\label{EquationFromLemmaintersectionnontrivial}
|\textup{supp}(\sigma)\cup\textup{supp}(\tau)|\leq |\textup{supp}(\sigma)|+|\textup{supp}(\tau)|+\frac{|\rho|-|\sigma|-|\tau|}{2}-1.
\end{equation}
Using equation (\ref{EquationFromLemmaintersectionnontrivial}) in equation (\ref{EqOrderofcn}) allows to conclude. 
\end{proof}

\begin{figure}[htbp]
    \centering
    \vspace{-4mm}
    \includegraphics[width=0.45\linewidth]{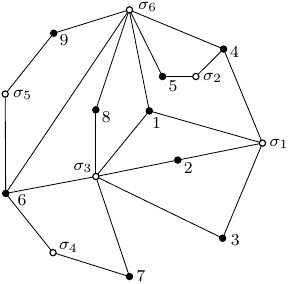}
    \caption{Partition graph of Example \ref{ExampleGraphAssociatedToCycleProduct}.}
    \label{FigurePartitiongraphExample}
\end{figure}

\subsection{Covariance formula}
In this section we focus on the computation of the covariance formula. This shows how interaction maps arise naturally in the random partition setting. 

\begin{lemma}\label{LemmaCovarianceInitialObservablesPartitionsGFF}
Let $t_1,t_2\geq 0$ be real numbers, $k_1,k_2\geq 1$ integers, set $n_1=\lfloor t_1 n\rfloor$ and $n_2=\lfloor t_2 n\rfloor$ and let $\mathcal{D}(A_1,n_1,k_1)$ and $\mathcal{D}(A_2,n_2,k_2)$ be as in Corollary \ref{CorollaryCNHeightisadmissible}, then if $A_1$ and $A_2$ are a good sequence at level $2$ we have that
\begin{equation*}
\lim_{n\to \infty} \delta_e\Big(\mathcal{D}(A_1,n_1,k_1)\mathcal{D}(A_2,n_2,k_2)\Big)=[z_1z_2] \big(z_1+\frac{t_1}{z_1}\big)^{k_1}\big(z_2+\frac{t_2}{z_2}\big)^{k_2}\Big(\frac{\alpha_{12}z_1z_2}{(z_1z_2-\alpha_{12})^2}-\frac{\alpha_{12}}{z_1z_2}\Big).
\end{equation*}
\end{lemma}
\begin{proof}
First Corollary \ref{CorollaryCNHeightisadmissible} ensure that $\mathcal{D}(A_1,n_1,k_1)$ and $\mathcal{D}(A_2,n_2,k_2)$ are admissible observables while Lemma \ref{LemmaWick4AdmissibleObservables} ensures that the limiting value depends only the cycles appearing in the expansion of this observables. Hence a direct application of Lemma \ref{LemmaHora} allow us to reduce the computation to finding the number of pairs of cycles of length $p$ with entries in $A_1[n_1]\cap A_2[n_2]$. We obtain
\begin{equation*}
\begin{split}
\delta_e\Big(\mathcal{D}(A_1,n_1,k_1)\mathcal{D}(A_2,n_2,k_2)\Big)=\sum_{p=2}^{\infty} p\binom{k_1}{\frac{k_1-p-1}{2}}\binom{k_2}{\frac{k_2-p-1}{2}}\ \Big(\frac{\#A_1[n_1]\cap A_2[n_2]}{n}\Big)^p \\\times \Big(\frac{\#A_1[n_1]}{n}\Big)^{\frac{k_1-p-1}{2}} \Big(\frac{\#A_2[n_2]}{n}\Big)^{\frac{k_2-p-1}{2}}+o(1)
\end{split}
\end{equation*}
Since the sequences $A_1$ and $A_2$ are good, we can compute the limit and a direct application of the binomial expansion allows to conclude.
\end{proof}

\begin{example}\label{ExampleGraphAssociatedToCycleProduct}
Here we illustrate the proof of Lemma \ref{LemmaCovarianceInitialObservablesPartitionsHigherLevels}. Specifically, how to construct a partition graph associated to a product of cycles. We will have $m=6$ with $\sigma_1=(1\,2\,3\,4)$, $\sigma_2=(4\,5)$, $\sigma_3=(1\,8\,6\,7\,3\,2)$, $\sigma_4=(6\,7)$, $\sigma_5=(6\,9)$ and $\sigma_6=(1\,5\,4\,9\,6\,8)$. The associated partition graph, shown in Figure \ref{FigurePartitiongraphExample}, has $22$ edges, $9$ black vertices corresponding to the blocks of the partition and $6$ white vertices corresponding to the cycles. One can compute the product $\sigma_1\sigma_2\sigma_3\sigma_4\sigma_5\sigma_6$ by starting from a black label corresponding to an element of the support and moving along the graph by rotating in counterclockwise direction by encountering each new edge. For example we have the sequence $1\to\sigma_6\to 5\to \sigma_2\to 4\to \sigma_1\to1$. The partition graph of Figure \ref{FigurePartitiongraphExample} collapses into the interaction map given in Example \ref{ExampleInteractionMaps6m} in Figure \ref{InteractionMap6}. 
\end{example}

\begin{lemma}\label{LemmaCovarianceInitialObservablesPartitionsHigherLevels}
Let $m\geq 3$, real values $t_1,\dots,t_m> 0$ and integers $k_1\dots,k_m\geq 1$. Set $n_r=\lfloor t_r n\rfloor$ and $\mathcal{D}(A_r,n_r,k_r)$ be as in Corollary \ref{CorollaryCNHeightisadmissible} for $r=1,\dots,m$. If $A_1,A_2,\dots,A_m$ are a good sequence at level $m$, then
\begin{equation*}
\begin{split}
\lim_{n\to\infty} n^{(m-2)/2}\delta_e\Big(\mathcal{D}(A_1,n_1,k_1)\big[\mathcal{D}(A_2,n_2,k_2),\dots,\mathcal{D}(A_m,n_m,k_m)\big]_R\Big)=\hspace{3cm} \\
i^{m-2}[z_1z_2\cdots z_m]\Bigg(\prod_{r=1}^m \big(z_r+\frac{t_r}{z_r}\big)^{k_r}\Bigg)\Bigg(\prod_{r=1}^m (-z_r \partial_r)\Bigg)
\sum_{J \subseteq \{2,\dots,m-1\}}\hspace{-3mm} (-1)^{|J|} \hspace{-2mm} \sum_{G \in \mathcal{G}_{m}(J)} \prod_{v \in \mathcal{B}_G} \frac{\alpha_{\mathcal{N}(v)}}{\prod_{i \in \mathcal{N}(v)} z_{i}} \\\prod_{e\in \mathcal{E}_G} \frac{\alpha_{e}}{(z_{e} - \alpha_{e})}.
\end{split}
\end{equation*}
\end{lemma}
\begin{proof}
First Lemma \ref{LemmaWick4AdmissibleObservables} ensures that the limiting value depends only on the cycle structure of the generalized bracket. Additionally, the proof of Lemma \ref{LemmaBracketofAdmissibleIsAdmissible4Partitions} show that it is enough to keep track of the cycles in the expansion of each entry of the generalized bracket. Finally, the cycle expansion of each $\mathcal{D}(A_r,n_r,k_r)$ for $r=1,\dots,m$ is given by Lemma \ref{LemmaHora}. We now expand each observable $\mathcal{D}(A_r,n_r,k_r)$ using the multilinearity of the generalized bracket to obtain a term of the form
\begin{equation*}
n^{\frac{m-2}{2}}\hspace{-4mm}\sum_{\substack{1\leq r \leq m\\ 1\leq p_r \leq k_r-1}} \hspace{-3mm}\Bigg(\prod_{r=1}^m p_r\binom{k_r}{\frac{k_r-p_r-1}{2}} \Big(\frac{\#A_r[n_r]}{n}\Big)^{\frac{k_r-p_r-1}{2}}\Bigg)n^{-\sum\limits_{r=1}^m\frac{p_r}{2}} \sum_{\sigma_r}\delta_e\Big(\sigma_1[\sigma_2,\dots,\sigma_m]_R\Big)+o(1),
\end{equation*}
where the sum runs over cycles $\sigma_r$ with $p_r$ entries in $A_r[n_r]$ for each $r=1,\dots,m$. We further expand the generalized bracket into a linear combination of  products of cycles, we obtain something of the form
\begin{equation*}
\delta_e\Big(\sigma_1[\sigma_2,\dots,\sigma_m]_R\Big)=i^{m-2}\hspace{-2mm}\sum_{J\subseteq \{2,\dots,m-1\}} (-1)^{\#J} \delta_e\Bigg(\sigma_1\Big(\prod_{\substack{r\in J^c\\ r\neq 1,m\\ \textup{Increasing}}}\sigma_r \Big)\sigma_m \Big(\prod_{\substack{r\in J\\ r\neq 1,m\\ \textup{Decreasing}}}\sigma_r\Big)\Bigg).
\end{equation*}
Without loss of generality, we restrict ourselves to the case $J=\emptyset$. At this point we still need to determine the leading coefficient of
\begin{equation}\label{EquationSuperCounting}
n^{\frac{m-2-\sum_{r=1}^m p_r}{2}}\hspace{-4mm}\sum_{\substack{\sigma_r \textup{ cycle with}\\ p_r\textup{ entries in } A_r[n_r]\\ }} \delta_e\big(\sigma_1\sigma_2\sigma_3\cdots \sigma_{m-1}\sigma_m\big).
\end{equation}
under the restriction that each cycle must share at least one entry with another cycle, in fact the induced graph must be connected. Suppose that a subset of cycles is disconnected from the others, by reordering them with the bracket identities we can have all of them together, but under the bracket all permutations that don't share support with the other entries of the bracket vanish. To determine the leading coefficient of equation (\ref{EquationSuperCounting}) it is enough to find the leading number of the set partitions over the entries of the cycles that describe the resulting product.  More precisely, denoting by $e_r^s$ the $s$th entry of the $r$th cycle, for $1\leq r\leq m$ and $1\leq s \leq p_r$. We have that a set partition on the set $\{(r,s): 1\leq r\leq m,\, 1\leq s \leq p_r\}$ determine the conjugacy class of the product of the cycles. For example we say that $(r_1,s_1)$ and $(r_2,s_2)$ in the same block when $e^{s_1}_{r_1}=e^{s_2}_{r_2}$. To simplify the computation we consider each cycle of length $p_r$ as appearing $p_r$ by considering all possible ordering of its entries. This contributes a factor $1/p_r$ for each $r=1,\dots,m$. We have that the partitions must be connected by means of their first coordinate $r$. Denote by $\mathcal{S}$ such a set partition, we also have the following two identities
\begin{equation*}
\sum_{\substack{B\in \mathcal{S}}} \#B=p_1+p_2+\dots+p_m \hspace{2mm}\, \textup{ and } \hspace{2mm} \sum_{\substack{B\in \mathcal{S}}} 1=\frac{p_1+p_2+\dots+p_m+2-m}{2}. 
\end{equation*}
From which we immediately get that 
\begin{equation*}
    \sum_{\substack{B\in \mathcal{S},\\ \#B\geq 3}} \big(\#B-2\big)=m-2.
\end{equation*}
We can now construct a graph that allows to encode the cycle class of the product $\sigma_1\cdots\sigma_m$. For each block $B\in\mathcal{S}$ and for each cycle we fix a vertex and we place $p_1+p_2+\dots+p_m$ edges connecting each cycle with a block if they have a common entry. Note that the number of faces $f$ of the graph corresponds to the number of cycles, including trivial cycles, induced by the product $\sigma_1\cdots\sigma_m$ among the elements in the joint support of each cycle, see Example \ref{ExampleGraphAssociatedToCycleProduct}. In particular we have that this product is the identity if $f=\sum_{\substack{B\in \mathcal{S}}} 1$, since the number of vertices is $v=\sum_{\substack{B\in \mathcal{S}}} 1+m$ and the number of edges is $p_1+p_2+\dots+p_m$. Then Euler's formula ensure that  $v-e+f=2$, hence the graph must be planar. By collapsing all vertices induced by a block of size $2$ into a single edge, collapsing parallel edges of faces of degree $2$ into single edge, and calling the vertices corresponding to blocks of size larger or equal to $3$ as black vertices, and the ones corresponding to cycle as white vertices, we obtain precisely the interaction maps of Definition \ref{DefinitionInteractionMaps}. We now determine the combinatorial weight induced by each such graph. 

Note that in the resulting graph, every white vertex must be connected to at least one black vertex. Indeed, by looking only at the edges connected to a black vertex, we obtain a planar graph with $w$ white vertices, $b$ black vertices, $e$ edges and $c$ connected components. Denote by $f$ the total number of faces of its connected components. We already know that $e-2b=m-2$. Note that the cyclic ordering around each black vertex has exactly one descent and the boundary of each face must contain at least one descent. Hence $f\leq b$. By Euler's formula we obtain $m-2=e-2b=w-b+f-2c\leq w-2c\leq m-2$. In particular we have that $w=m$ and $c=1$.

The contribution of block corresponds to the size of the intersection of sets $A_j[n]$ where $j$ denotes the cycle connected to the block, in the limit this becomes $\prod_{v\in \mathcal{B}_G} \alpha_{\mathcal{N}(v)}$. Each edge $e=\{i,j\}$ between white vertices can encode a different collapse of blocks of size $2$, hence in the limit a factor of $\alpha_{i,j}^k$ for $k$ denote the number of edges collapsed. Note that if a vertex $i$ or $j$ in $e$ has degree one then we necessarily have that $k\geq 2$, this is because the vertex associated to $i$ must correspond to a cycle with support at least $2$. Finally, putting all together in the generating series and following Definition \ref{DefinitionInteractionMaps}, we have that black vertices correspond to the factor $\prod_{v\in\mathcal{B}_G} \frac{\alpha_{\mathcal{N}(v)}}{z_{\mathcal{N}(v)}}$, while edges between white vertices can have different contribution depending on the number of edges collapsed, this is $\prod_{e\in\mathcal{E}_G} \sum_{k=1}^\infty\frac{\alpha_e^k}{z_e^k}=\prod_{e\in\mathcal{E}_G}\frac{\alpha_e}{z_e-\alpha_e}.$.
\end{proof}

\subsection{Markov--Krein transform}

We now explain how to translate the results of the previous section to observables related to the height function. This is achieved by means of the Markov--Krein transform \cite{Ke}. 

Denote by $x \to \lambda(x)$ the non-negative valued function giving the shape of the Young diagram $\lambda$ in Russian notation, we have the following  relation
\begin{equation*}
\int_a^b \frac{1}{z-x}\,dm_K[\lambda](x)=\frac{1}{z}\exp \int_a^b \frac{1}{x-z}\,d\Big(\frac{\lambda(x)-|x|}{2}\Big),
\end{equation*}
for all $z\in \C\backslash[a,b]$. This identity provides a relation between the shape of the diagram $\lambda(x)$ and its transition measure $m_K[\lambda]$. This transform can be extended by taking the completion of the space of Young diagram shape functions and the space generated by transition measures, but in this work we will not use that result. Importantly, the function $\frac{\lambda(x)-|x|}{2}$ corresponds to a level line of the height function associated to a sequence of sets $A$. In fact if we denote by $\lambda$ the partition induced by symmetric group over the set $A[n]$, then 
\begin{equation*}
    \textup{H}_A(x,n)=\frac{\lambda(x)-|x|}{2}.
\end{equation*}

We will now obtain proofs of Theorem \ref{TheoremFirstLevel} and Theorem \ref{MainTheorem3} for random partitions by linearizing the Markov--Krein transform.

\begin{proof}[Proof of Theorem \ref{TheoremFirstLevel} for random partitions]
Start by denoting
\begin{equation*}
\mathcal{M}_{k,t,j}:=\sqrt{\pi}\int_{-\infty}^{+\infty} x^k \big[\textup{H}_{A_j}(\sqrt{n}x,nt)-\E\textup{H}_{A_j}(\sqrt{n}x,nt)\big]\,dx.
\end{equation*}
A change of variables and integration by parts gives
\begin{equation*}
\mathcal{M}_{k,t,j}=-\frac{\sqrt{\pi}}{n^{(k+1)/2}(k+1)}\bigg(\int_{\mathbb R}x^{k+1}\,d\Big[\frac{\Lambda_n(x)-|x|}{2}\Big]-\mathbb E\int_{\mathbb R}x^{k+1}\,d\Big[\frac{\Lambda_n(x)-|x|}{2}\Big]
\bigg).
\end{equation*}
Where we simplify the notation by denoting the partition for $t$ and $j$ as $\Lambda_n$. We first prove that these random variables converge jointly to a Gaussian process. Let
\begin{equation*}
X_k=\frac{1}{n^{k/2}}\int_{\mathbb{R}}x^k\,m_K[\Lambda_n](dx) \,\hspace{2mm} \textup{ and }\,\hspace{2mm} Y_k=\frac{k}{n^{k/2}}\int_{\mathbb{R}}x^{k-1}\,d\Big[\frac{\Lambda_n(x)-|x|}{2}\Big].
\end{equation*}
We also set $X_0=1$, $X_k=\E[X_k]+\zeta_k$ and $Y_k=\E[Y_k]+\xi_k$. By Lemma \ref{LemmaMomentsTransition}, the joint moments of the random variables $\sqrt{n}\zeta_k$ are described by the observables $\mathcal{D}(A_i,n_i,k)$ under $\delta_e$. Corollary \ref{CorollaryCNHeightisadmissible} ensures that these observables are admissible. Consequently, Lemma \ref{LemmaWick4AdmissibleObservables} and Lemma \ref{LemmaCovarianceInitialObservablesPartitionsGFF} imply that the random variables $\sqrt{n}\zeta_k$, for different values of $k,t$ and $i$, converge jointly in the sense of moments to a centered Gaussian process. Now the Markov--Krein transform states that
\begin{equation*}
     \ln\bigg(\sum_{k=0}^{\infty} z^{-k}\E[X_k]+ \sum_{k=0}^{\infty} z^{-k}\zeta_k\bigg)=-\sum_{k=1}^{\infty} \frac{\E[Y_k]}{kz^k}-\sum_{k=1}^{\infty} \frac{\xi_k}{kz^k}.
\end{equation*}
Since the fluctuations $\zeta_k$ are of order $n^{-1/2}$, we obtain
\begin{equation*}
\frac{\sum_{k=1}^{\infty}z^{-k}\zeta_k}{\sum_{k=0}^{\infty}z^{-k}\E[X_k]}=-\sum_{k=1}^{\infty}\frac{\xi_k}{kz^k}
+\sum_{k=0}^\infty O(n^{-1}) z^{-k},
\end{equation*}
Taking the limit as $n\to \infty$ we have that $\E[X_k]$ converge to the moments of the semicircle distribution. Additionally, comparing the coefficients of $z^{-k}$ shows that each limiting random variable $\sqrt{n}\xi_k$ is a linear combination of the limiting Gaussian random variables $\sqrt{n}\zeta_j$. Hence the random variables $\sqrt{n}\xi_k$ jointly converge to a centered Gaussian process. Fix $j_1,j_2\in I$, $t_1,t_2>0$ and $k_1,k_2\geq0$. We also denote $x(z_1)=z_1+\frac{t_1}{z_1}$ and $ x(z_2)=z_2+\frac{t_2}{z_2}$. A direct application of Lemma \ref{LemmaCovarianceInitialObservablesPartitionsGFF}, along with the binomial theorem and Cauchy's theorem is that
\begin{equation*}
\begin{split}
\lim_{n\to\infty}n\textup{Cov} \big(\zeta_{k_1,j_1,n_1},\zeta_{k_2,j_2,n_2}\big)=\frac{1}{(2\pi i)^2} \hspace{-2mm} \oiint\limits_{\substack{|z_1|^2=t_1\\|z_2|^2=t_2}}\hspace{-2mm} x(z_1)^{k_1}x(z_2)^{k_2} \bigg(\frac{\alpha_{12}z_1z_2}{(z_1z_2-\alpha_{12})^2} -\frac{\alpha_{12}}{z_1z_2}\bigg)\frac{dz_1\,dz_2}{z_1^2z_2^2}.
\end{split}
\end{equation*}

We can now apply Lemma 7.2 in \cite{Ra}, which is in turn an adaptation of a deformation of the Lagrange--Bürmann formula, see \cite[Equation (2.2.9)]{Gessel16}, which enables to shift the residue we are computing, we get that 
\begin{equation*}
\begin{split}
\lim_{n\to\infty}
\frac{n\textup{Cov}
\big(\xi_{k_1+2,j_1,n_1},\xi_{k_2+2,j_2,n_2}\big)}{(k_1+2)(k_2+2)} =\frac{1}{(2\pi i)^2} \hspace{-2mm} \oiint\limits_{\substack{|z_1|^2=t_1\\|z_2|^2=t_2}}\hspace{-2mm}  x(z_1)^{k_1+1}x(z_2)^{k_2+1} \bigg(\frac{\alpha_{12}}{(z_1z_2-\alpha_{12})^2}\hspace{5mm}\\ -\frac{\alpha_{12}}{(z_1z_2)^2}\bigg)\,dz_1\,dz_2.
\end{split}
\end{equation*}
We conclude by simplifying the remaining terms by taking conjugates of each integral on the lower-half plane.
\end{proof}

The proof of the covariance formula for higher levels follows exactly the same strategy.

\begin{proof}[Proof of Theorem \ref{MainTheorem3} for random partitions]
We reutilize the notations of the Proof of Theorem \ref{TheoremFirstLevel} for random partitions. Here we are interested in proving Gaussianity for a generalized bracket of the form
\begin{equation*}
n^\frac{\ell-1}{2}\big[\mathcal{M}_{k_1,t_1,j_1},\mathcal{M}_{k_2,t_2,j_2},\dots,\mathcal{M}_{k_\ell,t_\ell,j_\ell}\big]_T.
\end{equation*}

As before we use the notation $X^{r}_{k}$ and $Y^{r}_k$ for $1\leq r \leq \ell$, by taking the full formal series expansion of the logarithm of the Markov--Krein transform we obtain the identity
\begin{equation*}
-\sum_{k=1}^\infty \frac{\sqrt{n}\xi^r_k}{kz^k}=\sum_{m=1}^\infty \frac{(-1)^{m-1}}{mn^{\frac{m-1}{2}}}\Bigg(\bigg(\frac{\sum_{k=1}^{\infty}z^{-k}\sqrt{n}\zeta_k^r}{\sum_{k=0}^{\infty}z^{-k}\E[X_k^r]}\bigg)^m-\tau\bigg(\frac{\sum_{k=1}^{\infty}z^{-k}\sqrt{n}\zeta_k^r}{\sum_{k=0}^{\infty}z^{-k}\E[X_k^r]}\bigg)^m\Bigg).
\end{equation*}
To simplify the notation we fix $U_r(z)=\frac{\sum_{k=1}^{\infty}z^{-k}\sqrt{n}\zeta_k^r}{\sum_{k=0}^{\infty}z^{-k}\E[X_k^r]}$.
We then have that
\begin{equation*}
\bigg[-\sum_{k=1}^\infty \frac{\sqrt{n}\xi^1_k}{kz_1^k},\dots,-\sum_{k=1}^\infty \frac{\sqrt{n}\xi^\ell_k}{kz_\ell^k}\bigg]_T = \hspace{-2mm} \sum_{\substack{ m_1,\dots,m_\ell=1}}^\infty \,\prod_{r=1}^\ell \frac{(-1)^{m_r-1}}{m_rn^{\frac{m_r-1}{2}}}\, \bigg[U_1(z_1)^{m_1},\dots,U_\ell(z_\ell)^{m_\ell}\bigg]_T.\\
\end{equation*}
Note that the coefficients of $n^{\frac{\ell-1}{2}}\big[U_1(z)^{m_1},\dots,U_\ell(z)^{m_\ell}\big]_T$ correspond to linear combinations of joint moments of admissible observables. Hence the contribution of the terms $n^{\frac{\ell-1}{2}-\sum_{r=1}^\ell \frac{m_r-1}{2}}\big[U_1(z)^{m_1},\dots,U_\ell(z)^{m_\ell}\big]_T$ vanishes unless $m_1=m_2=\dots=m_\ell=1$. We conclude that each rescaled generalized bracket of the variables $\xi^r_k$ is a linear combination of Gaussian random variables as $n\to \infty$.

We are left to compute the covariance, which is achieved by a direct application of Lemma \ref{LemmaCovarianceInitialObservablesPartitionsHigherLevels} along with the Lagrange--Bürmann formula. The rest of the proof follows the proof of Theorem \ref{TheoremFirstLevel} for random partitions.
\end{proof}

\section{Random matrix setting}\label{sectionRandomMatrixSetting}

\subsection{Preliminaries}

We start by introducing the tools and notation needed in the proof. See \cite[Section 2.1]{AGZ} for a detailed review of the moment method in random matrix theory. This strategy has been used in \cite{Bo} to identify Gaussian free field fluctuations in nested corners of $(1,2)$-Wigner random matrices, here we extend this framework so that we can work in a general setting involving observable brackets. 

The main idea of the moment method is that computations regarding the joint moments of the empirical spectral measures of the corners of a matrix are reduced to a combinatorial problem. This is based on the fact that traces of powers of a matrix can be described as a sum of paths over its entries. More precisely fixing $M$ an $N\times N$ matrix as in the introduction, for each closed path $p$ in the complete graph $K_N$ we are interested in terms of the form
\begin{equation*}
    X_p:=\prod_{j=1}^k X_{x_j,x_{j+1}}\,\hspace{2mm} \textup{ for }\hspace{0mm} p=(x_1,\dots,x_k)\in K_N\hspace{2mm} \textup{and} \hspace{2mm} x_{k+1}=x_1.
\end{equation*}
For $k=0$ we denote $X_p=1$. Because the upper triangular entries of $M$ are i.i.d. and $M$ is Hermitian, to compute any joint moment it will be enough to consider products of the terms above. We formalize these ideas by means of the following definition.

\begin{definition}
For any given finite set $F$ denote $\mathcal{P}_F$ the set of closed paths, including loops and the empty path, on the complete graph with vertices on the set $F$. Furthermore, for each $p\in \mathcal{P}_F$ denote $|p|$ the length of the path $p$.
\end{definition}

Our computations are then reduced to determine which families of paths produce the main contribution. It is well known that paths that are trees contribute at the level of the Law of Large Numbers, in this case the semi-circle law. Similarly, it is known that unicycle graphs, graphs that are single cycle with trees attached to it, contribute at the level of the fluctuations and the covariance formula. Interestingly, in our setting the same principle applies. General expansion formulas are related to map enumeration, see \cite{Zv97} for an elementary introduction.

We are particularly interested in observables related to the height function of a random matrix, for this reason we introduce the initial observables $F_{A,n,k}$ defined by
\begin{equation}\label{InitialObservablesRandomMatrices}
F_{A,n,k}(M)=\frac{1}{kn^{k/2}}\Big(\textup{tr}(M_{A[n]}^k)-\E[\textup{tr}(M_{A[n]}^k)]\Big), 
\end{equation}
where $M_{A[n]}$ denote the submatrix of $M$ with indices in the set $A[n]$. Joint moments of these observables can be realized in terms of the spectral measure of the matrix.

\begin{lemma} \label{LemmaMomentMethod}
Let $r,n\geq 1$, $k_1,\dots,k_r$ be positive integers and $A_1,\dots,A_r$ be subsets of $\{1,\dots,n\}$. Denote $m_{A}$ the empirical measure of the matrix $M_A$, we have that
\begin{equation*}
\E\bigg[\prod_{j=1}^r \int_\R x^{k_j} \, dm_{A_j}(x)\bigg]=\E\bigg[\prod_{j=1}^r\textup{tr}\Big(M_{A_{j}}^{k_j}\Big)\bigg].
\end{equation*}
\end{lemma}

It may be good to visualize how these observables change under the Lie--Poisson bracket. For example, a direct computation verifies that $\nabla F_{A,n,k}(M)= n^{-k/2}M_{A[n]}^{k-1}$ where $M_{A[n]}$ denotes the embedding into the set of Hermitian matrices of size $N\times N$. From this computation we can see why the Lie bracket of matrix observables of nested sets vanishes. Let $n_1\leq n_2$, we have that
\begin{align*}
n_1^{k_1/2}n_2^{k_2/2}[F_{A,n_1,k_1},F_{A,n_2,k_2}]&=i\textup{tr}\big(M_{A[n_1]}^{k_1-1}M_{A[n_2]}^{k_2-1}M-M_{A[n_2]}^{k_2-1}M_{A[n_1]}^{k_1-1}M\big)\\
&=i\textup{tr}\big(M_{A[n_1]}^{k_1-1}M_{A[n_2]}^{k_2}-M_{A[n_2]}^{k_2}M_{A[n_1]}^{k_1-1}\big)=0.
\end{align*}
Here we used the fact that because $A[n_1]\subseteq A[n_2]$, we can replace $M$ by $M_{A[n_2]}$. Finally note that the Gaussian fluctuations studied in this section are related to the theory of second-order freeness \cite{MS06,MSS07}. For instance, the initial observables and their iterated Lie--Poisson brackets can be expressed in terms of traces of polynomials in Wigner and deterministic matrices, see \cite{MMPS22}.

\subsection{Admissible observables}

We introduce the notion of admissible observable in the random matrix setting. In the rest of the section it will be useful to consider three kinds of random Hermitian matrices. We denote $M_{\textup{W}(a,b)}$ an $(a,b)$ Wigner random matrix and $M_{\textup{GUE}(a)}$ a GUE random matrix with rescaled diagonal entries so that they have variance $a>0$. A crucial idea in the proof will be to compare $M_{\textup{W}(a,2)}$ and $M_{\textup{GUE}(a)}$.

\begin{definition}\label{DefAdmissibleRMsetting}
Let $A$ be a sequence of sets such that $\#A[n]=O(n)$ as $n\to \infty$. Let $F_n\in\textup{Pol}(\mathcal{H}_N,\C)$, we say that $\{F_n\}_{n\in \N}$ is an \textbf{admissible observable} if each $F_n$ is self-adjoint and has an expansion of the form
\begin{equation*}
F_n(M)=\sum_{p\in \mathcal{P}_{A[n]}}c_n(p)X_p.
\end{equation*}
We further have $C$ and $K$ positive real numbers such that $|c_n(p)|\leq Cn^{-\frac{|p|}{2}}$ for $|p|\geq 1$ and $c_n(p)=0$ if $|p|>K$.
\end{definition}

Note that linear combinations of admissible observables are admissible. The following lemma shows that asymptotically collections of admissible observables are jointly Gaussian. The proof is based on the classical graph counting argument. 

\begin{lemma}\label{LemmaWick4AdmissibleObservablesRMsetting}
Let $r\geq 1$, denote $\mathcal{M}_r$ the set of perfect matching of the set $\{1,\dots,r\}$ and let $\{F_{j,n}\}_{1\leq j \leq r}$ be a finite family of admissible observables, satisfying that $\lim_{n\to \infty} \tau\big(F_{j,n}\big)=0$ for $1\leq j \leq r$, we then have that as $n\to \infty$,
\begin{equation*}
    \tau\Big(\prod_{j=1}^r F_{j,n}\Big)=\sum_{M\in \mathcal{M}_r} \prod_{(k,\ell)\in M} \tau\big(F_{k,n}F_{\ell,n}\big)+o(1).
\end{equation*}
Additionally, for each $1\leq j_1<j_2\leq r$,
\begin{equation*}
\begin{split}
    \tau\big(F_{j_1,n}F_{j_2,n}\big) = \sum_{(p_1,p_2)\in\mathcal{U}} c_{j_1,n}(p_1)c_{j_2,n}(p_2)+\Big(\E[|X_{1,2}|^4]-1\Big)\sum_{(p_1,p_2)\in\mathcal{T}} c_{j_1,n}(p_1)c_{j_2,n}(p_2)\\+\Big(\E[|X_{1,1}|^2]\Big)\sum_{(p_1,p_2)\in\mathcal{L}} c_{j_1,n}(p_1)c_{j_2,n}(p_2) +o(1),
\end{split}
\end{equation*}
where the sum runs over pairs of paths traversing opposite direction forming a unicycle graph in $\mathcal{U}$, pairs of trees sharing a single edge in $\mathcal{T}$ and pairs of trees sharing a single loop in $\mathcal{L}$.
\end{lemma}
\begin{proof}
For $1\leq j\leq r$ denote $F_{j,n}=\sum_{p\in\mathcal{P}_{A_j[n]}}c_{j,n}(p) X_{j,p}$ and $Y_{j,p}=X_{j,p}-\E[X_{j,p}]$ the centered path product. A direct expansion gives
\begin{equation}\label{EquationCenterpathsexpansionWich1}
    \tau\Big(\prod_{j=1}^r \big(F_{j,n}-\tau(F_{j,n})\big)\Big)=\sum_{p_j\in\mathcal{P}_{A_j[n]}}\prod_{j=1}^r c_{j,n}(p_j)\E\Big[\prod_{j=1}^r Y_{j,p_j}\Big].
\end{equation}
We need to find the contributions of the tuples of paths $\mathfrak{p}=(p_1,\dots,p_r)$ in equation (\ref{EquationCenterpathsexpansionWich1}). First note that if any path $p_j$ does not share an edge with another path in the product, hence the induced random variable $Y_{j,p_j}$ is independent and hence the contribution of the tuple is zero. Hence each path in $\mathfrak{p}$ must share at least one edge with another path. Similarly if any edge appears exactly once, since it is independent with $0$ expectation the contribution of such a tuple is $0$. Suppose that $p_1,\dots,p_{r'}$ are all connected by means of one edge and $2\leq r'\leq r$. For that tuple of paths denote $v$ the total number of vertices, $e$ the number of edges and $L=|p_1|+\dots+|p_{r'}|$ the sum of the lengths of the paths. We automatically have $L\geq 2e$. Note that the total contribution on the asymptotic number of such tuples is $O(n^v)$, but $|\prod_{j=1}^{r'} c_{j,n}(p_j)|\leq C'n^{-L/2}$, hence we are interested in the quantity $v-L/2$.

We consider three cases depending on the shape of the graph formed by the paths $p_1,\dots,p_{r'}$. If the graph contains two or more cycles, we automatically have that $v\leq e-1$, hence $v-L/2\leq -1$ and the contribution of such graphs is zero. If this graph contains a single cycle, we automatically have that $v=e$ and hence $v-L/2\leq 0$, with equality when $L=2e$ which can only happen if $r'=2$. If the graph is a tree we have $e=v-1$, the fact that all paths must share at least one edge with the others implies that $L\geq 2(e+r'-1)$ hence $v-L/2\leq 2-r'$, which is zero precisely when $r'=2$. Considering all possible pairings of paths, equation (\ref{EquationCenterpathsexpansionWich1}) induces the formula. 
\begin{equation*}
    \tau\Big(\prod_{j=1}^r\big(F_{j,n}-\tau(F_{j,n})\big)\Big)=\sum_{M\in \mathcal{M}_r} \prod_{(k,\ell)\in M} \tau\big(\big(F_{k,n}-\tau(F_{k,n})\big)\big(F_{\ell,n}-\tau(F_{\ell,n})\big)\big)+o(1).
\end{equation*}
Additionally, our proof shows that the right hand side of equation (\ref{EquationCenterpathsexpansionWich1}) is bounded as $n\to \infty$ for any $r$, this implies that for any $r\geq 2$
\begin{equation*}
\tau\Big(\prod_{j=1}^r F_{j,n}\Big)=    \tau\Big(\prod_{j=1}^r\big(F_{j,n}-\tau(F_{j,n})\big)\Big)+o(1).
\end{equation*}
This proves the first part of the lemma. We now prove the covariance formula. As already stated before, the contribution of the covariance is given by pairs of paths that form a unicycle or trees that coincide at a single edge. Note that for a path $p$ forming a unicycle graph we have that $\E[X_p]=0$ while for the pair $(p_1,p_2)$ we have $\E[X_{p_1}X_{p_2}]=1$. For trees sharing a single edge we have $\E[X_p]=1$ while for the pair $(p_1,p_2)$ we have $\E[X_{p_1}X_{p_2}]=\E[|X_{1,2}|^4]$. This completes the proof of the second part of the lemma. 
\end{proof}

A notation particularly useful to implement the comparison with the partition setting is the following. For each cycle $\sigma=(i_1\,i_2\,\cdots\,i_p)$ we consider the closed path product $X_\sigma=X_{i_1,i_2}X_{i_2,i_3}\cdots X_{i_{p},i_1}$. With this notation and following proof above we obtain the following corollary, which plays an analogous role to Lemma \ref{LemmaHora} in the partition setting. 

\begin{corollary}\label{CorollaryInitialObservablesRandomMatrixAreAdmissible}
Let $F_{A,n,k}$ be the initial observables defined in (\ref{InitialObservablesRandomMatrices}), we have that
\begin{equation*}
\begin{split}
F_{A,n,k}(M)= \sum_{\substack{1\leq p \leq k,\\k-p=0\,\textup{mod}\,2}} \hspace{-2mm}\frac{p}{k}\binom{k}{\frac{k-p}{2}}n^{-p/2} \sum_{\substack{\sigma \in S_{A[n]},\\ \sigma \textup{ a } p\textup{-cycle}}} \big(X_\sigma-\E[X_\sigma]\big)+o(1)
\end{split}
\end{equation*}
In particular $\{F_{A,n,k}\}_{n \in \N}$ is an admissible observable.
\end{corollary}
\begin{proof}
The proof follows the standard argument of \cite[Section 2.1]{AGZ}, or can also be recovered from the proof of Lemma \ref{LemmaWick4AdmissibleObservablesRMsetting}.
\end{proof}

We now show that admissible observables are closed under the rescaled bracket. 

\begin{lemma}\label{LemmaAdmissibleRMsettingCloserUnderBracket}
Let $\{F_n\}_{n\in \N}$ and $\{G_n\}_{n\in \N}$ be admissible observables, then the rescaled observable bracket
\begin{equation*}
    H_n=\sqrt{n}[F_n,G_n]
\end{equation*}
is also an admissible observable.
\end{lemma}
\begin{proof}
The self-adjointness of $H_n$ is immediate from Definition \ref{DefOfObservableBracket}. Start by denoting
\begin{equation*}
F_{n}(M)=\sum_{p\in\mathcal{P}_{A[n]}}c_{n}(p) X_{p} \hspace{2mm} \textup{ and } \hspace{2mm} G_{n}(M)=\sum_{q\in\mathcal{P}_{B[n]}}d_{n}(q) X_{q}.
\end{equation*}
Note that the entries of $\nabla F_n(M)$ correspond to sums of paths $p\in\mathcal{P}_{A[n]}$ to which we erased an edge. In consequence when studying $\textup{tr}\big(\nabla F_n(M)\nabla G_n(M)M\big)$ we recover closed paths with vertices in $A[n]\cup B[n]$, note that we immediately have that $\#A[n]\cup B[n]=O(n)$ as $n\to\infty$. We can then write
\begin{equation*}
[F_{n},G_n](M)=\sum_{r\in\mathcal{P}_{C[n]}}e_{n}(r) X_{r} \hspace{2mm} \textup{ where } \hspace{2mm} C[n]=A[n]\cup B[n].
\end{equation*}
Since paths $r\in \mathcal{P}_{C[n]}$ are obtained by concatenation of a path $p \in \mathcal{P}_{A[n]}$ with an edge erased, a path $q \in \mathcal{P}_{B[n]}$ with an edge erased and an additional extra edge, we have that $|r|=|p|+|q|-1$ we then automatically have that $e_n(r)=0$ for $|r|$  large enough. Additionally, since $|c_n(p)|=O(n^{-\frac{|p|}{2}})$ and $|d_n(q)|=O(n^{-\frac{|q|}{2}})$ we have that $|\sqrt{n}e_n(r)|=O(n^{-\frac{|p|+|q|-1}{2}})$. 
\end{proof}

The lemmas above are essentially all of what is needed to prove Gaussianity. We now write down the technical lemmas that allow to simplify the computation of the covariance for general $(a,b)$-Wigner random matrices. Note that the case of a GUE random matrix is simpler as shown by the next technical proposition. 

\begin{proposition}\label{PropositionExpectationGUE}
Let $F,G\in\textup{Pol}(\mathcal{H}_N,\C)$ be closed path polynomials and $D\in\textup{Pol}(\mathcal{H}_N,\C)$ a polynomial in the diagonal entries. Then $\E\big[D(M_{\textup{GUE}(a)})[F,G](M_{\textup{GUE}(a)})\big]=0$.
\end{proposition}

\begin{proof}
It follows by a Gaussian integration by parts argument that
$\E\big[[F,G](M_{\textup{GUE}(1)})\big]=0$. Furthermore, for $D_j(M)=M_{j,j}$ we have that $[D_j,X_{k,\ell}]=i(\delta_{j,\ell}-\delta_{j,k})X_{k,\ell}$. Now a repeated application of the Leibniz identity gives $[D_j,X_p]=0$ for every closed path $p$. Hence $ \E\big[D(M_{\textup{GUE}(1)})[F,G](M_{\textup{GUE}(1)})\big]=0$.
Now if we choose $D$ to be the conjugate of the polynomial obtained by taking the conditional expectation of $[F,G](M_{\textup{GUE}(1)})$ with respect to the diagonal entries, we obtain that $\E\big[|D(M_{\textup{GUE}(1)})|^2\big]=0$. Since the diagonal entries are independent standard Gaussian random variables, we conclude that our choice for $D$ is zero and in particular the identity holds for any choice of the
diagonal entries.
\end{proof}

The following lemma shows how the covariance structure of the hierarchy simplifies. It allow us to use Proposition \ref{PropertySimplificationOfCovariance} in the setting of $(a,2)$-Wigner random matrices.

\begin{lemma}\label{LemmaCenteringofBrackets}
Let $\{F_n\}_{n\in \N}$ and $\{G_n\}_{n\in \N}$ be admissible observables, then 
\begin{equation*}
    \lim_{n\to \infty} \E\big[\sqrt{n}[F_n,G_n](M_{\textup{W}(a,2)})\big]=0.
\end{equation*}
\end{lemma}
\begin{proof}
Note that by the proof of Lemma \ref{LemmaWick4AdmissibleObservablesRMsetting} the limiting contribution of $\E\big[H_n(M_{\textup{W}(a,2)})\big]$ for any family of admissible observables $\{H_n\}_{n \in \N}$ depends on the variance of the diagonal entries and the second and fourth moments of the non-diagonal entries of each random matrix. Hence
\begin{equation*}
    \lim_{n\to \infty} \E\big[H_n(M_{\textup{W}(a,2)})\big]-\E\big[H_n(M_{\textup{GUE}(a)})\big]=0.
\end{equation*}
We know from Lemma \ref{LemmaAdmissibleRMsettingCloserUnderBracket} that $\sqrt{n}[F_{n},G_n]$ is admissible, hence 
\begin{equation*}
    \lim_{n\to \infty} \E\big[\sqrt{n}[F_{n},G_n](M_{\textup{W}(a,2)})\big]-\sqrt{n}\E\big[[F_{n},G_n](M_{\textup{GUE}(a)})\big]=0.
\end{equation*}
Finally, Proposition \ref{PropositionExpectationGUE} with $D(M)=1$
guarantees that $\E\big[[F_{n},G_n](M_{GUE})\big]=0$.
\end{proof}

We show how the covariance of the Gaussian hierarchy is independent of $a$.

\begin{lemma}\label{LemmaContributionOfDiagonaltermsInBracketIszero}
Let $\{F_n\}_{n\in \N}$, $\{G_n\}_{n\in \N}$ and $\{H_n\}_{n\in \N}$ be admissible observables. Then, as $n\to \infty$, the limit of
$\textup{Cov}\big(F_n(M_{\textup{W}(a,b)}),\sqrt{n}[G_n,H_n](M_{\textup{W}(a,b)})\big)$ does not depend on $a$. 
\end{lemma}    
\begin{proof}
Lemma \ref{LemmaAdmissibleRMsettingCloserUnderBracket} ensures that $\sqrt{n}[G_n,H_n]$ is an admissible observable. It is enough to show that the contribution of pairs of trees sharing a single loop $\mathcal{L}$ is $o(1)$. Let $M_\textup{GUE}$ and $M'_\textup{GUE}$ be two standard GUE random matrices with identical diagonal entries and mutually independent off-diagonal entries. Repeating the counting argument in the proof of Lemma \ref{LemmaWick4AdmissibleObservablesRMsetting} shows that
\begin{equation*}
    \sqrt{n}\textup{Cov}\big(F_n(M),[G_n,H_n](M')\big) =\sum_{(p,q)\in\mathcal{L}}c_{F_n}(p)c_{\sqrt{n}[G_n,H_n]}(q)+o(1).
\end{equation*}

On the other hand, taking the conditional expectation of $F_n(M)$ over its off-diagonal entries gives a polynomial $D$ in the diagonal entries. Hence, by Proposition \ref{PropositionExpectationGUE},
\begin{equation*}
    \sqrt{n}\textup{Cov}\big(F_n(M),[G_n,H_n](M')\big)=\sqrt{n}\E\big[D(M')[G_n,H_n](M')\big]=0.\qedhere
\end{equation*}
\end{proof}

We finally show how several quantities remain well behaved for arbitrary $(a,b)$-Wigner random matrices.

\begin{lemma}\label{LemmaContributionOfoNonDiagonaltermsInBracketIszero}
Denote by $F_n$ and $G_n$ rescaled generalized brackets associated with binary trees $T$ and $S$ over a family of initial observables $F_{A_j,n_j,k_j}$. Additionally, suppose that $T$ has an even number of leaves. Then, as $n\to\infty$,
\begin{enumerate}
    \item $\E\big[F_n(M_{\textup{W}(a,b)})\big]=o(1)$.
    \item The limiting covariance of $F_n$ and $G_n$ is independent of $b$.
    \item If $S$ has an odd number of leaves, then
    $\E\big[F_n(M_{\textup{W}(a,b)})G_n(M_{\textup{W}(a,b)})\big]=o(1)$.
\end{enumerate}
\end{lemma}
\begin{proof}
A direct computation by induction on the number of leaves of a generalized bracket, shows that $F_n(M_{\textup{W}(a,b)}^T)=-F_n(M_{\textup{W}(a,b)})$ while if $S$ has an odd number of leaves, we have $G_n(M_{\textup{W}(a,b)}^T)=G_n(M_{\textup{W}(a,b)})$, see for instance Example \ref{ExampleMatrixAndTranspose}. At the same time, note that $\E\big[F_n(M_{\textup{W}(a,b)})^T)\big]=\E\big[F_n(M_{\textup{W}(a,b)})\big]+o(1)$. This proves the first item. By writing
\begin{equation*}
    F_n(M_{\textup{W}(a,b)})=\frac{1}{2}\big(F_n(M_{\textup{W}(a,b)})-F_n(M_{\textup{W}(a,b)}^T)\big),
\end{equation*}
However note that the paths whose underlying graph is a tree are invariant under transposition, hence $F_n$ can be written without trees and we conclude the second item. Finally, since the covariance expansion
in Lemma \ref{LemmaWick4AdmissibleObservablesRMsetting}
is invariant under simultaneous transposition, we obtain
$\textup{Cov}(F_n(M_{\textup{W}(a,b)}),G_n(M_{\textup{W}(a,b)}))=\textup{Cov}(F_n(M_{\textup{W}(a,b)}^T),G_n(M_{\textup{W}(a,b)}^T))+o(1)$, but we also have that $\textup{Cov}(F_n(M_{\textup{W}(a,b)}^T),G_n(M_{\textup{W}(a,b)}^T))=-\textup{Cov}(F_n(M_{\textup{W}(a,b)}),G_n(M_{\textup{W}(a,b)}))$. This concludes the proof of the third item.
\end{proof}

\subsection{Matching of covariances}

In this section we finish the proof of Theorem \ref{MainTheorem3} in the random matrix setting by matching the covariance of the random partition setting with the covariance of the random matrix setting. 

\begin{lemma}\label{LemmaCovarianceFirstLevel}
Let $i_1, i_2\in I$, $k_1,k_2\geq 1$, $t_1,t_2>0$ with $n_1=\lfloor t_1 n\rfloor$ and $n_2=\lfloor t_2 n \rfloor$. We then have that
\begin{equation*}
\begin{split}
\lim_{n\to\infty}n^{-\frac{k_1+k_2}{2}} \textup{Cov}\big( \textup{tr}(M_{A_{i_1}[n_1]}^{k_1}), \textup{tr}(M_{A_{i_2}[n_2]}^{k_2})\big)\hspace{6cm}\\
=(a-1)\binom{k_1}{\frac{k_1-1}{2}}\binom{k_2}{\frac{k_2-1}{2}}\alpha_{1,2} t_1^{\frac{k_1-1}{2}}t_2^{\frac{k_2-1}{2}}+2(b-2)\binom{k_1}{\frac{k_1-2}{2}}\binom{k_2}{\frac{k_2-2}{2}}\alpha_{1,2}^2 t_1^{\frac{k_1-2}{2}}t_2^{\frac{k_2-2}{2}}\\+
\sum_{j=1}^{\infty} j\binom{k_1}{\frac{k_1-j}{2}}\binom{k_2}{\frac{k_2-j}{2}} \alpha_{1,2}^j t_1^{\frac{k_1-j}{2}} t_2^{\frac{k_2-j}{2}}.
\end{split}
\end{equation*}
\end{lemma}
\begin{proof}
The proof follows \cite{Bo}. We use Lemma \ref{LemmaWick4AdmissibleObservablesRMsetting} along with Corollary \ref{CorollaryInitialObservablesRandomMatrixAreAdmissible}. Note that the number of unicycle paths with $k$ edges and cycle of length $j\geq 2$ is precisely $\binom{k}{\frac{k-j}{2}}$.
To compute the covariance we are interested in the count of certain pairs of unicycle graphs appearing in the expansions of $\textup{tr}\Big(M_{A_{i_1}[n_1]}^{k_1}\Big)$ and $\textup{tr}\Big(M_{A_{i_2}[n_2]}^{k_2}\Big)$. The overlap of unicycle graphs occurs at cycles. Assume that each cycle has length $j\geq 2$ then the vertices of the cycle live in the intersection of $A_{i_1}[n_1]$ and $A_{i_2}[n_2]$, while the branches have entries only in $A_{i_1}[n_1]$ for the first path and in $A_{i_2}[n_2]$ for the second path. This means that the leading order on the asymptotic number of such pair of unicycle graphs is precisely
\begin{equation*}
\#\big(A_{i_1}[n_1]\cap A_{i_2}[n_2]\big)^j \#A_{i_1}[n_1]^{\frac{k_1-j}{2}}\#A_{i_2}[n_2]^{\frac{k_2-j}{2}}.
\end{equation*}
After normalizing by $n^{\frac{k_1+k_2}{2}}=n^j\cdot n^{\frac{k_1-j}{2}}\cdot n^{\frac{k_2-j}{2}}$, we recover the limit $\alpha_{1,2}^j t_1^{\frac{k_1-j}{2}} t_2^{\frac{k_2-j}{2}}$. Finally by considering the total number of unicycle paths of lengths $k_1$ and $k_2$ with a cycle of length $j$ we conclude. 
\end{proof}

\begin{remark}
Note the similarity between the covariance formulas in Lemmas \ref{LemmaCovarianceInitialObservablesPartitionsGFF} and \ref{LemmaCovarianceFirstLevel}. Both formulas arise from matching cycles after pruning the leaves of unicycle graphs. The difference between them comes from an additional degree of freedom in the random partition setting. Indeed, in the symmetric group we have the identity
\begin{equation*}
(i_1\, i_2)(i_2\, i_3)\dots(i_{k-1}\,i_k) (i_k\, i_1)=(i_2\, i_3)\dots (i_{k-1}\,i_k)
\end{equation*}
this ensures that the matching between the cycles of length $j+1$ on the graphs only need to happen for $j$ vertices rather than $j+1$. 
\end{remark}

\begin{proof}[Proof of Theorem \ref{TheoremFirstLevel} for random matrices]
Denote the random variables
\begin{equation*}
\mathcal{M}_{k,t,i}:=\sqrt{\pi}\int_{-\infty}^{+\infty} x^k \big[\textup{H}_{A_i}(\sqrt{n}x,nt)-\E\textup{H}_{A_i}(\sqrt{n}x,nt)\big]\,dx.
\end{equation*}

A change of variables and integrating by parts gives that
\begin{equation*}
   \mathcal{M}_{k,t,i}=-\frac{\sqrt{\pi}}{n^{(k+1)/2}(k+1)}\Big(\int_\R x^{k+1} \, dm_{i,\lfloor tn \rfloor}(x)-\E\int_\R x^{k+1} \, dm_{i,\lfloor tn \rfloor}(x)\Big).
\end{equation*}

A direct application of Lemma \ref{LemmaCovarianceFirstLevel} gives
\begin{equation*}
\begin{split}
\lim_{n\to \infty} \textup{Cov}(\mathcal{M}_{k_1,t_1,i_1},\mathcal{M}_{k_2,t_2,i_2}) =\frac{\pi}{(k_1+1)(k_2+1)} \Bigg[\sum_{j=1}^{\infty} j\binom{k_1+1}{\frac{k_1+1-j}{2}}\binom{k_2+1}{\frac{k_2+1-j}{2}}\alpha_{12}^j t_1^{\frac{k_1+1-j}{2}}\times  \hspace{2mm}\\ t_2^{\frac{k_2+1-j}{2}} \hspace{-2mm} +(a-1)\binom{k_1+1}{\frac{k_1}{2}}\binom{k_2+1}{\frac{k_2}{2}}\alpha_{12} t_1^{\frac{k_1}{2}}t_2^{\frac{k_2}{2}}+2(b-2)\binom{k_1+1}{\frac{k_1-1}{2}}\binom{k_2+1}{\frac{k_2-1}{2}}\alpha_{12}^2 t_1^{\frac{k_1-1}{2}}t_2^{\frac{k_2-1}{2}}\Bigg].
\end{split}
\end{equation*}

At this point we need to analyze the combinatorial formula above, this can be done by means of the binomial expansion jointly with Cauchy's residue theorem. The rest of the proof follows the proof of Theorem \ref{TheoremFirstLevel} for random partitions step by step. 
\end{proof}

We now relate the covariance obtained in the random partition setting with the covariance obtained in the random matrix setting. To this end we introduce an auxiliary combinatorial definition. 

\begin{definition}\label{DefinitionGoodSetPartitions}
Let $M,k\geq 1$ be integers and $w=(e_1,\dots,e_k)$ be an ordered collection of labelled directed edges on a graph $G$. Denote $\mathcal{P}_M(w)$ the set of set partitions $\pi$ of these edges such that
\begin{enumerate}
\item Each block $B\in\pi$ contains at least two edges.
\item The number of blocks satisfies $2\#\pi\geq M$.
\item For each block $B\in\pi$, the edges in $B$ form a closed path according to the ordering induced by $w$.
\end{enumerate}
\end{definition}

\begin{example}
For $w=\big((1,2),(2,1),(1,2),(2,1)\big)$ and $\pi=\big\{\{1,2,3,4\}\big\}$ we have that $\pi \in \mathcal{P}_2(w)$ but $\pi \not \in \mathcal{P}_4(w)$.
\end{example}

The following lemma allows to reduce the length of the orders $w$ of Definition \ref{DefinitionGoodSetPartitions}.

\begin{lemma}\label{LemmaContractionDirectedEdges}
Let $M \geq 1$ and $w_1$ be an order of directed edges containing $(a,b),(c,d)$ and let $w_1'$ be the order obtained by deleting $(a,b),(c,d)$ and inserting $(a,d)$. Similarly, let $w_2$ be equal to $w_1$ by swapping the pair of edges $(a,b),(c,d)$ and $w_2'$ be obtained from $w_2$ by deleting $(c,d),(a,b)$ and inserting $(c,b)$. Then
\begin{equation*}
\#\mathcal{P}_M(w_1)-\#\mathcal{P}_M(w_2) = \delta_{b,c}\#\mathcal{P}_M(w_1')-\delta_{a,d}\#\mathcal{P}_M(w_2').
\end{equation*}
\end{lemma}
\begin{proof}
We note that if the edges $(a,b),(c,d)$ belong to a same block of size $2$ or to different blocks, then their difference cancels. If they belong to a same block of size at least $3$ we obtain the desired result. 
\end{proof}

We are interested in a specific application of Definition \ref{DefinitionGoodSetPartitions}. Let $\sigma_1,\dots,\sigma_m$ be cycles of length $p_1,\dots,p_m$ and $J \subseteq \{1,\dots,m\}$ we are interested in the graph with vertices on the joint support of the cycles and $p_1+\dots+p_m$ edges given by $\big(x,\sigma_r(x)\big)$ for each $x\in \textup{supp}(\sigma_r)$ and  $1\leq r\leq m$. We define an ordering on the edges $w_J$ as follows, we first order the cycles $\sigma_j$ for $j\not \in J$ in increasing order and then the cycles $\sigma_j$ for $j \in J$ decreasing order, we then read from right to left the edges in each cycle to obtain $w_J$.

\begin{example}
Let $\sigma_1=(1\,2)$, $\sigma_2=(4\,3)$ and $\sigma_3=(1\,2\,4)$. Then $m=3$, $p_1=2$, $p_2=2$ and $p_3=3$. For $J=\{2\}$ the ordering of the cycles is $\sigma_1,\sigma_3,\sigma_2$ and the resulting order of edges is $w_J=\big((4,3),(3,4),(4,1),(2,4),(1,2),(2,1),(1,2)\big)$.
\end{example}

We first present a combinatorial interpretation for the covariance against right nested brackets in the GUE case of the random matrix setting. Recall that we use the notation $X_\sigma=X_{i_1,i_2}X_{i_2,i_3}\cdots X_{i_{p},i_1}$ for  each cycle $\sigma=(i_1\,i_2\,\cdots\,i_p)$.

\begin{lemma}\label{LemmaGUECombinatorialInterpretationBracket}
Fix $M_{\textup{GUE}(1)}$ a standard GUE random matrix. Let $m \geq 3$, $\sigma_1,\dots,\sigma_m \in S_N$ be cycles of lengths $p_1,\dots,p_m \geq 2$, then for $M=p_1+\dots+p_m+2-m$ we have that
\begin{equation*}
\E\big[X_{\sigma_1}[X_{\sigma_2},\dots,X_{\sigma_m}]_R\big]=i^{m-2} \hspace{-4mm}\sum_{J\subseteq\{2,\dots,m-1\}}(-1)^{\#J}\#\mathcal{P}_M(w_J).
\end{equation*}
\end{lemma}
\begin{proof}
First note that for $w=\big((a_1,b_1),\dots,(a_k,b_k)\big)$ we have that
\begin{equation*}
\#\mathcal{P}_k(w) = \E\Big[\prod_{s=1}^k X_{a_s,b_s}\Big].
\end{equation*}
In fact it follows from $2\#\pi\geq k$ in Definition \ref{DefinitionGoodSetPartitions} that each block of $\pi$ has size $2$ and the conclusion follows from Wick's formula. We will now repeatedly use Lemma \ref{LemmaContractionDirectedEdges} to reduce the size of the order $w_J$ to conclude. Indeed note that the bracket of Gaussian entries gives $[X_{a,b},X_{c,d}] = i(\delta_{a,d}X_{c,b}-\delta_{b,c}X_{a,d})$, which coincides exactly with the difference obtained in Lemma \ref{LemmaContractionDirectedEdges}. We can then repeatedly apply the lemma on the sum of $\mathcal{P}_M(w_J)$ while expanding the bracket in the random matrix side to conclude. 
\end{proof}

From the lemma above we finally obtain the central relation between the random partition setting and the random matrix setting. 

\begin{lemma}\label{LemmaIdentifyingGUEandPlancherel}
Fix $M_{\textup{GUE}(1)}$ a standard GUE random matrix. Let $m \geq 3$, $\sigma_1,\dots,\sigma_m$ be cycles of lengths $p_1,\dots,p_m\geq 2$ and denote $v$ the size of the joint support of the cycles $\sigma_1,\dots,\sigma_m$. We have that if $2v+m\geq p_1+\dots+p_m+2$, then
\begin{equation*}
\E\big[X_{\sigma_1}[X_{\sigma_2},X_{\sigma_3},\dots,X_{\sigma_m}]_R\big]=\delta_e\big(\sigma_1[\sigma_2,\sigma_3,\dots,\sigma_m]_R\big).
\end{equation*}
\end{lemma}
\begin{proof}
We fix $M=p_1+\dots+p_m+2-m$, by Lemma \ref{LemmaGUECombinatorialInterpretationBracket} it is enough to show that
\begin{equation*}
i^{m-2}\hspace{-4mm} \sum_{J\subseteq\{2,\dots,m-1\}} (-1)^{\#J}\#\mathcal{P}_M(w_J) = \delta_e\big(\sigma_1[\sigma_2,\dots,\sigma_m]_R\big).
\end{equation*}

We now fix a partition $\pi$, we want to describe its contribution to the left hand side of the sum above. If for some $2\leq r\leq m-1$, no block of $\pi$ contains edges from $\sigma_a$, $\sigma_r$ and $\sigma_b$ with $a<r<b$, then adding or removing $r$ from $J$ preserves the order in that block. Hence, $\pi\in\mathcal{P}_M(w_J)$ if and only if $\pi\in\mathcal{P}_M(w_{J\triangle\{r\}})$, and the contribution of $\pi$ vanishes. We can then assume that each $2\leq r\leq m-1$ must appear in a block with edges from cycles of smaller and larger indices. Each block $B$ can satisfy this condition for at most $\#B-2$ indices, hence
\begin{equation*}
m-2\leq\sum_{B\in\pi}(\#B-2) =p _1+\dots+p_m-2\#\pi\leq m-2,
\end{equation*}
from which we get that $2\#\pi=M$. It follows that every block contains at most one edge from each cycle and then by the definition of $\pi$ that $\#\pi \geq v$. This with the hypothesis gives that $\#\pi=v$. We are now reduced to count the partitions $\pi$ such that each block contains at most one edge from each cycle and such that the number of blocks is equal to the joint support of the partitions. We immediately have that there is at most one partition satisfying this condition and by Definition \ref{DefinitionGoodSetPartitions} it exists only when the underlying product of the cycles under the order induced by $J$ is the identity. As shown in the proof of Lemma \ref{LemmaCovarianceInitialObservablesPartitionsHigherLevels}, this is precisely the quantity obtained when expanding $\delta_e(\sigma_1[\sigma_2,\dots,\sigma_m]_R)$.
\end{proof}

\begin{lemma}\label{LemmaCovarianceRandomMatrixSetting}
Fix $M_{\textup{W}(a,2)}$ an $(a,2)$-Wigner random matrix and let $F_{A,n,k}$ be the initial observables defined in equation (\ref{InitialObservablesRandomMatrices}). Let $m\geq 3$, $A_1,A_2,\dots,A_m$ a good family of sequence at level $m$, real values $t_1,\dots,t_m> 0$ and integers $k_1\dots,k_m\geq 1$. Set $n_r=\lfloor t_r n\rfloor$ and $F_{r,n}=\big(\frac{n_r}{n}\big)^{k_r/2} F_{A_r,n_r,k_r}$ for $r=1,\dots,m$. Then
\begin{equation*}
\begin{split}
\lim_{n\to \infty} n^{\frac{m-2}{2}} \tau\big(F_{1,n}[F_{2,n},\dots,F_{m,n}]_R\big)=i^{m-2}[z^0]\prod_{r=1}^m \Big(z_r-\frac{t_r}{z_r}\Big)\Big(z_r+\frac{t_r}{z_r}\Big)^{k_r-1} \hspace{-5mm}\sum_{J \subseteq \{2,\dots,m-1\}}\hspace{-2mm} (-1)^{|J|} \\ \hspace{-1mm} \times \sum_{G \in \mathcal{G}_{m}(J)} \prod_{v \in \mathcal{B}_G} \frac{\alpha_{\mathcal{N}(v)}}{z_{\mathcal{N}(v)}} \prod_{e\in \mathcal{E}_G} \frac{\alpha_{e}}{z_{e}- \alpha_{e}}.
\end{split}
\end{equation*}
Here $[z^0]$ extracts the coefficient of the monomial $z^0$ in the formal power series. 
\end{lemma}
\begin{proof}
By Lemma \ref{LemmaContributionOfDiagonaltermsInBracketIszero} and Lemma \ref{LemmaWick4AdmissibleObservablesRMsetting}, we can reduce ourselves to the case of a GUE random matrix, that is $M_{\textup{W}(a,2)}=M_{\textup{GUE}(1)}$. We can now apply Corollary \ref{CorollaryInitialObservablesRandomMatrixAreAdmissible} which jointly with the multilinearity of the generalized bracket gives
\begin{equation*}
\begin{split}
n^{\frac{m-2}{2}} \tau\big(F_{1,n}[F_{2,n},\dots,F_{m,n}]_R\big)= \hspace{-4mm}\sum_{\substack{2\leq p_r\leq k_r\\ k_r-p_r=0\,\textup{mod}\,2\\ 1\leq r\leq m}}\hspace{-2mm} \Bigg(\prod_{r=1}^m \frac{p_r}{k_r}\binom{k_r}{\frac{k_r-p_r}{2}} \Big(\frac{n_r}{n}\Big)^{\frac{k_r-p_r}{2}}\Bigg) n^{\frac{m-2-\sum_{r=1}^m p_r}{2}}\\ 
\times \sum_{\sigma_1,\dots,\sigma_m} \E\big[X_{\sigma_1} [X_{\sigma_2},\dots,X_{\sigma_m}]_R\big]+o(1),
\end{split}
\end{equation*}
where the sum runs over cycles $\sigma_r$ with $p_r$ entries in $A_r[n_r]$ for each $r=1,\dots,m$.

Denote by $v$ the number of distinct indices in the cycles $\sigma_1,\dots,\sigma_m$. Since there are $O(n^v)$ such tuples of cycles, the contribution of those satisfying $2v+m<p_1+\dots+p_m+2$ vanishes as $n\to \infty$. Hence we can apply Lemma \ref{LemmaIdentifyingGUEandPlancherel} and we have that
\begin{equation*}
\E\big[X_{\sigma_1} [X_{\sigma_2},\dots,X_{\sigma_m}]_R\big] =\delta_e\big(\sigma_1 [\sigma_2,\dots,\sigma_m]_R\big).
\end{equation*}

At this point we recover precisely the counting problem in equation (\ref{EquationSuperCounting}) in the proof of Lemma \ref{LemmaCovarianceInitialObservablesPartitionsHigherLevels} with the only difference being in the weight associated to each cycle, in this setting it is
\begin{equation*}
\frac{p_r}{k_r}\binom{k_r}{\frac{k_r-p_r}{2}} t_r^{\frac{k_r-p_r}{2}} =[z_r^{p_r}] \Big(z_r-\frac{t_r}{z_r}\Big) \Big(z_r+\frac{t_r}{z_r}\Big)^{k_r-1},
\end{equation*}
which concludes the proof.
\end{proof}

We can finally conclude the proof of Theorem \ref{MainTheorem3} in the random matrix setting. The proof follows closely the proof of the random partition setting with the advantage that there is no Markov--Krein transform. 

\begin{proof}[Proof of Theorem \ref{MainTheorem3} for random matrices]
For each $1\leq \ell\leq m$ and $T\in\mathcal{T}_\ell$,denote
\begin{equation*}
\mathcal{M}_{T,n}=\pi^{\frac{\ell}{2}}n^{\frac{\ell-1}{2}}\Bigg[\int_\R x_1^{k_1}\textup{H}_{A_{j_1}}(\sqrt{n}x_1,nt_1)\,dx_1,\dots,\int_\R x_\ell^{k_\ell}\textup{H}_{A_{j_\ell}}(\sqrt{n}x_\ell,nt_\ell)\,dx_\ell \Bigg]_T.
\end{equation*}
Let $n_r=\lfloor t_rn\rfloor$ and $F_{r,n}=(n_r/n)^{(k_r+1)/2}F_{A_{j_r},n_r,k_r+1}$ for each $1\leq r \leq \ell$, a direct integration by parts gives
\begin{equation*}
\mathcal{M}_{T,n}=(-1)^\ell\pi^{\frac{\ell}{2}}n^{\frac{\ell-1}{2}}\big[F_{1,n},F_{2,n},\dots,F_{\ell,n}\big]_T.
\end{equation*}
By Corollary \ref{CorollaryInitialObservablesRandomMatrixAreAdmissible} the initial observables $F_{r,n}$ are admissible. Hence Lemma
\ref{LemmaAdmissibleRMsettingCloserUnderBracket} ensures that $\mathcal{M}_{T,n}$ is admissible. We now fix $b=2$. Notice that by Lemma \ref{LemmaCenteringofBrackets}  we have that $\tau(\mathcal{M}_{T,n})=o(1)$, hence we can apply Lemma \ref{LemmaWick4AdmissibleObservablesRMsetting} which proves asymptotic Gaussianity of the generalized brackets. We are left to compute the covariance. 

Now Lemma \ref{LemmaContributionOfDiagonaltermsInBracketIszero} jointly with Lemma \ref{LemmaWick4AdmissibleObservablesRMsetting} allow us to reduce ourselves to the case where $M_{\textup{W}(a,2)}$ is a GUE random matrix $M_{\textup{GUE}(1)}$. Additionally,  Proposition \ref{PropositionExpectationGUE} ensures that $\tau([F,G])=0$ and by Proposition \ref{PropertySimplificationOfCovariance}, it is enough to compute the limiting covariance between an initial observable and a right-nested generalized bracket. Finally, Lemma \ref{LemmaCovarianceRandomMatrixSetting} with the change of variables
\begin{equation*}
x(z_r)=z_r+\frac{t_r}{z_r}, \, \hspace{2mm}\, dx(z_r)=\Big(z_r-\frac{t_r}{z_r}\Big) \frac{dz_r}{z_r},
\end{equation*}
allows to conclude following the same steps as in the proof of Theorem \ref{TheoremFirstLevel}. We now suppose that $\ell$ is even and $b\geq 1$. Note that Lemma \ref{LemmaContributionOfoNonDiagonaltermsInBracketIszero} ensures that $\tau(\mathcal{M}_{T,n})$ vanishes as $n\to \infty$ and that the resulting covariance is independent of $b$. Hence Lemma \ref{LemmaWick4AdmissibleObservablesRMsetting} shows that the covariance structure must coincide with the one obtained for $b=2$ which concludes the proof.
\end{proof}

It will be useful to understand how the statement of Theorem \ref{MainTheorem3} needs to be modified for generalized brackets at odd levels. Fortunately, the answer is given by Lemma \ref{LemmaContributionOfoNonDiagonaltermsInBracketIszero}.  

\begin{remark}\label{RemarkAdaptingTheorem3ToGeneralab}
In consideration of the proof of Theorem \ref{MainTheorem3} in the random matrix setting, we would like to know how does the statement changes for odd levels with $b\neq 2$. We need to implement two modifications. First, the generalized brackets is not necessarily asymptotically centered, so we need to subtract their expectations. Second, the limiting covariance kernel depends on $b$. By adapting the ideas of \cite{Ra26}, one can show that the resulting Gaussian hierarchy is obtained by perturbing its lower Fourier modes. For $b>2$ we obtain a Gaussian hierarchy with additional noise, for $1<b<2$ a partially conditioned Gaussian hierarchy, and for $b=1$ a conditioned Gaussian hierarchy.
\end{remark}

Finally, we note that the proof of the existence of Gaussian hierarchy for polynomial test functions follows directly from the random matrix construction. As seen in Theorem \ref{MainTheorem4} this can be extended for a larger class of functions, see Lemma \ref{LemmaHierarchyDitribution} for more details

\begin{proof}[Proof of Proposition \ref{PropKernelIsWellDefined}]
The positive semidefiniteness of the covariance structure for polynomial test functions follows from the convergence of covariances established in the proof of Theorem \ref{MainTheorem3} for random matrices.
\end{proof}

\section{Regularity and microscopic setting} \label{SectionRegularity}

\subsection{Preliminaries}\label{SectionPrelimsRegularity}

We start by introducing several analytic preliminaries that will be useful to establish the regularity of the Gaussian hierarchy and to obtain its microscopic limit. Throughout this section we identify $\C^\ell$ with $\R^{2\ell}$. For each Lebesgue integrable function $f$ on $\C^{\ell}$, denote its Fourier transform by
\begin{equation*}
    \mathcal{F}[f](\xi)=\widehat{f}(\xi)=\int_{\R^{2\ell}} f(x)e^{-2\pi i\xi\cdot x}\,dx.
\end{equation*}
The Fourier transform extends naturally to the space of tempered distributions $\mathcal{S}'(\R^{2\ell})$, the continuous dual of the Schwartz space $\mathcal{S}(\R^{2\ell})$ of smooth functions whose derivatives of all orders are rapidly decreasing. We now recall the main topological definitions used in the rest of the section. For $p \in [1,\infty)$ and a Lebesgue measurable function $f$ on $\R^{2\ell}$, we denote
\begin{equation*}
    \|f\|_{L^p} :=\bigg(\int_{\R^{2\ell}}|f(x)|^p\,dx\bigg)^{1/p},\hspace{2mm}\textup{ and }\hspace{2mm} \|f\|_{L^\infty}:=\textup{ess sup}_{x\in\R^{2\ell}}|f(x)|.
\end{equation*}
For each integer $r\geq 0$, denote by $C_c^r(U)$ the space of $r$ times continuously differentiable functions with compact support in $U$, equipped with the norm
\begin{equation*}
\|\varphi\|_{C^r}:=\max_{|s|\leq r}\|\partial^s\varphi\|_{L^\infty}.
\end{equation*}

Recall that a distribution $f\in\mathcal{D}'(U)$ extends to a continuous linear functional on $C_c^r(U)$ if for every compact subset $V\subset U$ there exists a constant $C>0$ such that
\begin{equation*}
    |f(\varphi)|\leq C\|\varphi\|_{C^r},
\end{equation*}
for every $\varphi\in C_c^\infty(U)$ supported in $V$. Additionally, for each $\psi\in C_c^\infty(U)$, the distribution $\psi f$ can be identified with a compactly supported distribution on $\R^{2\ell}$, given by $(\psi f)(\varphi)=f(\psi\varphi)$. In particular, $\psi f\in\mathcal{S}'(\R^{2\ell})$ and its Fourier transform is well defined. Recall the definition of local Hölder regularity given in Definition \ref{DefHolderRegularity}. Following \cite[Definition 2.1 and Remark 2.17]{FM17}, for $\gamma<0$ and an integer $r>|\gamma|$, we introduce
the norm
\begin{equation*}
    \|f\|_{\mathcal{C}^\gamma} :=\sup_{0<\lambda\leq 1} \sup_{\vec{z}\in\C^\ell} \sup_{\substack{\varphi\in C_c^\infty(B_0(1)) \\ \|\varphi\|_{C^r}\leq 1}} \lambda^{-\gamma}|f(\varphi_{\vec{z}}^\lambda)|.
\end{equation*}
Note that the choice of the integer $r>|\gamma|$ induces equivalent norms. The topology of the local Hölder space $\mathcal{C}_{\textup{loc}}^\gamma(U)$ is induced by the family of seminorms
\begin{equation*}
f\mapsto\|\chi f\|_{\mathcal{C}^\gamma}, \hspace{2mm} \textup{for}\hspace{2mm}\chi\in C_c^\infty(U).
\end{equation*}
When considering convergence in law in this space, we follow \cite{FM17} and work with the completion of $C_c^\infty(U)$ with respect to these seminorms.

Note that the Hölder and Sobolev spaces of negative regularity are particular instances of Besov spaces. More precisely, the usual Hölder and Sobolev norms are equivalent to the Besov norms $B^\gamma_{\infty,\infty}$ and $B^\gamma_{2,2}$ respectively, see \cite{BCD11} for a more detailed introduction to Littlewood--Paley theory. In particular, for every $\varepsilon>0$ we have the continuous embedding
\begin{equation*}
\mathcal{C}_{\textup{loc}}^\gamma(U) \subseteq H_{\textup{loc}}^{\gamma-\varepsilon}(U).
\end{equation*}

We now state the main tightness criterion used in the proofs of Theorems \ref{MainTheorem4} and \ref{MainTheorem5}, which is a direct consequence of \cite[Theorem 2.30]{FM17}.

\begin{lemma}\label{LemmaTightnessCriterion}
Let $U\subseteq\R^{2\ell}$ be an open set, $\gamma<0$ and $\{f_n\}_{n=1}^\infty$ a family of centered Gaussian random distributions on $U$ that extend to continuous linear functionals on $C_c^r(U)$ for some integer $r>|\gamma|$. Suppose that for every compact subset $V\subset U$ there exists a constant $M>0$ such that
\begin{equation*}
\sup_{n\geq1}\sup_{z\in V} \E\big[|f_n(\varphi_z^\lambda)|^2\big] \leq M\lambda^{2\gamma},
\end{equation*}
for every $\varphi\in C_c^r(B_0(1))$ satisfying $\|\varphi\|_{C^r}\leq1$ and every $\lambda>0$ small enough. Then the family $\{f_n\}_{n=1}^\infty$ is tight in $\mathcal{C}_{\textup{loc}}^{\gamma-\varepsilon}(U)$ for every $\varepsilon>0$.
\end{lemma}
\begin{proof}
By Gaussianity, for every $p\geq 2$ we have that
\begin{equation*}
\sup_{n\geq1}\sup_{\vec{z}\in V} \E\big[|f_n(\varphi_{\vec{z}}^\lambda)|^p\big]^{1/p} \leq C_p\lambda^\gamma.
\end{equation*}
In particular, these bounds imply the moment estimates of \cite[Theorem 2.30]{FM17} and the conclusion follows by taking $p>2\ell/\varepsilon$ in that statement.
\end{proof}

Note that by applying Lemma \ref{LemmaTightnessCriterion} to a single centered Gaussian random distribution we obtain a sufficient condition for almost sure local $(\gamma-\varepsilon)$-Hölder regularity.

\subsection{Fourier mode estimates} \label{SectionFourierEstimates} 

Here and throughout the rest of the paper, when considering a Gaussian field $\mathfrak{H}_T$ for $T\in\mathcal{T}_\ell$, we fix indices $j_1,\dots,j_\ell\in I$ and identify the corresponding component $\prod_{r=1}^\ell\mathbb{H}_{j_r}$ with $\mathbb{H}^\ell$. Additionally, we will use the following notation, denote by $\vec{z}=(z_1,\dots,z_\ell)$, $\vec{t}=(t_1,\dots,t_\ell)$ and $\vec{\theta}=(\theta_1,\dots,\theta_\ell)$, where
\begin{equation*}
z_r=\sqrt{t_r}e^{i\theta_r}, \hspace{2mm}\textup{ for }1\leq r\leq\ell.
\end{equation*}
For instance, when integrating over $\mathbb{H}^\ell$, we denote by $d\vec{z}$ the Lebesgue measure on $\C^\ell$. We now introduce several estimates for the Fourier modes of the Gaussian hierarchy. More precisely we are interested in the quantities 
\begin{equation*}
Y_{\vec{k}}^T\big(t_1,\dots,t_\ell\big):=\int_{(0,\pi)^\ell} \hspace{-2mm}\mathfrak{H}_T\big(\sqrt{t_1}e^{i\theta_1},\dots,\sqrt{t_\ell}e^{i\theta_\ell}\big) \prod_{r=1}^\ell\sin(k_r \theta_r)\,d\vec{\theta}\hspace{1mm} \textup{ for }\hspace{1mm} \vec{k}=(k_1,\dots,k_\ell).
\end{equation*}
Note that these are well defined, as these terms correspond to integrating with respect to the Chebyshev polynomials. That is, denoting $U_k$ the Chebyshev polynomial of the second kind of degree $k$, defined by $U_k(\cos(\theta))=\frac{\sin((k+1)\theta)}{\sin(\theta)}$, we have that under the change of variables $x(z_r)=2\sqrt{t_r}\cos(\theta_r)$ we can write
\begin{equation*}
\begin{split}
Y_{\vec{k}}^T(t_1,\dots,t_\ell)
=2^{-\ell} \prod_{r=1}^\ell t_r^{-1/2}\hspace{-2mm} \int\limits_{\substack{z_1\in\mathbb{H}_{j_1}\\|z_1|^2=t_1}} \hspace{-1mm}\cdots\hspace{-1mm} \int\limits_{\substack{z_\ell\in\mathbb{H}_{j_\ell}\\|z_\ell|^2=t_\ell}} \hspace{-1mm}\mathfrak{H}_T(z_1,\dots,z_\ell) \prod_{r=1}^\ell U_{k_r-1}\bigg(\frac{x(z_r)}{2\sqrt{t_r}}\bigg) \frac{dx(z_r)}{dz_r}\, d\vec{z}.
\end{split}
\end{equation*}
Note that these random variables are defined by integrating $\mathfrak{H}_T$ against polynomial test functions and hence by Proposition \ref{PropKernelIsWellDefined} they are well defined. We start with a combinatorial property of the interaction maps of Definition \ref{DefinitionInteractionMaps} that will be useful to estimate the Fourier modes and to describe the microscopic limit. 

\begin{lemma}\label{LemmaBoundMatchingEdgesInteractionMaps}
Let $G$ be an interaction map with $m\geq 3$ white vertices and let $\mathcal{M}$ be a partial matching of the white vertices. Then we have that $\#(\mathcal{E}_G\cap \mathcal{M})  \leq m-2$.
\end{lemma}
\begin{proof}
Denote by $G'$ the subgraph of $G$ consisting of the white vertices and with edges $\mathcal{E}_G\cap \mathcal{M}$, see Example \ref{ExampleInteractionMapMatching}. First notice that if $\#(\mathcal{E}_G\cap \mathcal{M})=0$ the statement of the Lemma is trivial, hence we will assume that $\#(\mathcal{E}_G\cap \mathcal{M}) \geq 1$. Let $q$ denote the number of pairs in $\mathcal{M}$ joined by at least one edge of $G'$, so that $G'$ consists of $q$ connected components having exactly two vertices each and $m-2q$ isolated vertices. Denote by $\mathcal{R}$ the collection of connected regions of the complement of $G'$ on the sphere. By Euler's formula for disconnected planar graphs, we have that
\begin{equation}\label{EquationCountingVerticesOfGraphD}
\#\mathcal{R}=1+\big(q+(m-2q)\big)-m+\#(\mathcal{E}_G\cap \mathcal{M})=1+\#(\mathcal{E}_G\cap \mathcal{M})-q.
\end{equation}

For each region $F\in\mathcal{R}$, denote by $p_F$ the number of boundary components of $F$ containing at least one edge of $G'$, and by $b_F$ the number of isolated white vertices incident to $F$. Note that each connected component of $G'$ consisting of two white vertices joined by $d$ edges is incident to exactly $d$ distinct complementary regions. Hence,
\begin{equation}\label{EquationCountingEdgesOfGraphD}
\sum_{F\in\mathcal{R}}p_F=\#(\mathcal{E}_G\cap \mathcal{M}) \hspace{2mm}\textup{ and }\hspace{2mm} \sum_{F\in\mathcal{R}}b_F=m-2q.
\end{equation}

\begin{figure}[h!]
    \centering
    \vspace{-2mm}
    \includegraphics[width=0.7\linewidth]{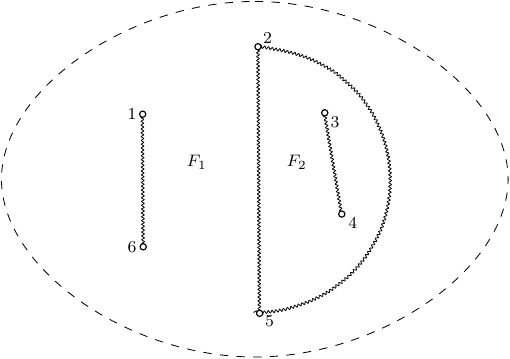}
    \caption{Graph $G'$ from Example \ref{ExampleInteractionMapMatching}.}
    \label{FigureInteractionMapMatching}
\end{figure}

We claim that $p_F+b_F\geq 2$ for each $F\in\mathcal{R}$. Since $\#(\mathcal{E}_G\cap \mathcal{M})\geq 1$ every region has at least one boundary component consisting of edges of $G'$. Now suppose that $p_F=1$ and $b_F=0$, then the only white vertices incident to $F$ are the two vertices corresponding to a pair in $\mathcal{M}$. Because each black vertex of $G$ is connected to at least three distinct white vertices, the region $F$ cannot contain any black vertex. Additionally, any edge joining these two white vertices already belongs to $G'$. Therefore $F$ would correspond to a face of degree two in $G$, contradicting the definition of an interaction map. We obtain that
\begin{equation*}
    2\big(1+\#(\mathcal{E}_G\cap \mathcal{M})-q\big)=2\#\mathcal{R}
    \leq\sum_{F\in\mathcal{R}}(p_F+b_F)
    =\#(\mathcal{E}_G\cap \mathcal{M})+m-2q,
\end{equation*}
from which we finally conclude $\#(\mathcal{E}_G\cap \mathcal{M}) \leq m-2$.
\end{proof}

Note that the identity $\#(\mathcal{E}_G\cap \mathcal{M})=m-2$ in Lemma \ref{LemmaBoundMatchingEdgesInteractionMaps} is attained exactly when $p_F+b_F=2$ for each $F\in\mathcal{R}$. This will be useful when describing the microscopic limit of the Gaussian hierarchy in Section \ref{SectionMicroscopicLimit}. We now use this result to state the main bounds concerning the Fourier modes of a fixed level of the Gaussian hierarchy. 

\begin{example}\label{ExampleInteractionMapMatching}
Consider the interaction map $G_2$ from Example \ref{ExampleInteractionMaps6m} with the matching $\mathcal{M}=\{(1,6),(2,5),(3,4)\}$, in Figure \ref{FigureInteractionMapMatching} we show the resulting graph $G'$. Here we have $q=3$ connected components that separate the sphere into two regions $\mathcal{R}=\{F_1,F_2\}$ and for both the number of boundary components is $p_{F_1}=p_{F_2}=2$ and the number of isolated white vertices is $b_{F_1}=b_{F_2}=0$. Note that in this example we have $\#(\mathcal{E}_G\cap \mathcal{M})=m-2=4$.
\end{example}

\begin{proposition}\label{LemmaCovarianceFourierModes}
Let $\ell\geq 2$, $T\in\mathcal{T}_\ell$ and fix $\mathfrak{H}_T$. We then have the following.
\begin{enumerate}
    \item The covariance $\E\big[Y_{\vec{k}}^T(\vec{t})Y_{\vec{k}'}^T(\vec{t}\,')\big]$ is continuous in $\vec{t}$ and $\vec{t}\,'$.
    \item For every compact set $V\subset (0,\infty)^\ell$, 
\begin{equation*}
\sup_{\vec{t},\vec{t}\,'\in V} \sum_{\vec{k},\vec{k}'\in\{1,\dots,N\}^\ell} \Big|\E\big[Y_{\vec{k}}^T(\vec{t}) Y_{\vec{k}'}^T(\vec{t}\,')\big]\Big| =O\big(N^{6\ell-6}\big).
\end{equation*}
\item For each $\vec{t}^\ast \in (0,\infty)^\ell$ such that $0<\alpha_{sr}(t^\ast_{s},t^\ast_{r}) <\min(t^\ast_{s},t^\ast_{r})$, for $1\leq s<r\leq\ell$, there exists a compact neighborhood $V$ of $\vec{t}^\ast$ satisfying
\begin{equation*}
\sup_{\vec{t},\vec{t}\,'\in V}\sum_{\vec{k},\vec{k}'\in\{1,\dots,N\}^\ell}\Big|\E\big[Y_{\vec{k}}^T(\vec{t})Y_{\vec{k}'}^T(\vec{t}\,')\big]\Big|=O\big(N^{2\ell-2}\big).
\end{equation*}
\end{enumerate}
\end{proposition}
\begin{proof}
We use the covariance kernel of equation
(\ref{MasterEquationCovarianceKernelHierarchy}). Start by simplifying the notation to $\vec{t}\,'=(t_{\ell+1},\dots,t_{2\ell})$ and $\vec{k}'=(k_{\ell+1},\dots,k_{2\ell})$. We fix $m=2\ell$. Note that the number of edges between white vertices of an interaction map $G$ with $m$ white vertices satisfies
\begin{equation*}
    \#\mathcal{E}_G\leq 3m-6.
\end{equation*}
Indeed, by the definition of interaction maps we have that
\begin{equation*}
    \sum_{v\in\mathcal{B}_G}\deg(v)
    =m-2+2\#\mathcal{B}_G
    \hspace{2mm}\textup{ and }\hspace{2mm}
    \#\mathcal{B}_G\leq m-2.
\end{equation*}
Now Euler's formula with the number of faces of $G$ being
$\#\mathcal{E}_G+\#\mathcal{B}_G$ gives
\begin{equation*}
3\big(\#\mathcal{E}_G+\#\mathcal{B}_G\big) \leq 2\big(\#\mathcal{E}_G+2\#\mathcal{B}_G+m-2\big),
\end{equation*}
from which we conclude that $\#\mathcal{E}_G\leq\#\mathcal{B}_G+2m-4\leq 3m-6$.

We now study the contribution of a single interaction map $G$ to the covariance of two Fourier modes. For each edge $e=(r,s)\in\mathcal{E}_G$ we have that
\begin{equation*}
\frac{\alpha_e}{z_e-\alpha_e} = \sum_{d_e=1}^\infty \Big(\frac{\alpha_e}{z_e}\Big)^{d_e} = \sum_{d_e=1}^\infty \Big(\frac{\alpha_{rs}}{\sqrt{t_rt_s}}\Big)^{d_e} e^{-id_e(\theta_r+\theta_s)}.
\end{equation*}
Similarly, the factor associated with each black vertex $v\in\mathcal{B}_G$ is
\begin{equation*}
\frac{\alpha_{\mathcal{N}(v)}}{z_{\mathcal{N}(v)}} = \frac{\alpha_{\mathcal{N}(v)}}{\prod_{r\in\mathcal{N}(v)}\sqrt{t_r}} \prod_{r\in\mathcal{N}(v)}e^{-i\theta_r}.
\end{equation*}
By applying the conjugate difference operators $\Delta_1,\dots,\Delta_m$ and using the orthogonality of the sine functions, we obtain that each choice of integers $(d_e)_{e\in\mathcal{E}_G}$ contributes only to the covariance of Fourier modes with indices satisfying
\begin{equation}\label{EquationFourierIndicesInteractionMap}
    k_r=
    \#\big\{v\in\mathcal{B}_G:r\in\mathcal{N}(v)\big\}
    +\sum_{\substack{e\in\mathcal{E}_G\\r\in e}}d_e,
    \hspace{2mm}\textup{ for }1\leq r\leq m.
\end{equation}

Note that this immediately implies that for fixed Fourier indices the covariance is given by a finite sum of continuous functions of the time
parameters, this gives item $(1)$.

We now restrict ourselves to $k_r\leq N$ for $1\leq r\leq m$, equation
(\ref{EquationFourierIndicesInteractionMap}) implies that $d_e\leq N$ for each $e\in\mathcal{E}_G$. Additionally, on each compact subset of $(0,\infty)^m$ the factors associated with black vertices are uniformly bounded. Hence the contribution of each interaction map to the sum in the proposition is bounded up to a constant by
\begin{equation}\label{EquationBoundFourierModesSingleMap}
\sum_{\substack{1\leq d_e\leq N\\e\in\mathcal{E}_G}} \prod_{e=(r,s)\in\mathcal{E}_G} \Big(\frac{\alpha_e}{\sqrt{t_rt_s}}\Big)^{d_e} = \prod_{e=(r,s)\in\mathcal{E}_G} \Bigg(\sum_{d_e=1}^N \Big(\frac{\alpha_e}{\sqrt{t_rt_s}}\Big)^{d_e}\Bigg).
\end{equation}
Note that since $\alpha_e\leq\min(t_r,t_s)\leq\sqrt{t_rt_s}$, equation (\ref{EquationBoundFourierModesSingleMap}) is bounded by $N^{\#\mathcal{E}_G}$. Hence item $(2)$ follows from $\#\mathcal{E}_G\leq 6\ell-6$ and the fact that there are finitely many interaction maps.

Finally, note that by the continuity of the overlaps, we can choose a small enough compact neighborhood $V$ of $\vec{t}^\ast$ and a constant $\delta<1$ such that for all $\vec{t},\vec{t}\,'\in V$ we have
\begin{equation*}
\frac{\alpha_{rs}}{\sqrt{t_rt_s}}\leq \delta \hspace{2mm}\textup{ for }\hspace{2mm} \{r,s\} \not \in \big\{\{1,\ell+1\},\dots,\{\ell,2\ell\}\big\}.
\end{equation*}
Hence, the factors of (\ref{EquationBoundFourierModesSingleMap}) associated with these edges are uniformly bounded by $\sum_{d=1}^\infty \delta^d$. For the factors associated with edges joining the vertices $r$ and $\ell+r$ for some $1\leq r\leq\ell$, Lemma \ref{LemmaBoundMatchingEdgesInteractionMaps} ensures that there are at most $2\ell-2$ such edges, hence equation (\ref{EquationBoundFourierModesSingleMap}) is $O(N^{2\ell-2})$, which concludes the proof.
\end{proof}

We now introduce the truncated Fourier series of the Gaussian hierarchy which plays a central role in the proofs of Theorem \ref{MainTheorem4} and Theorem \ref{MainTheorem5}. That is, for each $N\geq 1$ we denote by $\mathfrak{H}_T^{(N)}$ the truncated Fourier series of $\mathfrak{H}_T$, given by
\begin{equation*}
\mathfrak{H}_T^{(N)}(z_1,\dots,z_\ell):=\Big(\frac{2}{\pi}\Big)^\ell \hspace{-2mm}\sum_{\vec{k}\in\{1,\dots,N\}^\ell} Y_{\vec{k}}^T(t_1,\dots,t_\ell) \prod_{r=1}^\ell\sin(k_r\theta_r),
\end{equation*}
Additionally, for each smooth test function $\varphi$ with compact support in $\mathbb{H}^\ell$, we denote
\begin{equation*}
\mathfrak{H}_T^{(N)}(\varphi):=\int_{\mathbb{H}^\ell} \mathfrak{H}_T^{(N)}(\vec{z})\varphi(\vec{z})\,d\vec{z},
\end{equation*}
where the integral is defined by means of the continuity of the covariance of the Fourier modes of Proposition \ref{LemmaCovarianceFourierModes}. The following notation will be useful, for each $\vec{k}=(k_1,\dots,k_\ell)\in\N^\ell$, we denote $\|\vec{k}\|_\infty=\max_{1\leq r\leq\ell} k_r$.

\begin{lemma}\label{LemmaFourierEstimatesTestFunctions}
Let $\ell\geq 2$ and $T\in\mathcal{T}_\ell$. For every
$\varphi\in C_c^\infty(\mathbb{H}^\ell)$, the sequence
$\mathfrak{H}_T^{(N)}(\varphi)$ converges in $L^2$ to a
random variable that we denote by $\mathfrak{H}_T(\varphi)$.
Additionally, if $\varphi$ is supported in $\big\{\vec{z}\in\mathbb{H}^\ell: (|z_1|^2,\dots,|z_\ell|^2)\in V\big\}$ where $V$ is as in item (3) of Proposition \ref{LemmaCovarianceFourierModes}, then for every integer $r>\ell-1$ there exists a constant $M>0$ such that
\begin{equation*}
\E\big[|\mathfrak{H}_T(\varphi)-\mathfrak{H}_T^{(N)}(\varphi)|^2\big]^{1/2} \leq M N^{\ell-1-r}\sum_{s=1}^\ell\|\partial_{\theta_s}^r\varphi\|_{L^1}.
\end{equation*}
\end{lemma}
\begin{proof}
For each smooth test function $\varphi$ with compact support in $\mathbb{H}^\ell$, denote
\begin{equation*}
\varphi_{\vec{k}}(\vec{t}) :=\int_{(0,\pi)^\ell}\varphi(\vec{z}) \prod_{s=1}^\ell\sin(k_s\theta_s)\,d\vec{\theta}.
\end{equation*}
Since $d\vec{z}=2^{-\ell}d\vec{t}\,d\vec{\theta}$, we have that
\begin{equation*}
\mathfrak{H}_T^{(N)}(\varphi) = \frac{1}{\pi^\ell} \sum_{\vec{k}\in\{1,\dots,N\}^\ell} \int_{(0,\infty)^\ell} Y_{\vec{k}}^T(\vec{t})\varphi_{\vec{k}}(\vec{t})\,d\vec{t}.
\end{equation*}
By integrating by parts $r$ times with respect to $\theta_s$ corresponding to $k_s=\|\vec{k}\|_\infty$, we obtain
\begin{equation}\label{EquationDecayFourierTestFunction}
|\varphi_{\vec{k}}(\vec{t})|\leq\frac{1}{\|\vec{k}\|_\infty^r}\sum_{s=1}^\ell\int_{(0,\pi)^\ell}|\partial_{\theta_s}^r\varphi(\vec{z})|\,d\vec{\theta}.
\end{equation}

Now let $V\subset(0,\infty)^\ell$ be a compact such that $(|z_1|^2,\dots,|z_\ell|^2)\in V$ for every $\vec{z}\in\textup{supp}(\varphi)$. For each pair of integers $N<N'\leq 2N$, we have that
\begin{equation*}
\E\big[|\mathfrak{H}_T^{(N')}(\varphi)-\mathfrak{H}_T^{(N)}(\varphi)|^2\big] \leq\frac{1}{\pi^{2\ell}}\int_V\int_V \sum_{\substack{N<\|\vec{k}\|_\infty\leq N'\\N<\|\vec{k}'\|_\infty\leq N'}} \big|\E\big[Y_{\vec{k}}^T(\vec{t}) Y_{\vec{k}'}^T(\vec{t}\,')\big]\varphi_{\vec{k}}(\vec{t})\varphi_{\vec{k}'}(\vec{t}\,')\big| \,d\vec{t}\,d\vec{t}\,'.
\end{equation*}

First note that equation (\ref{EquationDecayFourierTestFunction})
with item $(2)$ of Proposition \ref{LemmaCovarianceFourierModes} give
\begin{equation*}
\E\big[|\mathfrak{H}_T^{(N')}(\varphi)-\mathfrak{H}_T^{(N)}(\varphi)|^2\big]^{1/2}\leq M N^{3\ell-3-r} \sum_{s=1}^\ell\|\partial_{\theta_s}^r\varphi\|_{L^1}.
\end{equation*}
By taking $r>3\ell-3$, summing over dyadic intervals and applying Minkowski's inequality, we get that $\mathfrak{H}_T^{(N)}(\varphi)$ is a Cauchy sequence in $L^2$, denote by $\mathfrak{H}_T(\varphi)$ its limit. Now assuming that $V$ satisfies the hypothesis of item $(3)$ of Proposition \ref{LemmaCovarianceFourierModes}, equation (\ref{EquationDecayFourierTestFunction}) gives that
\begin{equation*}
\E\big[|\mathfrak{H}_T^{(N')}(\varphi)-\mathfrak{H}_T^{(N)}(\varphi)|^2\big]^{1/2}\leq C N^{\ell-1-r}\sum_{s=1}^\ell\|\partial_{\theta_s}^r\varphi\|_{L^1}.
\end{equation*}

Finally, taking $r>\ell-1$ and applying Minkowski's inequality gives
\begin{align*}
\E\big[|\mathfrak{H}_T(\varphi) -\mathfrak{H}_T^{(N)}(\varphi)|^2\big]^{1/2} & \leq \sum_{j=0}^\infty\E\big[|\mathfrak{H}_T^{(2^{j+1}N)}(\varphi)-\mathfrak{H}_T^{(2^jN)}(\varphi)|^2\big]^{1/2}\\
    &\leq M N^{\ell-1-r} \left(\sum_{j=0}^\infty 2^{j(\ell-1-r)}\right) \sum_{s=1}^\ell\|\partial_{\theta_s}^r\varphi\|_{L^1}. \qedhere
\end{align*}
\end{proof}

\subsection{Regularity bounds} \label{SectionHolderRef}
In this section we prove Theorem \ref{MainTheorem4}. We start by showing that the Gaussian hierarchy can be realized as a random distribution.

\begin{lemma}\label{LemmaHierarchyDitribution}
Let $\ell\geq 2$ and $T\in \mathcal{T}_\ell$, then $\mathfrak{H}_T\in \mathcal{D}'(\mathbb{H}^\ell)$ almost surely.
\end{lemma}
\begin{proof}
Note that in Lemma \ref{LemmaFourierEstimatesTestFunctions} we already defined $\mathfrak{H}_T(\varphi)$ as a random variable for every $\varphi\in C_c^\infty(\mathbb{H}^\ell)$. We still need to show that $\mathfrak{H}_T$ admits a realization as an almost surely continuous linear functional on $C_c^\infty(\mathbb{H}^\ell)$. Start by fixing a compact box $V\subset(0,\infty)^\ell$ and an integer $r>3\ell-3$. By item (1) of Proposition \ref{LemmaCovarianceFourierModes}, we can choose jointly measurable versions of $Y_{\vec{k}}^T(\vec{t})$. Now let $\varphi\in C_c^\infty(\mathbb{H}^\ell)$ with support in $\{\vec{z}\in\mathbb{H}^\ell: (|z_1|^2,\dots,|z_\ell|^2)\in V\}$.
We want to study the sum given by 
\begin{equation}\label{EquationRealizationOfHierarchySmooth}
\mathfrak{H}_T(\varphi) =\frac{1}{\pi^\ell} \sum_{\vec{k}\in\N_{\geq 1}^\ell} \int_V Y_{\vec{k}}^T(\vec{t}) \varphi_{\vec{k}}(\vec{t})\,d\vec{t}.
\end{equation}

First note that the Cauchy--Schwarz inequality gives
\begin{equation*}
\sum_{\vec{k}\in\N_{\geq 1}^\ell}\int_V|Y_{\vec{k}}^T(\vec{t})\varphi_{\vec{k}}(\vec{t})|\,d\vec{t} \leq \Bigg(\sum_{\vec{k}\in\N_{\geq 1}^\ell}\frac{1}{\|\vec{k}\|_\infty^{2r}}\int_V |Y_{\vec{k}}^T(\vec{t})|^2\,d\vec{t}\Bigg)^{\tfrac{1}{2}}\Bigg(\sum_{\vec{k}\in\N_{\geq 1}^\ell}\|\vec{k}\|_\infty^{2r}\int_V |\varphi_{\vec{k}}(\vec{t})|^2\,d\vec{t}\Bigg)^{\tfrac{1}{2}}.
\end{equation*}

For the first term, item (2) of Proposition
\ref{LemmaCovarianceFourierModes} gives that
\begin{align*}
\E\Bigg[\sum_{\vec{k}\in\N_{\geq 1}^\ell} \frac{1}{\|\vec{k}\|_\infty^{2r}} \int_V |Y_{\vec{k}}^T(\vec{t})|^2\,d\vec{t}\Bigg]&\leq \sum_{j=0}^\infty 2^{-2jr} \int_V\sum_{\|\vec{k}\|_\infty
\leq 2^{j+1}} \E\big[|Y_{\vec{k}}^T(\vec{t})|^2\big]\,d\vec{t}\\
&\leq C\sum_{j=0}^\infty 2^{j(6\ell-6-2r)}<\infty.
\end{align*}

For the second term, we integrate by parts $r$ times and simplify using the orthogonality of the Fourier terms to obtain
\begin{equation*}
\sum_{\vec{k}\in\N_{\geq 1}^\ell}\|\vec{k}\|_\infty^{2r}\int_V |\varphi_{\vec{k}}(\vec{t})|^2\,d\vec{t}\leq\sum_{s=1}^\ell\sum_{\vec{k}\in\N_{\geq 1}^\ell}k_s^{2r}\int_V|\varphi_{\vec{k}}(\vec{t})|^2\,d\vec{t}\leq C\sum_{s=1}^\ell\|\partial_{\theta_s}^r\varphi\|_{L^2}^2.
\end{equation*}
We conclude that the series given in equation (\ref{EquationRealizationOfHierarchySmooth}) is almost surely absolutely convergent and defines a linear functional satisfying
\begin{equation*}
    |\mathfrak{H}_T(\varphi)| \leq C_V\sum_{s=1}^\ell \|\partial_{\theta_s}^r\varphi\|_{L^2},
\end{equation*}
where $C_V$ is almost surely finite. This ensures the continuity of the linear functional on test functions with support in a fixed compact subset. We extend the result by considering a countable covering of
$(0,\infty)^\ell$ by compact sets.
\end{proof}

We now remind the reader the definition of the open set $O$, given by
\begin{equation*}
O:=\Big\{(z_1,\dots,z_\ell)\in  \mathbb{H}^\ell: 0<\alpha_{sr}\big(|z_s|^2,|z_r|^2\big)<\min\big(|z_s|^2,|z_r|^2\big),\, \textit{for } 1\leq s <r \leq \ell\Big\}.
\end{equation*}

\begin{proof}[Proof of item (1) of Theorem \ref{MainTheorem4}]
Note that because $\mathfrak{H}_T$ is
Gaussian, Lemma \ref{LemmaTightnessCriterion} implies that it has local $(1-\ell-\varepsilon)$-Hölder regularity on $O$ almost surely, for every $\varepsilon>0$. We need to verify the hypothesis of the lemma.  That is, we fix a compact subset $V\subset O$ and an integer $r>3\ell-3$. We want to bound $\E\big[|\mathfrak{H}_T(\varphi_{\vec{z}}^\lambda)|^2\big]$ uniformly over $\vec{z}\in V$, for every $\varphi\in C_c^\infty(B_0(1))$ satisfying $\|\varphi\|_{C^r}\leq 1$ and for $\lambda>0$ small enough.

Now by the compactness of $V$ and item (3) of Proposition \ref{LemmaCovarianceFourierModes}, we can find finitely many compact neighborhoods $V_1,\dots,V_m$ so that for each $\vec{z}\in V$ and every $\lambda>0$ small enough, the support of $\varphi_{\vec{z}}^\lambda$ is contained in $\big\{(w_1,\dots,w_\ell)\in\mathbb{H}^\ell:(|w_1|^2,\dots,|w_\ell|^2)\in V_j\big\}$ for some $1\leq j\leq m$. A direct application of item (3) of Proposition \ref{LemmaCovarianceFourierModes} gives $\E\big[|\mathfrak{H}_T^{(N)}(\varphi_{\vec{z}}^\lambda)|^2 \big]^{1/2}\leq cN^{\ell-1}\|\varphi_{\vec{z}}^\lambda\|_{L^1}$. This jointly with Lemma
\ref{LemmaFourierEstimatesTestFunctions}, gives
\begin{equation}\label{EquationRegularityTestFunctionEstimate}
\E\big[|\mathfrak{H}_T(\varphi_{\vec{z}}^\lambda)|^2\big]^{1/2}\leq c\Big(N^{\ell-1}\|\varphi_{\vec{z}}^\lambda\|_{L^1}+N^{\ell-1-r}\sum_{s=1}^\ell\|\partial_{\theta_s}^r\varphi_{\vec{z}}^\lambda\|_{L^1}\Big).
\end{equation}
Note that we can simplify $\|\varphi_{\vec{z}}^\lambda\|_{L^1} =\|\varphi\|_{L^1}$. Additionally, we have that
\begin{equation*}
\sum_{s=1}^\ell\|\partial_{\theta_s}^r\varphi_{\vec{z}}^\lambda\|_{L^1}
\leq c\sum_{|\beta|\leq r}\|\partial^\beta\varphi_{\vec{z}}^\lambda\|_{L^1}
=c\sum_{|\beta|\leq r}\lambda^{-|\beta|}\|\partial^\beta\varphi\|_{L^1}\leq c\lambda^{-r}.
\end{equation*}
Finally, by taking $N=\lfloor\lambda^{-1}\rfloor+1$ in equation (\ref{EquationRegularityTestFunctionEstimate}), we conclude that
\begin{equation*}
\sup_{\vec{z}\in V} \E\big[|\mathfrak{H}_T(\varphi_{\vec{z}}^\lambda)|^2 \big]\leq c\lambda^{2(1-\ell)},
\end{equation*}
uniformly over all such test functions $\varphi$, from which we conclude the proof.
\end{proof}

We now provide a general criterion for the failure of critical Hölder and Sobolev regularity in terms of the microscopic limit of a random distribution. This will allow us to use Theorem \ref{MainTheorem5} to conclude the proof of Theorem \ref{MainTheorem4}. Note that this approach is not necessary and the same result can also be obtained by means of a finer description of the Fourier modes of $\mathfrak{H}_T$.  

\begin{lemma}\label{LemmaCriticalRegularity}
Let $U\subseteq\C^\ell$ be an open set, $\gamma<0$ and $f$ be a random distribution on $U$. Suppose that there exists a real-valued even test function $\varphi\in C_c^\infty(B_0(1))$ such that for every $\vec{z}\in U$, as $\lambda\to 0$, $\lambda^{-\gamma}f(\varphi_{\vec{z}+\lambda\vec{v}}^\lambda)\overset{d}{\longrightarrow}g_{\vec{z}}(\vec{v})$, jointly for any finite collection of $\vec{v}\in\C^\ell$, where $g_{\vec{z}}$ is a centered stationary Gaussian process satisfying
\begin{equation*}
\E[g_{\vec{z}}(0)^2]>0 \hspace{2mm}\textup{ and }\hspace{2mm} \lim_{|\vec{v}|\to\infty} \E[g_{\vec{z}}(0)g_{\vec{z}}(\vec{v})]=0.
\end{equation*}
Then almost surely $f$ has not local $\gamma$-Hölder regularity, or local $\gamma$-Sobolev regularity on $U$.
\end{lemma}
\begin{proof}
We start by fixing an open ball $B$ and closed ball $C$ so that $\emptyset \neq C^o \subset B$. We will show separately each item for $f$ on $B$ following Definition \ref{DefHolderRegularity}, note that the conclusion follows by covering $U$ by means of a countable collection of balls.

\noindent \textit{Hölder regularity}.
For each pair of integers $M,N\geq 1$ we denote by $E_{M,N}$ the event $\sup_{n\geq N}\sup_{\vec{z}\in C} 2^{n\gamma}|f(\varphi_{\vec{z}}^{2^{-n}})|\leq M$. Note that if $f$ has local $\gamma$-Hölder regularity almost surely on $B$, then $\Prob(\cup_{M,N} E_{M,N})=1$. Now fix $\vec{z} \in C^o$ and a unit vector $\vec{v} \in \C^\ell$. Note that for any integer $p\geq1$ and real value $L>0$, for $n$ large enough the points $\vec{z}+2^{-n}rL\vec{v} \in C$ for $1\leq r \leq p$. Hence by the hypothesis we have that
\begin{equation*}
    \Prob(E_{M,N})\leq \limsup_{n\to\infty} \Prob\Big(\max_{1\leq j\leq p}2^{n\gamma}\big|f(\varphi_{\vec{z}+2^{-n}jL\vec{v}}^{2^{-n}})\big|\leq M\Big) \leq \Prob\Big(\max_{1\leq j\leq p}|g_{\vec{z}}(jL\vec{v})|\leq M\Big).
\end{equation*}
By the stationarity and the covariance of $g_{\vec{z}}$, as $L\to\infty$ the random variables $g_{\vec{z}}(jL\vec{v})$ converge jointly in law to independent Gaussian random variables distributed as $g_{\vec{z}}(0)$ for $1\leq j\leq p$. Hence we have that $\Prob(E_{M,N})\leq \Prob(|g_{\vec{z}}(0)|\leq M)^p$. Since $\E[g_{\vec{z}}(0)^2]>0$ we conclude by taking the limit $p\to\infty$.

\noindent \textit{Sobolev regularity}. Start by fixing $\chi \in C_c^\infty(B)$ so that $\chi=1$ on a neighborhood of $C$. Denote by $E$ the event that $\chi f\in H^\gamma(\C^\ell)$, it will be enough to show that $\Prob(E)=0$. Now notice that since $\varphi$ is even, for every $\vec{z}\in C$ and $\lambda$ small enough we have that $f(\varphi_{\vec{z}}^\lambda)=(\chi f\ast\varphi_0^\lambda)(\vec{z})$. Now, under the event $E$ Plancherel's identity ensures that
\begin{equation*}
\int_C |\lambda^{-\gamma}f(\varphi_{\vec{z}}^\lambda)|^2\,d\vec{z}\leq\lambda^{-2\gamma}\|\chi f\ast\varphi_0^\lambda\|_{L^2}^2 = \int_{\C^\ell}(1+|\xi|^2)^\gamma|\widehat{\chi f}(\xi)|^2\lambda^{-2\gamma}(1+|\xi|^2)^{-\gamma}|\widehat{\varphi}(\lambda\xi)|^2\,d\xi.
\end{equation*}
Note that the first term in the integral is integrable, while for the second term
\begin{equation*}
\lambda^{-2\gamma}(1+|\xi|^2)^{-\gamma} |\widehat{\varphi}(\lambda\xi)|^2 \leq(1+|\lambda\xi|^2)^{-\gamma} |\widehat{\varphi}(\lambda\xi)|^2
\end{equation*}
is uniformly bounded for $0<\lambda\leq 1$ and converges pointwise to zero as $\lambda\to 0$. By the dominated convergence theorem, we conclude that on the event $E$
\begin{equation*}
\lim_{\lambda\to 0}\int_C |\lambda^{-\gamma}f(\varphi_{\vec{z}}^\lambda)|^2\,d\vec{z}=0.
\end{equation*}
In particular, for each $s>0$, we have that
\begin{equation*}
\mathbf{1}_E\leq\liminf_{n\to\infty}\frac{1}{\textup{vol}(C)}\int_C\mathbf{1}_{\{2^{n\gamma}|f(\varphi_{\vec{z}}^{2^{-n}})|\leq s\}}\,d\vec{z}.
\end{equation*}
Taking expectations and applying Fatou's lemma, Fubini's
theorem and the convergence in law of the hypothesis,
we obtain
\begin{equation*}
\Prob(E) \leq\liminf_{n\to\infty} \frac{1}{\textup{vol}(C)} \int_C\Prob\big( 2^{n\gamma}|f(\varphi_{\vec{z}}^{2^{-n}})| \leq s\big)\,d\vec{z}=\frac{1}{\textup{vol}(C)} \int_C\Prob(|g_{\vec{z}}(0)|\leq s)\,d\vec{z}.
\end{equation*}
Since $\E[g_{\vec{z}}(0)^2]>0$ for every $\vec{z}\in C$,
by taking $s\to 0$ we conclude that $\Prob(E)=0$.
\end{proof}

\begin{proof}[Proof of items (2) and (3) of Theorem \ref{MainTheorem4}]

We want to apply Lemma \ref{LemmaCriticalRegularity} with $\gamma=1-\ell$. Fix $\vec{z}\in O$, note that Theorem \ref{MainTheorem5} ensures the existence of a stationary Gaussian limit $g_{\vec{z}}$ in logarithmic coordinates. Note that both local Hölder and Sobolev regularity are invariant under this change of variables. Now denote by $f$ the field $\mathfrak{H}_T$ in these coordinates and fix a nonzero real-valued even test function $\varphi\in C_c^\infty(B_0(1))$. We have that
\begin{equation*}
\lambda^{\ell-1}f(\varphi_{\vec{z}+\lambda\vec{v}}^\lambda)\overset{d}{\longrightarrow}\textup{Z}_T(\varphi_{\vec{v}}^1),
\end{equation*}
jointly for any finite collection of $\vec{v}\in\C^\ell$. Note that the Fourier transform of the covariance kernel of the microscopic field, given in equation (\ref{EquationFourierTransformMicroscopicKernel}) is locally integrable, positive almost everywhere and homogeneous of degree $-2$. Hence by denoting $g_{\vec{z}}(\vec{v})=\textup{Z}_T(\varphi_{\vec{v}}^1)$ we get 
\begin{equation*}
    \E[g_{\vec{z}}(0)g_{\vec{z}}(\vec{v})]
    =\int_{\C^\ell}
    e^{2\pi i\xi\cdot\vec{v}}
    |\widehat{\varphi}(\xi)|^2\widehat{C}_T(\xi)\,d\xi.
\end{equation*}
We automatically have that $\E[g_{\vec{z}}(0)^2]>0$, and since $\widehat{\varphi}$ is a Schwartz function, we get that $|\widehat{\varphi}|^2\widehat{C}_T\in L^1$. Hence, the Riemann--Lebesgue lemma gives $\lim_{|\vec{v}|\to\infty} \E[g_{\vec{z}}(0)g_{\vec{z}}(\vec{v})]=0$.
\end{proof}

\subsection{Microscopic behavior} \label{SectionMicroscopicLimit}

In this section we focus on the proof of Theorem \ref{MainTheorem5}, that is we want to show that the rescaled fields $\mathfrak{Z}_{T,h}$ given by
\begin{equation*}
\mathfrak{Z}_{T,h}(\vec{w}):= h^{\ell-1}\mathfrak{H}_T \big(z_1e^{hw_1},\dots,z_\ell e^{hw_\ell}\big),
\end{equation*}
converge to the microscopic field $\textup{Z}_T$. The main difficulty is the computation of the covariance structure of the limit, to achieve this we work with the truncated Fourier series. That is, for each $L>0$, $\ell\geq 2$, $T\in\mathcal{T}_\ell$ and $\vec{z}\in O$, denote
\begin{equation*}
\mathfrak{Z}_{T,h}^{(L)}(\vec{w}):=h^{\ell-1}\mathfrak{H}_T^{(\lfloor L/h\rfloor)}\big(z_1e^{hw_1},\dots,z_\ell e^{hw_\ell}\big).
\end{equation*}
Similarly, denote by $C_{T_1,T_2}^{(L)}$ the stationary covariance kernel obtained by truncating the integral defining $C_{T_1,T_2}$ in terms of the polynomial $P_{T_1,T_2}$, that is
\begin{equation*}
C_{T_1,T_2}^{(L)}(\vec{w},\vec{0}) :=\frac{1}{2\pi^\ell} \int_{[0,L]^\ell}P_{T_1,T_2}(x_1,\dots,x_\ell) \prod_{r=1}^\ell e^{-x_r|\Re(w_r)|}\cos(x_r\Im(w_r))\,dx_1\cdots dx_\ell.
\end{equation*}
Denote by $\textup{Z}_T^{(L)}$ the jointly centered Gaussian
fields with covariance kernel $C_{T_1,T_2}^{(L)}$. We also denote $C_T^{(L)}:=C_{T,T}^{(L)}$. The strategy to compute the covariance is to first show that $\mathfrak{Z}_{T,h}^{(L)}$ converges to $\textup{Z}_T^{(L)}$ as $h\to 0$ and then verify that $\textup{Z}_T^{(L)}$ converges to $\textup{Z}_T$ as $L\to \infty$. We start with a combinatorial description of the interaction maps contributing to the limiting covariance. For this reason we introduce some notation, for any cyclic ordering $w$ of $\{1,\dots,m\}$ denote by $\mathcal{G}_m(w)$ the collection of interaction maps from Definition \ref{DefinitionInteractionMaps} with cyclic ordering $w$. For each such interaction map $G$ we introduce the weights 
\begin{equation*}
W(G):=\prod_{v\in\mathcal{B}_G} \frac{\alpha_{\mathcal{N}(v)}}{z_{\mathcal{N}(v)}} \prod_{e\in\mathcal{E}_G} \frac{\alpha_e}{z_e-\alpha_e}.
\end{equation*}

Now let $\ell_1,\ell_2 \geq2 $, $T_1 \in \mathcal{T}_{\ell_1}$ and $T_2 \in \mathcal{T}_{\ell_2}$ and fix $m=\ell_1+\ell_2$. For each subset of the interior points of a tree $J_i\subseteq T_i^o$ denote by $w_i$ the ordering of the leaves of $T_i$ obtained by exchanging the left and right subtrees of each internal vertex in $J_i$ for $i=1,2$. For example, if $T_1$ corresponds to the bracket $[[a_1,a_2],[a_3,a_4]]$ and $J_1$ consists of the root and its left child, then $w_1=(3,4,2,1)$. Fix a partial matching $\mathcal{M}$ between the leaves of $T_1$ and $T_2$. We are interested in describing the limiting microscopic covariance, we will see that only certain interaction maps contribute to the limit, this corresponds to the quantity
\begin{equation*}
\mathcal{S}_{\mathcal{M}}(T_1,T_2) := \sum_{\substack{J_1\subseteq T_1^o \\ J_2\subseteq T_2^o}} (-1)^{|J_1|+|J_2|} \hspace{-4mm} \sum_{\substack{ G\in\mathcal{G}_m(w_1w_2)\\ \#(\mathcal{E}_G\cap\mathcal{M})=m-2}} W(G),
\end{equation*}
where $w_1w_2$ is the concatenation of $w_1$ and $w_2$ and edges in $\mathcal{E}_G\cap\mathcal{M}$ are counted with multiplicity. We will see that the limiting covariance is in fact described by means of interaction maps with $m=4$, to this end, for two matched pairs $(r,r'), (s,s') \in \mathcal{M}$, we introduce the auxiliary quantity
\begin{equation*}
\mathcal{S}_{rs} := 2 \hspace{-4mm}\sum_{\substack{G\in\mathcal{G}_4(rsr's')\\ (r,r'),\,(s,s') \in \mathcal{E}_G}} \hspace{-4mm} W(G) - 2 \hspace{-4mm}\sum_{\substack{G\in\mathcal{G}_4(rss'r')\\ (r,r'),\,(s,s') \in \mathcal{E}_G}} W(G).
\end{equation*}

Note that $\mathcal{S}_{rs}$ corresponds to the restriction of the sum of interaction maps in Example \ref{ExampleComputingCovarianceKernelLevel2} to those containing both matched edges. We will use the determinant formula of Theorem \ref{MainTheorem2} to evaluate its contribution to the microscopic covariance.

\begin{lemma}\label{LemmaExtremalInteractionMaps}
Let $\ell_1,\ell_2 \geq2 $, $T_1 \in \mathcal{T}_{\ell_1}$ and $T_2 \in \mathcal{T}_{\ell_2}$, we have that
\begin{enumerate}
    \item If $\ell_1 \neq \ell_2$ or if $\mathcal{M}$ is not a perfect matching, then $\mathcal{S}_{\mathcal{M}}(T_1,T_2)=0$.
    \item If $\ell_1=\ell_2$ and $\mathcal{M}$ is a perfect matching, denoting by $1,\dots,\ell_1$ and $1',\dots,\ell_1'$ the leaves of $T_1$ and $T_2$ respectively, so that $\mathcal{M}$ is given by $(r,r')$ for $1\leq r \leq \ell_1$, then
\begin{equation*}
\mathcal{S}_{\mathcal{M}}(T_1,T_2) = \hspace{-2mm} \sum_{D\in\mathcal{D}(T_1)\cap\mathcal{D}(T_2)} \hspace{-2mm}\varepsilon_{T_1,T_2}(D) \prod_{r=1}^{\ell_1}\big(\deg_D(r)-1\big)! \hspace{-2mm} \prod_{(r,s)\in D}\mathcal{S}_{rs}.
\end{equation*}
\end{enumerate}
\end{lemma}
\begin{proof}
In this proof we will use the notation of the proof of
Lemma \ref{LemmaBoundMatchingEdgesInteractionMaps}. First fix $G$ an interaction map in the sum $\mathcal{S}_{\mathcal{M}}(T_1,T_2)$. For each region $F\in\mathcal{R}$, we consider the subgraph $G_F$ of $G$ consisting of all the vertices and edges contained in the closure of $F$. Each boundary component of $F$ containing edges consists of either a single edge or two parallel edges of $G'$. In the second case, we identify the parallel edges matching equally labeled endpoints. In both cases, we mark the resulting edge. See Example \ref{ExampleInteractionMapContributionDecomposition} for an  illustration of the construction. 

\begin{figure}[h!]
    \centering
    \vspace{-2mm}
    \includegraphics[width=0.4\linewidth]{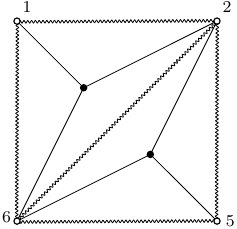}
    \hspace{1cm}
    \includegraphics[width=0.4\linewidth]{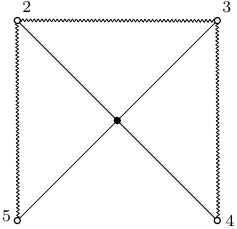}
    \caption{Interaction maps $G_{F_1}$ (left) and $G_{F_2}$ (right) from Example \ref{ExampleInteractionMapContributionDecomposition}.}
    \label{FigureDecompositionInteractionMaps}
\end{figure}

Note that $G_F$ has $p_F$ marked edges and $m_F = 2p_F+b_F$ white vertices. Since $\#(\mathcal{E}_G\cap \mathcal{M})=m-2$, we have $p_F+b_F=2$ for every $F \in \mathcal{R}$, then $(p_F,b_F)$ is either $(1,1)$ or $(2,0)$ and $m_F$ is either $3$ or $4$. Note that there are $m-2q$ regions of the first type and $q-1$ of the second. Furthermore from the proof of Lemma \ref{LemmaCovarianceInitialObservablesPartitionsHigherLevels}
we get that $\sum_{v\in\mathcal{B}_{G_F}}(\deg(v)-2) \leq m_F-2$ with equality only if the subgraph is connected and contains all $m_F$ white vertices. Adding over $F$ shows that $\sum_F(m_F-2) = (m-2q)+2(q-1) = m-2$ and hence the equality is attained. This shows that $G_F$ is an interaction map. 

Now let $Q$ be the graph with vertices being the $q$ connected components of $G'$ and the regions $F\in\mathcal{R}$, with edges joining a component to a region if one of the component edges lies on the boundary of that region. Note that this graph is connected, as one can pass from any region to any other by crossing edges of $G'$. Moreover, it follows from equation (\ref{EquationCountingVerticesOfGraphD}) that $Q$ has $q+\#\mathcal{R}=\#(\mathcal{E}_G\cap \mathcal{M})+1$ vertices and from equation (\ref{EquationCountingEdgesOfGraphD}) that $Q$ has $\sum_F p_F=\#(\mathcal{E}_G\cap \mathcal{M})$ edges. We conclude that $Q$ is a tree. 

We now explain how to recover the interaction map $G$ from the tree $Q$ and the interaction maps $G_F$. That is, we will determine the number of interaction maps giving rise to the same tree $Q$ and the same collection of interaction maps $G_F$. Since $Q$ is a tree we can reconstruct $G$ recursively by gluing the interaction maps $G_F$ along their common marked edges. Note that when a matched pair $\{r,s\}$ corresponds to a vertex of $Q$ of degree $d$, then exactly $d$ interaction maps $G_F$ contain the marked edge $\{r,s\}$ we can glue them in a cyclic order, this produces $d$ parallel edges joining $r$ and $s$ in the graph $G$. Note that there are $(d-1)!$ possible ways to glue them and $W(G)=\prod_{F\in\mathcal{R}}W(G_F)$.

Note that for each $G_F$ with $m_F=3$ white vertices, changing the cyclic order of the underlying cyclic graphs doesn't change the value of $W(G_F)$ while for each $G_F$ with $m_F=4$ white vertices, the weight $W(G_F)$ can change sign, see Example \ref{ExampleComputingCovarianceKernelLevel2}. By considering each $J_i\subseteq T_i^{o}$ for $i=1,2$ we note that the sum $\mathcal{S}_\mathcal{M}$ vanishes unless the number of maps $G_F$ with $4$ white vertices is at least the number of internal vertices in $T_1$ and $T_2$, that is we have that $q-1\geq \ell_1-1$ and $q-1\geq \ell_2-1$. However by definition we have $q\leq \#\mathcal{M}\leq \min(\ell_1,\ell_2)$ hence $q=\#\mathcal{M}=\ell_1=\ell_2$. We conclude that $\mathcal{M}$ must be a perfect matching. Additionally, since we have that $m=2\ell_1=2q$, equation (\ref{EquationCountingEdgesOfGraphD}) shows that $b_F=0$ for all regions $F$ and then there are no interaction maps $G_F$ with $3$ white vertices. 

Because we can reduce ourselves to interaction maps $G_F$ with $4$ white vertices, and because we know that the sum over $J_1$ and $J_2$ makes all of possible underlying cyclic ordering possibles, we can factorize each of the weights  $W(G_F)$ into $\mathcal{S}_{rs}$, it is explained in Example \ref{ExampleComputingCovarianceKernelLevel2} how the possible orderings induces this factor. Finally, each vertex of $Q$ corresponding to a region $F\in \mathcal{R}$ has degree two. We can then erase these vertices to obtain the spanning trees $D \in \mathcal{D}(T_1)\cap\mathcal{D}(T_2)$ on $\{1,\dots,\ell\}$. Finally, note that for an edge $(r,s) \in D$, if the left endpoint coincide in both trees, then the sign of $\mathcal{S}_{rs}$ is positive, but negative otherwise, from which we obtain the sign $\varepsilon_{T_1,T_2}(D)$.
\end{proof}

\begin{example}\label{ExampleInteractionMapContributionDecomposition}
We show how the interaction map $G_2$ from Example \ref{ExampleInteractionMaps6m} can be decomposed into smaller interaction maps $G_{F_1}$ and $G_{F_2}$. First consider the perfect matching $\mathcal{M}=\{(1,6),(2,5),(3,4)\}$ from Example \ref{ExampleInteractionMapMatching}. Here each pair of the matching corresponds to a connected component. Furthermore the region $F_1$ contains the vertices $\{1,2,5,6\}$ and region $F_2$ the vertices $\{2,3,4,5\}$. We show in Figure \ref{FigureDecompositionInteractionMaps} the resulting interaction maps $G_{F_1}$ and $G_{F_2}$. In this setting the tree $Q$ corresponds to the line $(1,6)-F_1-(2,5)-F_2-(3,4)$ that collapses into the spanning tree $D= (1,6)-(2,5)-(3,4)$. 
\end{example}

Using the combinatorial lemma above, we now compute the microscopic field covariance. 

\begin{lemma}\label{LemmaTruncatedMicroscopicLimit}
Let $L>0$, $\ell_1,\ell_2 \geq 2$, $T_1\in\mathcal{T}_{\ell_1}$, $T_2 \in \mathcal{T}_{\ell_2}$ and $\vec{z},\vec{z}\,'$ in their respective regions $O$. Then, as $h \to 0$, the covariance kernels
\begin{equation*}
\E\big[\mathfrak{Z}_{T_1,h}^{(L)}(\vec{w}) \mathfrak{Z}_{T_2,h}^{(L)}(\vec{w}\,')\big]
\end{equation*}
converge to zero unless $\ell_1=\ell_2$ and the underlying points coincide up to permutation, in which case they converge to $C_{T_1,T_2}^{(L)}(\vec{w},\vec{w}\,')$. Furthermore, these covariance kernels are uniformly Lipschitz on compact subsets of $\C^{\ell_1}\times\C^{\ell_2}$.
\end{lemma}

\begin{proof}
Denote $m=\ell_1+\ell_2$ and $N=\lfloor L/h\rfloor$. We will follow the notations of the proof of Proposition \ref{LemmaCovarianceFourierModes} and take the limit of the covariance kernel of equation (\ref{MasterEquationCovarianceKernelHierarchy}). Recall that the Fourier expansion associated with each edge $e=(r,s) \in \mathcal{E}_G$ is given by
\begin{equation*}
\frac{\alpha_{rs}}{z_rz_s-\alpha_{rs}} = \sum_{d_e=1}^\infty \Big(\frac{\alpha_{rs}}{z_rz_s}\Big)^{d_e}.
\end{equation*}
From which the covariance kernel of the truncated Fourier series is obtained by restricting the summation over the integers $d_e$ to those satisfying that for every white vertex $r$,
\begin{equation*}
k_r = \#\{v\in\mathcal{B}_G:r\in\mathcal{N}(v)\} +\sum_{\substack{e\in\mathcal{E}_G\\r\in e}}d_e \leq N
\end{equation*}

We now study which interaction maps $G$ contribute to the limiting covariance. Consider the pair of white vertices $(r,s)$ so that $\alpha_{rs}=|z_rz_s|$ at the base points. Since $\alpha_{rs} \leq \min(|z_r|^2,|z_s|^2)$, this requires $\alpha_{rs}=|z_r|^2=|z_s|^2$. Additionally, since both points are in $O$, these pairs of white vertices induce a partial matching $\mathcal{M}$ between the leaves of $T_1$ and $T_2$. For such pairs the contribution of the factor $\frac{\alpha_{rs}}{z_rz_s-\alpha_{rs}}$ is $N$. For an edge not in $\mathcal{M}$, $\alpha_{rs}/|z_rz_s|$ is uniformly bounded away from $1$ for $h$ small enough on compact subsets of the microscopic coordinates. Hence the contribution of the factor $\frac{\alpha_{rs}}{z_rz_s-\alpha_{rs}}$ is $O(1)$. We conclude that an interaction map $G$ contributes at most $O\big(h^{m-2}N^{\#(\mathcal{E}_G\cap\mathcal{M})}\big)$ to the limiting covariance kernel. By Lemma  \ref{LemmaBoundMatchingEdgesInteractionMaps} it is then enough to consider interaction maps satisfying $\#(\mathcal{E}_G\cap\mathcal{M}) = m-2$. Using these estimates one can quickly verify that each factor is uniformly Lipschitz in the microscopic coordinates, we now focus on the computation of the limiting covariance. 

First note that by Lemma \ref{LemmaExtremalInteractionMaps} the resulting sum in the covariance kernel vanishes unless $\ell_1=\ell_2$ and $\mathcal{M}$ is a perfect matching. In this case we label the matched pairs by $(r,r')$ for $r=1,\dots,\ell_1$. Now using item $(2)$ of Lemma \ref{LemmaExtremalInteractionMaps} gives
\begin{equation*}
\begin{split}
\mathcal{S}_{\mathcal{M}}(T_1,T_2) = \hspace{-3mm} \sum_{D\in\mathcal{D}(T_1)\cap\mathcal{D}(T_2)} \hspace{-4mm} \varepsilon_{T_1,T_2}(D) \hspace{-0mm}\prod_{\{r,s\}\in D} \Bigg(\hspace{-0mm}\frac{(z_rz_{r'}-\alpha_{rr'})(z_sz_{s'}-\alpha_{ss'})\mathcal{S}_{rs}}{\alpha_{rr'}\alpha_{ss'}} \Bigg)\hspace{3cm} \\
\times \prod_{r=1}^{\ell} \Bigg((\deg_D(r)-1)! \bigg(\frac{\alpha_{rr'}}{z_rz_{r'}-\alpha_{rr'}}\bigg)^{\deg_D(r)}\Bigg)
\end{split}
\end{equation*}

Note that each term $(z_rz_{r'}-\alpha_{rr'})(z_sz_{s'}-\alpha_{ss'})\mathcal{S}_{rs}/\alpha_{rr'}\alpha_{ss'}$ contains only the factors associated with black vertices and edges not in $\mathcal{M}$. Now fix a tree $D$ in the sum above we are interested in its limiting contribution. First note that expanding the factors in each geometric series gives
\begin{equation*}
\bigg(\frac{\alpha_{rr'}}{z_rz_{r'}-\alpha_{rr'}}\bigg)^{\deg_D(r)}= \sum_{k=\deg_D(r)}^{\infty} \binom{k-1}{\deg_D(r)-1} \Big(\frac{\alpha_{rr'}}{z_rz_{r'}}\Big)^k.
\end{equation*}
The Fourier truncation restricts this sum to $k\leq N$. Since we have that $(r,r')\in \mathcal{M}$ we necessarily have that $\alpha_{rr'}(t,t')=\min(t,t')$. Hence the contribution of the factor $\Big(\frac{\alpha_{rr'}}{z_rz_{r'}}\Big)^k$ in the sum above at the microscopic limit is $e^{-hk|\Re(w_r-w_r')|}$. Similarly, when applying the conjugate difference operators of the covariance kernel we recover factors of the form $e^{ik(\pm\theta_r\pm\theta_{r'})}$. where $\theta_j=\arg(z_j)$ for $j=r,r'$. One can verify that the sum vanishes in the limit unless $\theta_r=\theta_{r'}$, in particular, because we already have that $|z_r|=|z_{r'}|$, the limiting covariance vanishes unless the underlying points $\vec{z}$ and $\vec{z}'$ coincide up to permutation. At the microscopic level we recover factors of the form $e^{\pm ihk\Im(w_r-w_r')}$ and we obtain the Riemann sum
\begin{equation*}
h^{\deg_D(r)}(\deg_D(r)-1)! \sum_{k=\deg_D(r)}^{N} \binom{k-1}{\deg_D(r)-1} e^{-hk|\Re(w_r-w_r')|}e^{\pm ihk\Im(w_r-w_r')}.
\end{equation*}
Here each of the factors $(\deg_D(r)-1)!$ from Lemma
\ref{LemmaExtremalInteractionMaps} cancels the denominator
of the leading binomial coefficient. Taking the limit as $h\to 0$ we obtain
\begin{equation*}
\int_0^L x^{\deg_D(r)-1}e^{-x|\Re(w_r-w_r')|}e^{\pm ix\Im(w_r-w_r')}\,dx.
\end{equation*}

We still need to simplify the terms $(z_rz_{r'}-\alpha_{rr'})(z_sz_{s'}-\alpha_{ss'})\mathcal{S}_{rs}/(\alpha_{rr'}\alpha_{ss'})$. But note that the signed sum of interaction maps with $4$ white vertices was already obtained in equation $(\ref{EquationCovarianceKernel2ndLevelCorrectionField})$, setting $z_{r'}=\overline{z_r}$ and $z_{s'}=\overline{z_s}$ we obtain that 
\begin{equation*}
\frac{(z_rz_{r'}-\alpha_{rr'})(z_sz_{s'}-\alpha_{ss'})\mathcal{S}_{rs}}{\alpha_{rr'}\alpha_{ss'}}=
-2\frac{1} {|z_rz_s-\alpha_{rs}|^2 |z_r\overline{z_s}-\alpha_{rs}|^2} \det\begin{bmatrix}
|z_r|^2&\alpha_{rs}&\alpha_{rs}\\
\alpha_{rs}&|z_s|^2&\alpha_{rs}\\
\alpha_{rs}&\alpha_{rs}&\alpha_{rs}
\end{bmatrix}.
\end{equation*}
Which is exactly $-2\beta_{rs}$. Summing over the remaining choices of conjugation for each matched pair gives the factor
$-2\cos(x_r\Im(w_r-w_r'))$. Finally note that  $-\frac{(-2)^{\ell-1}(-2)^\ell}{2^{2\ell}\pi^\ell}
=\frac{1}{2\pi^\ell}$ and then summing over all $D\in\mathcal{D}(T_1)\cap\mathcal{D}(T_2)$ gives precisely the polynomial $P_{T_1,T_2}$ in the integral defining $C_{T_1,T_2}^{(L)}$.
\end{proof}

\begin{lemma}\label{LemaTruncatedFourierExpansion}
Let $L>0$, $\ell\geq 2$, $T\in\mathcal{T}_\ell$ and $\vec{z}\in O$, then as $h\to 0$,
\begin{equation*}
\mathfrak{Z}_{T,h}^{(L)} \overset{d}{\to}\textup{Z}_T^{(L)},
\end{equation*}
jointly for finite collections of fields in the topology of uniform convergence on compact subsets. Furthermore, the limiting fields are independent when the underlying points do not coincide up to permutation and otherwise, the covariance kernel is given by $C_{T_1,T_2}^{(L)}$. 
\end{lemma}
\begin{proof}
Since the fields are jointly Gaussian the convergence of the covariance kernels of Lemma \ref{LemmaTruncatedMicroscopicLimit} ensures the existence of the limiting fields and the joint convergence of the distributions. Furthermore, the uniform Lipschitz bound of Lemma \ref{LemmaTruncatedMicroscopicLimit}, ensures that for every integer $p\geq 1$ and every compact subset $V\subseteq\C^\ell$  there exists a constant $C>0$ such that for every $\vec{w},\vec{w}\,'\in V$ we have that
\begin{equation*}
\E\Big[\big|\mathfrak{Z}_{T,h}^{(L)}(\vec{w}) -\mathfrak{Z}_{T,h}^{(L)}(\vec{w}\,')\big|^{2p}\Big] \leq C|\vec{w}-\vec{w}\,'|^p.
\end{equation*}
Taking $p>2\ell$, Kolmogorov's continuity criterion gives continuous versions of the fields and tightness in the topology of uniform convergence on compact subsets.
\end{proof}

\begin{proof}[Proof of Theorem \ref{MainTheorem5}]
Fix $\ell\geq 2$, $T\in\mathcal{T}_\ell$ and $\vec{z}\in O$. For each $\varphi\in C_c^\infty(\C^\ell)$, a change of variables gives $\mathfrak{Z}_{T,h}(\varphi) = h^{\ell-1}\mathfrak{H}_T(\varphi_h)$ where we denote
\begin{equation*}
\varphi_h(\vec{\xi}) = \frac{1}{h^{2\ell}\prod_{s=1}^{\ell}|\xi_s|^2} \varphi\bigg(\frac{1}{h}\ln\Big(\frac{\xi_1}{z_1}\Big),\dots,\frac{1}{h}\ln\Big(\frac{\xi_\ell}{z_\ell}\Big)\bigg).
\end{equation*}
Note that for $h$ small enough, the support of $\varphi_h$ is contained in $O$ and $\|\partial_{\theta_s}^r\varphi_h\|_{L^1} = h^{-r}\|\partial_{\Im(w_s)}^r\varphi\|_{L^1}$ for every integer $r \geq 0$. Now by Lemma \ref{LemmaFourierEstimatesTestFunctions}, for any integer $r > \ell-1$ and $L \geq 2$ we have the following uniform bound for $h$ small enough.
\begin{equation}\label{EquationApproximationTruncation}
\E\Big[\big|\mathfrak{Z}_{T,h}(\varphi) - \mathfrak{Z}_{T,h}^{(L)}(\varphi)\big|^2 \Big]^{1/2} \leq M L^{\ell-1-r}.
\end{equation}
When integrating against a test function, we immediately have that the covariance kernel $C_{T_1,T_2}^{(L)}$ converges to $C_{T_1,T_2}$ as $L\to\infty$. Finally, by Lemma \ref{LemaTruncatedFourierExpansion} and equation (\ref{EquationApproximationTruncation}) we get
\begin{equation*}
\mathfrak{Z}_{T,h}(\varphi) \overset{d}{\to} \textup{Z}_T(\varphi).
\end{equation*}
The convergence holds jointly for any finite family of such observables. We finally verify tightness. We fix a compact subset $V\subseteq\C^\ell$ and let $\varphi\in C_c^\infty(B_0(1))$ such that $\|\varphi\|_{C^r}\leq1$ for $r$ large enough. Now Lemma \ref{LemmaFourierEstimatesTestFunctions} applied to $(\varphi_{\vec{v}}^\lambda)_h$ gives
\begin{equation*}
\E\Big[\big|\mathfrak{Z}_{T,h} (\varphi_{\vec{v}}^\lambda)\big|^2\Big]^{1/2} \leq M\lambda^{1-\ell},
\end{equation*}
uniformly over $\vec{v}\in V$, $0<\lambda\leq1$ and $h$ small enough. We conclude from Lemma \ref{LemmaTightnessCriterion}.
\end{proof}

\begin{proof}[Proof of Proposition \ref{PropositionPropertiesMicroscopicField}]
The stationarity follows directly from the definition of the covariance kernel $C_T$. Additionally, since $P_T$ is a homogeneous polynomial of degree $\ell-2$, we immediately have that
\begin{equation*}
C_T(\lambda\vec{w},\lambda\vec{w}\,') =\lambda^{2-2\ell}C_T(\vec{w},\vec{w}\,'),
\end{equation*}
which proves the scale invariance of $\textup{Z}_T$. The local $(1-\ell-\varepsilon)$-Hölder regularity of $\textup{Z}_T$ follows from the convergence in law in $\mathcal{C}_{\textup{loc}}^{1-\ell-\varepsilon}(\C^\ell)$ of the proof of Theorem \ref{MainTheorem5}. To prove the failure of local $(1-\ell)$-Hölder and $(1-\ell)$-Sobolev regularity we use Lemma \ref{LemmaCriticalRegularity}, in what follows we check that the hypotheses are satisfied. First fix a nonzero real-valued even test function $\varphi\in C_c^\infty(B_0(1))$. By stationarity and scale invariance, for each $\vec{z}\in\C^\ell$ and $\lambda>0$,
\begin{equation*}
\lambda^{\ell-1} \textup{Z}_T(\varphi_{\vec{z}+\lambda\vec{v}}^\lambda) \overset{d}{=} \textup{Z}_T(\varphi_{\vec{v}}^1),
\end{equation*}
jointly for any finite collection of $\vec{v}\in\C^\ell$. We now denote $g(\vec{v})=\textup{Z}_T(\varphi_{\vec{v}}^1)$, we have that $g$ is a centered stationary Gaussian process with covariance given by
\begin{equation*}
\E[g(0)g(\vec{v})] = \int_{\C^\ell} \widehat{C}_T(\vec{\xi})|\widehat{\varphi}(\vec{\xi})|^2 e^{2\pi i\vec{\xi}\cdot\vec{v}} \,d\vec{\xi}.
\end{equation*}
However, equation (\ref{EquationFourierTransformMicroscopicKernel}) shows that $\widehat{C}_T$ is locally integrable, has at most polynomial growth, and is positive almost everywhere for $\vec{z}\in O$. Hence we get that $\widehat{C}_T(\vec{\xi})\,|\widehat{\varphi}(\vec{\xi})|^2$ is integrable and that $\E[g(0)^2]>0$. Finally, the Riemann--Lebesgue lemma ensures that $\lim_{|\vec{v}|\to\infty}\E[g(0)g(\vec{v})]=0$.
\end{proof}

\bibliographystyle{alpha}
\bibliography{references}

\end{document}